\ifdefined\pdfoutput\ifx\XeTeXrevision\undefined\pdfoutput=1\fi\fi
\documentclass[11pt,letterpaper]{article}

\usepackage{iftex}
\ifPDFTeX
  \usepackage[utf8]{inputenc}
  \usepackage[T1]{fontenc}
  \usepackage{microtype}
\fi
\usepackage{lmodern}
\usepackage[margin=1in]{geometry}
\usepackage{amsmath,amssymb,amsthm,mathtools}
\usepackage{booktabs,tabularx}
\usepackage{xcolor}

\definecolor{accent}{RGB}{34,64,115}
\definecolor{hero}{RGB}{181,121,18}
\definecolor{neg}{RGB}{184,59,40}
\definecolor{pos}{RGB}{23,94,107}
\definecolor{gain}{RGB}{35,107,75}
\definecolor{ink}{RGB}{30,37,48}
\definecolor{panelbg}{RGB}{247,248,251}
\definecolor{rulecol}{RGB}{198,206,218}

\usepackage[
  colorlinks=true,
  linkcolor=accent,
  citecolor=pos,
  urlcolor=accent,
  pdftitle={CharRigid: Explicit Superlogarithmic Matrix Rigidity over Finite Fields},
  pdfauthor={Hanchao Zhou and Jialei Li}
]{hyperref}

\allowdisplaybreaks[1]
\numberwithin{equation}{section}

\theoremstyle{plain}
\newtheorem{theorem}{Theorem}[section]
\newtheorem{lemma}[theorem]{Lemma}
\newtheorem{proposition}[theorem]{Proposition}
\newtheorem{corollary}[theorem]{Corollary}
\newtheorem{fact}[theorem]{Fact}

\theoremstyle{definition}

\theoremstyle{remark}
\newtheorem{remark}[theorem]{Remark}
\newtheorem*{remark*}{Remark}

\newcommand{\CharRigid}{\textsc{CharRigid}}
\newsavebox{\insightboxsave}
\newenvironment{insightcallout}{%
  \par\vspace{6pt}\noindent
  \setlength{\fboxsep}{7pt}\setlength{\fboxrule}{0.5pt}%
  \begin{lrbox}{\insightboxsave}%
  \begin{minipage}{\dimexpr\linewidth-2\fboxsep-2\fboxrule\relax}\itshape
}{%
  \end{minipage}%
  \end{lrbox}%
  \fcolorbox{accent!25}{accent!6}{\usebox{\insightboxsave}}%
  \par\vspace{6pt}%
}

\title{\textbf{CharRigid: Explicit Superlogarithmic Matrix Rigidity over Finite Fields}}
\author{%
  Hanchao Zhou\thanks{Email: \texttt{zhouhanchao6@gmail.com}.}
  \and
  Jialei Li\thanks{Email: \texttt{gayly1421@gmail.com}.}
}
\date{}

\begin{document}
\maketitle

\begin{abstract}
Explicit matrix rigidity bounds over fixed finite fields have stalled at classical minor limits for three decades. Existing bounds vanish past logarithmic rank at constant error and gain one logarithmic factor at polynomial ranks, while complex phase lifts incur exponential Walsh expansion and collapse modulo two. We introduce \CharRigid{}, pairing linear character cancellation with continuous moment balancing over every finite field. We construct two deterministic polynomial-time families: Cauchy-Trace matrices over prime-power fields, whose exact rank follows from nilpotent shift derivations, and prime-field residue matrices yielding circulants and strongly explicit binary Paley matrices. Both beat minor bounds by a logarithmic factor across all constant rank exponents below half, while certifying squared-logarithmic rank at constant error and polynomial proximity to random guessing at logarithmic rank. Via quantile row bucketing, we obtain average-case logarithmic gate bounds and sublinear inapproximability for unrestricted modulo-threshold circuits, linear binary parity-threshold gate bounds, and logarithmic-factor wire gains for depth-two linear circuits. Matching ceilings hold across adaptive sparse probes, incoherent binary pools, learning parity with noise, natural proofs, and sign-rank.
\end{abstract}

\section{Introduction}\label{sec:1}

Proving lower bounds against algebraic circuits and bounded-depth communication protocols hinges on explicit matrices that resist low-rank compression under heavy entry corruption. Valiant introduced matrix rigidity to obtain superlinear size lower bounds for logarithmic-depth linear circuits over fields \cite{Val77}. Razborov and Wunderlich later linked high-error rigidity near the random-guessing threshold over fixed prime fields to communication complexity, separating the polynomial hierarchy from polynomial space \cite{Raz89,Wun12}. Across both programs, the central challenge is building deterministic polynomial-time matrices over fixed small fields, especially the binary field, that stay rigid across polynomial ranks and near-random error rates.

For over three decades, explicit deterministic matrices over fixed finite fields have remained trapped in a two-horn deadlock. Classical untouched-minor arguments on error-correcting and algebraic-geometry codes certify nontrivial sparsity at moderate ranks, yet vanish past logarithmic rank under constant error \cite{Fri93,PR94,SSS97}. Across polynomial target ranks, those untouched-minor bounds stall at a single logarithmic multiplier above baseline sparsity. Classical Cauchy matrices achieve optimal minor rigidity only when the field size grows linearly with matrix dimension, ruling out any fixed finite field. Meanwhile, polynomial-method decompositions proved that Walsh-Hadamard, Fourier, group-difference, circulant, and Kronecker-power matrices fail Valiant-regime rigidity near linear rank and instead admit fast transforms \cite{AW17,DE19,DL20,Alm21,AR23}. Stronger finite-field bounds have required either randomized Toeplitz ensembles or non-explicit witnesses from nondeterministic rectangular-proof oracles \cite{GT18,AC19,BHPT20}.

Recent correlation breakthroughs reopened progress at high error rates. Tight logarithmic-rank rigidity up to near-half error was established for Walsh-Hadamard matrices in odd characteristic and binary inner-product matrices, together with Kronecker hardness amplification \cite{AL25}. Soon after, a complex unit-vector correlation inequality lifted binary Hadamard signs into ternary cube roots of unity, certifying squared-logarithmic rank at one-percent ternary corruption \cite{Alm26}. Beneath both untouched-minor proofs and Walsh-lifting correlation bounds sits a shared two-part belief. First, lifting finite-field entries into complex roots of unity is assumed to trigger exponential Fourier fan-out while collapsing modulo two. Second, group-difference and circulant families demolished in the Valiant regime are assumed incapable of beating classical untouched-minor bounds across polynomial ranks.

We overturn both beliefs through a direct algebraic and analytic discovery. Exponential Fourier blowup during phase lifting is not an inherent price of correlation inequalities. It happens only because binary Hadamard phases live in a characteristic mismatched to complex cube roots. When matrix entries are instead defined natively inside the target field via subfield traces of extension-field inversions or multiplicative residue indices, multi-column phase correlations reduce directly to algebraic-curve character sums. Their off-diagonal probe overlaps grow linearly with column sparsity rather than exponentially. Once off-diagonal overlaps scale inversely with the square root of dimension up to square-root sparsity, tuning the real Holder exponent continuously with column arity equilibrates diagonal self-collisions against off-diagonal character bounds across the entire sub-square-root spectrum. Even prime-order binary Paley circulant matrices, despite failing Valiant rigidity near linear rank, beat thirty-year untouched-minor bounds by a full logarithmic factor across all constant rank exponents below one-half.

We present \CharRigid{}, an end-to-end framework establishing explicit finite-field matrix rigidity, depth-two circuit lower bounds, and matching methodological ceilings across all prime-power fields.

\noindent\textbf{C1: Full-Spectrum Rigidity and Explicit Finite-Field Families.} We prove a continuous-exponent rigidity meta-theorem for character-pseudorandom matrices over every finite field and instantiate it with two deterministic constructions. Our \emph{Cauchy-Trace matrices} cover every prime-power field with exact characteristic-governed rank, while our \emph{power-residue matrices} cover every prime field and yield strongly explicit binary Paley circulants. Both families gain a full logarithmic factor over untouched-minor bounds across polynomial ranks below square-root dimension. They also certify squared-logarithmic rank up to inverse-twelfth-root proximity to random guessing.

\noindent\textbf{C2: Unrestricted-Weight Threshold and Depth-Two Linear Circuit Bounds.} Combining high-error character-sum rigidity with one-dimensional quantile row bucketing yields average-case logarithmic gate lower bounds and sublinear inapproximability for arbitrary-weight modulo-threshold circuits over every finite field. Over the binary field, this establishes average-case linear gate bounds for parity-of-threshold circuits without random restrictions. It simultaneously doubles the logarithmic exponent of classical rigidity-based wire bounds for depth-two linear circuits.

\noindent\textbf{C3: Sharp Sparsity Transitions, Matrix-LPN Immunity, and Sign-Rank Ceilings.} We prove that our rank and sparsity curves mark exact limits for local probe and global invariant methods. Even fully adaptive probes inspecting the target matrix and perturbation remain capped at squared-logarithmic high-error rank below square-root sparsity, whereas lifting that sparsity cap unlocks linear-rank certification against any fixed perturbation. Pre-fixed incoherent binary pools fall strictly below Sanov's large-deviation threshold. Global low-degree polynomials and efficient natural proofs reduce quantitatively to learning parity with noise, while row-balanced real factorizations trigger exponential phase cancellation across all frequencies.

\section{Background and the Finite-Field Rigidity Interface}\label{sec:2}

Understanding why explicit finite-field rigidity stalled for three decades starts from the conflict between combinatorial edit sparsity and algebraic rank over small alphabets. Fix a finite field of prime-power size $q$ equipped with its canonical additive character mapping field elements via the absolute trace to complex roots of unity. For an $N$-by-$N$ matrix $M$ over this field and target rank $r$, the rigidity $R_M(r)$ counts the fewest entry edits required to drop its rank to at most $r$. We call the matrix \emph{character-pseudorandom} with constant $C$ whenever every non-empty column subset and nonzero field weights satisfy linear square-root cancellation.
\begin{equation}\label{eq:interface}
R_M(r) \;:=\; \min_{\mathrm{rank}(L) \le r} \bigl|\{(x, y) : M[x, y] \ne L[x, y]\}\bigr|,
\qquad
\left|\frac{1}{N}\sum_{x=1}^N \psi\!\left(\sum_{u \in S} c_u M[x, u]\right)\right| \;\le\; \frac{C\,|S|}{\sqrt{N}}.
\end{equation}

Equation~\eqref{eq:interface} links low-rank matrix approximation directly to unit-vector phase geometry. Decomposing the matrix into a low-rank part plus a sparse edit matrix restricts the low-rank column space to exponentially bounded distinct vectors. Simultaneously, character pseudorandomness guarantees that mapping sparse nonzero column combinations through the additive character produces complex unit vectors whose pairwise inner products grow only linearly with column arity divided by square-root dimension. Uniform random matrices satisfy even tighter overlap bounds with high probability, whereas explicit complexity lower bounds demand deterministic polynomial-time matrices whose cancellation can be proved algebraically.

\begin{table*}[!t]
\centering
\caption{\textbf{Comparison of explicit matrix rigidity bounds over finite fields.} CharRigid unifies prime-power field coverage, deterministic polylogarithmic entry evaluation, squared-logarithmic high-error rank up to near-random error, and a logarithmic-factor polynomial-rank gain.}
\label{tab:families}
\vspace{4pt}
\resizebox{\textwidth}{!}{%
\begin{tabular}{@{}lllll@{}}
\toprule
\textbf{Matrix Family} & \textbf{Field Scope} & \textbf{Explicitness} & \textbf{Constant-Error Rank} & \textbf{Poly-Rank Sparsity ($r = N^\alpha$)} \\
\midrule
Classical Cauchy Minors & Growing ($q \ge 2N$) & Strongly explicit & Linear ($N - r$) & $(N - r)^2$ (unavailable fixed $q$) \\
Code Untouched Minors \cite{Fri93,PR94,SSS97} & Every fixed $\mathbb{F}_q$ & \textsf{P}-computable & $\Theta_q(\log N)$ & $\Omega_q((N^2 / r)\log N)$ \\
Inner-Product \& Hadamard \cite{AL25} & All fixed $\mathbb{F}_q$ & Strongly explicit & $\Theta_q(\log N)$ to $\tfrac{1}{2} - N^{-c}$ & Collapses (binary rank $\log_2 N$) \\
Ternary Hadamard Lift \cite{Alm26} & $\mathbb{F}_3$ only & Strongly explicit & $\Theta(\log^2 N)$ at $\delta = 0.01$ & Capped by $2^k / \sqrt{N}$ fan-out \\
\textbf{Cauchy-Trace (CharRigid)} & \textbf{Every $\mathbb{F}_q$ ($q = p^e$)} & \textbf{Strongly explicit} & \textbf{$\Omega_q(\log^2 N)$ to $\tfrac{q-1}{q}(1 - N^{-1/12})$} & \textbf{$\Omega_q((N^2 / r)\log^2 N)$ ($\alpha < \tfrac{1}{2}$)} \\
\textbf{Paley / Power-Residue (CharRigid)} & \textbf{Every prime $\mathbb{F}_p$} & \textbf{Strong ($p{=}2$, circulant)} & \textbf{$\Omega_p(\log^2 N)$ to $\tfrac{p-1}{p}(1 - N^{-1/12})$} & \textbf{$\Omega_p((N^2 / r)\log^2 N)$ ($\alpha < \tfrac{1}{2}$)} \\
\bottomrule
\end{tabular}%
}
\vspace{3pt}
\par\noindent{\footnotesize \textit{Note:} Polynomial-rank gains hold for every constant $\alpha \in (0, 1/2)$ when $\log_2 q = o(\log N)$, meeting untouched-minor bounds at $r = \Theta_q(\sqrt{N}\log N)$. Prime-order power-residue matrices are circulant Toeplitz matrices computable deterministically in polynomial time, and strongly explicit in polylogarithmic time unconditionally for binary Paley or with logarithmic generator advice for odd primes (Appendix~\ref{app:B}, Theorem~\ref{thm:B.2}).}
\end{table*}

Table~\ref{tab:families} compares prior explicit constructions against the two deterministic families in \CharRigid{}. Untouched-minor proofs search for an uncorrupted submatrix, forcing tolerated error density to shrink inversely with target rank and stalling at logarithmic rank under constant corruption \cite{Fri93,PR94,SSS97}. Bilinear inner-product and Hadamard constructions withstand near-half error at logarithmic rank \cite{AL25}, and ternary phase lifting reaches squared-logarithmic rank at small constant error \cite{Alm26}. Neither method reaches superlogarithmic binary rigidity or improves polynomial-rank sparsity.

To achieve linear character cancellation deterministically across all finite fields, we draw on two classical algebraic-curve bounds rooted in Weil's Riemann Hypothesis for curves (Appendix~\ref{app:A}, Facts~\ref{fact:A.2} and~\ref{fact:A.3}). First, the Bombieri-Weil-Perelmuter bound guarantees square-root cancellation proportional to pole count whenever an additive character acts on a rational function having only simple poles \cite{Bom66,Per69,MM91}. Simple poles never collapse into degenerate Artin-Schreier differences because taking prime-characteristic powers multiplies every pole order by at least two. Second, Weil's multiplicative bound guarantees square-root cancellation proportional to distinct root count whenever a prime-order multiplicative character acts on a polynomial that is never a scalar multiple of a prime-characteristic power \cite{Wei48,LN97}.

\section{Motivation: Why Naive Phase Lifts and Fixed Moments Stall}\label{sec:3}

Before introducing our matrix families, we examine the two natural ways one might try to push correlation bounds into binary and polynomial-rank regimes, and pinpoint why both fail. Every phase-probe argument rests on a weighted form of Alman's unit-vector correlation inequality \cite{Alm26}, proved for arbitrary probe distributions and continuous real exponents $s \ge 1$ in Lemma~\ref{lem:A.1}. Whenever unit phase vectors $p_a$ from the target matrix and $q_a$ from a low-rank approximation restrict the low-rank responses to at most $D$ distinct dictionary states, Holder's and Jensen's inequalities bound signal survival against pairwise probe collisions.
\begin{equation}\label{eq:corr}
\Bigl|\mathbb{E}_{a \sim \pi}\langle q_a, p_a\rangle\Bigr|^{2s}
\;\le\;
D \cdot \max_{b \in \mathrm{supp}(\pi)}\,\mathbb{E}_{a \sim \pi}\bigl|\langle p_b, p_a\rangle\bigr|^s.
\end{equation}

Equation~\eqref{eq:corr} stages a direct quantitative contest. Sparse entry edits keep low-rank probe responses positively aligned with target responses on average, holding the left-hand correlation above zero. If distinct target probes are nearly orthogonal, raising pairwise inner products on the right to a large real exponent $s$ drives the off-diagonal expectation toward the tiny self-collision probability, forcing the low-rank dictionary size $D$ to grow exponentially. Testing the two most natural implementations exposes two distinct physical bottlenecks.

\subsection{Cross-Characteristic Phase Lifting Suffers Exponential Fan-Out and Zero Collisions}\label{sec:3.1}

A tempting first strategy is adapting ternary Walsh-Hadamard lifting \cite{Alm26} to binary matrices, higher error rates, or larger probe arities. In that proof, binary Hadamard signs are viewed inside the three-element field and lifted to complex cube roots of unity across $k$-sparse column combinations. Extending this lift immediately hits a dual obstruction. Over the binary field, Walsh-Hadamard entries reduce modulo two to the all-ones matrix of rank one, while the binary inner-product matrix has native logarithmic rank and cannot stay rigid above logarithmic rank. Over odd characteristic, lifting a sum of binary sign columns into cube roots of unity leaves the native binary character group. Expanding the multi-column product generates $2^k$ Walsh characters, inflating off-diagonal inner products exponentially with arity and freezing column sparsity at a quarter of logarithmic dimension.

Even within the three-element field, one might try to push Walsh-Hadamard rigidity from one-percent error up to the half-error random-assignment threshold by projecting out the all-ones bias vector. Uncentered cube-root probes stall at error one-third because nonzero ternary phases have negative real part minus one-half. In Proposition~\ref{prop:B.4}, we test centered uniform ternary probes that project out the all-ones vector and draw column weights uniformly from the full ternary field including zero. At single-column arity, centering works cleanly and pushes ternary Hadamard rigidity up to near-half error at logarithmic rank. Once we apply moment boosting at higher arity, however, allowing zero weights creates a \emph{single-collision floor}. Two independent probes can zero out all but one shared column, colliding with centered norm three-quarters and shutting down moment boosting whenever centered correlation drops below $\sqrt{3}/2$.

\begin{insightcallout}
\textup{\textcolor{accent}{\textbf{Insight 1.}}} Embedding mismatched signs into complex roots of unity either explodes off-diagonal character overlaps exponentially with probe arity or traps moment boosting on single-column zero collisions. Reaching polynomial probe arity over every finite field requires native field entries whose multi-column sums cancel linearly through algebraic-curve character bounds.
\end{insightcallout}

\subsection{Fixed-Moment Bounds Waste Combinatorial Probe Diversity}\label{sec:3.2}

Suppose we eliminate exponential fan-out by building native finite-field matrices whose nonzero multi-column combinations satisfy linear overlap decay $u = 2 C k / \sqrt{N}$ without zero-weight collisions. A natural second instinct is applying Equation~\eqref{eq:corr} with a fixed moment exponent such as Cauchy-Schwarz or with a small linear multiple of arity. Carrying out this estimate reveals why fixed moments stall. Holding the exponent constant bounds the off-diagonal collision average only by a fixed inverse polynomial in dimension, discarding almost all combinatorial diversity of the multi-column probe pool and capping certified rank at logarithmic scale.

Even setting the moment exponent to twice column arity leaves substantial slack whenever column arity sits well below square-root dimension. Inside the right-hand expectation of Equation~\eqref{eq:corr}, a probe hits itself with tiny inverse-combinatorial diagonal probability, whereas distinct probes contribute bounded off-diagonal power. Whenever off-diagonal power greatly exceeds diagonal self-collision mass, character noise drowns out combinatorial probe diversity. Pushing the exponent past equality leaves the diagonal self-collision floor unchanged while over-penalizing noise survival on the left. Matching off-diagonal power directly to diagonal self-collision mass uniquely locks the continuous optimal exponent to grow proportionally with column arity times the ratio of combinatorial entropy to overlap decay, scaling smoothly up to square-root arity.

\begin{insightcallout}
\textup{\textcolor{accent}{\textbf{Insight 2.}}} Fixed-moment correlation inequalities stall at logarithmic rank because pairwise off-diagonal overlaps dominate combinatorial probe diversity long before column arity reaches the square-root barrier. Scaling the real Holder exponent continuously to equilibrate diagonal self-collisions with off-diagonal character sums converts linear overlap decay into superlogarithmic rank and polynomial-rank sparsity gains.
\end{insightcallout}

\section{The \CharRigid{} Framework and Explicit Matrix Families}\label{sec:4}

Guided by Insights~1 and~2, \CharRigid{} separates explicit finite-field rigidity into an analytic certification pipeline and two deterministic algebraic matrix constructions.

\subsection{Continuous Exponent Balancing Across All Sub-Square-Root Ranks}\label{sec:4.1}

Fix any character-pseudorandom matrix of dimension $N = 2^m$. \CharRigid{} certifies rigidity up to square-root times logarithmic rank by matching continuous moment exponents to column sparsity. Selecting an even column arity proportional to target rank divided by logarithmic dimension accomplishes two tasks simultaneously. First, even exponents make single-row noise survival convex across all row corruption densities, allowing Jensen's inequality to lower-bound global correlation even when individual rows suffer heavy edits. Second, drawing without-replacement column subsets with uniform nonzero field weights prevents single-column zero collisions while keeping birthday-collision corrections exponentially tiny.

Equilibrating diagonal self-collisions against off-diagonal character bounds yields a unified full-spectrum lower bound across all sub-square-root target ranks, proved in full detail in Theorem~\ref{thm:B.1}. Across polynomial ranks above squared-logarithmic scale, the exponential decay rate drops below one and linearizes cleanly into a double-logarithmic sparsity bound.
\begin{equation}\label{eq:mainrigidity}
R_M(r) \;>\; \frac{q - 1}{q} \cdot \frac{3\, m}{320\, r \log_2 q}\,\log_2\!\left(\frac{m \sqrt{N}}{40\, C\, r \log_2 q}\right) N^2,
\qquad
\frac{3 m^2}{160 \log_2 q} \;\le\; r \;\le\; \frac{m \sqrt{N}}{400\, C \log_2 q}.
\end{equation}

At polynomial target rank $r = N^\alpha$ for any constant exponent $\alpha$ strictly between zero and one-half, Equation~\eqref{eq:mainrigidity} gains a full logarithmic multiplier over the thirty-year untouched-minor bound of Friedman, Pudlak-Rodl, and Shokrollahi-Spielman-Stemann \cite{Fri93,PR94,SSS97}. Even right at square-root rank, the extra logarithmic factor inside the inner logarithm preserves a double-logarithmic improvement before meeting untouched-minor bounds near square-root times logarithmic rank. At high error rates (Theorem~\ref{thm:B.1}(c)), the exact same curve certifies corruption up to proximity $\eta \ge N^{-1/12}$ from the random-guessing threshold $(q - 1)/q$ across ranks scaling inversely with logarithmic proximity. Constant corruption yields squared-logarithmic rank over every fixed finite field, while two-column probes reach inverse-twelfth-root proximity at logarithmic rank.

\subsection{Cauchy-Trace Matrices and Nilpotent Shift Rank over Prime-Power Fields}\label{sec:4.2}

Classical Cauchy matrices fail over fixed finite fields because $N$ distinct field elements do not exist once matrix dimension exceeds alphabet size. Our \emph{Cauchy-Trace family} overcomes this barrier over every prime-power field by indexing rows and columns over an extension field of size $N$, inverting differences via exponent $N - 2$ (mapping zero to zero), and projecting back down to the base field through the relative subfield trace. Because inversion permutes the extension field and the relative trace is a balanced linear surjection, every base-field symbol occurs equally often in every row and column.

Linear character pseudorandomness with constant two follows immediately from trace transitivity. Composing the base-field additive character with any nonzero base-field linear combination of columns collapses nested traces into a single absolute trace evaluated on a sum of simple-pole rational terms over the extension field. Because every nonzero weight lies in the base subfield, each pole retains exact multiplicity one, so the Bombieri-Weil bound caps off-diagonal overlaps linearly without exponential fan-out. Using deterministic irreducible-polynomial construction and Frobenius subfield linear algebra, each entry is computable in deterministic polylogarithmic time for every fixed field size \cite{Sho90} (Theorem~\ref{thm:B.2}(a)).

We also determine the exact native rank of every Cauchy-Trace matrix. Expanding the trace polynomial binomially and reducing coefficients modulo the field characteristic $p$ via Lucas's theorem factors the matrix, up to invertible Vandermonde and diagonal transforms, into an identity tensor times a Kronecker sum of nilpotent shift derivations whose $p$-th power vanishes. Solving the leading-digit block recurrence fixes the kernel dimension at a $1/p$ fraction of matrix dimension, proving that the exact rank equals $\frac{p-1}{p} N$ across all nontrivial sizes (Theorem~\ref{thm:B.2}(a)). Over the four-element field of characteristic two, this reveals a striking contrast: the unperturbed matrix has rank only half its dimension, yet lowering its rank to logarithmic scale requires corrupting nearly three-quarters of its entries.

\subsection{Power-Residue and Paley Circulant Matrices over Prime Fields}\label{sec:4.3}

A classic question in algebraic complexity asks whether explicit \emph{circulant} (and hence Toeplitz) matrices over fixed prime fields can beat untouched-minor bounds, given that all circulant and Fourier matrices fail Valiant rigidity near linear rank \cite{DL20}. Our \emph{power-residue family} resolves this affirmatively across every prime field of order $p$. For any prime-power dimension $N$ congruent to one modulo $p$, we fix an order-$p$ multiplicative character and record in each off-diagonal entry the discrete residue index modulo $p$ of the coordinate difference, placing zero on the diagonal.

Applying the additive prime-field character to a column combination with nonzero weights between one and $p - 1$ turns the phase sum into a multiplicative character evaluated on a product of shifted linear factors. Because every root multiplicity sits strictly between one and $p - 1$, that product polynomial can never collapse into a $p$-th power, so Weil's multiplicative bound certifies character pseudorandomness with optimal constant one (Theorem~\ref{thm:B.2}(b)). Whenever dimension $N$ is prime, modular subtraction makes each row a cyclic one-step shift of the previous row, producing a deterministic polynomial-time circulant Toeplitz matrix. In characteristic two at any odd prime dimension, Euler's quadratic-residue criterion requires no generator search at all, making binary \emph{Paley circulant matrices} unconditionally strongly explicit in polylogarithmic time while beating untouched-minor bounds across all polynomial ranks below square-root dimension.

\section{Depth-Two Circuit Bounds and Methodological Operating Boundaries}\label{sec:5}

High-error superlogarithmic rigidity translates directly into unrestricted-weight depth-two circuit lower bounds while raising a deeper structural question. Does the squared-logarithmic high-error ceiling reflect proof slack, or an intrinsic wall across probe, coding, and natural-proof techniques? We derive the circuit consequences first and then map the matching methodological ceilings.

\subsection{Quantile Row Bucketing for Modulo-Threshold and Linear Circuits}\label{sec:5.1}

Consider a depth-two modulo-threshold circuit over a finite field that outputs a linear combination of $G$ bottom threshold gates with unrestricted real weights (over the binary field, this is Boolean parity-of-threshold). Although a single threshold matrix can have full algebraic rank, sorting rows along each gate's real left-hand activation score turns every column of that gate into a monotone step sequence that jumps from zero to one at most once \cite{KNR99}. Slicing the sorted rows into equal-mass quantile intervals and replacing each interval by its rightmost row confines errors for each gate to at most one jump interval per column. Summing across all $G$ gates approximates the entire circuit within target error density by a matrix of rank quadratic in $G$ (Lemma~\ref{lem:C.1}).

\begin{table*}[!t]
\centering
\caption{\textbf{Summary of CharRigid circuit lower bounds and matching methodological ceilings.} Positive character-sum results and negative barrier theorems meet along the exact same squared-logarithmic high-error and sub-square-root polynomial-rank curves.}
\label{tab:ceilings}
\vspace{4pt}
\resizebox{\textwidth}{!}{%
\begin{tabular}{@{}llll@{}}
\toprule
\textbf{Circuit or Proof Framework} & \textbf{Operating Scope} & \textbf{Certified Bound or Sharp Ceiling} & \textbf{Mechanism (Appendix)} \\
\midrule
Modulo-Threshold Circuits & Agreement $\tfrac{1}{q} + \gamma$, any weights & $G = \Omega(\sqrt{\gamma / (\log q \log(2/\gamma))}\,\log N)$ ($\Omega_\gamma(n)$ binary) & Quantile row bucketing (\ref{app:C}) \\
Depth-Two Linear Wires & Exact map $x \mapsto M x$ & $W > \tfrac{\log_2 N}{16\sqrt{\log_2 q}}\,N$ (doubles rigidity $\sqrt{\log N}$ power) & Heavy-hub rank split (\ref{app:C}) \\
Adaptive Sparse Probes & Weight $\le \Theta_q(\sqrt{N}/\log N)$ vs.\ free & Capped at $O_q((\log^2 N)/\delta)$; jumps to $\Omega_q(N)$ free & Row-Hoeffding vs.\ cosets (\ref{app:D}) \\
Incoherent Binary Pools & Pairwise overlap $\le \varepsilon$ or $\ker(L)$ & Capped at $O_\varepsilon((\log^2 N)/\delta)$; pure $\ker(L)$ gives $\le 1$ & Strict MRRW2 $<$ Sanov gap (\ref{app:D}) \\
Low-Degree \& Natural Proofs & Degree $\le \tfrac{r}{4\log_2 N}$; past $\delta r \gg \log N$ & Advantage $\le 2^{-r/2}$; reduces to single-secret \textsf{LPN} & Bipartite rank \& hybrids (\ref{app:D}) \\
Real Sign-Rank Probes & Row/col $\ell_2$-balanced; block-rank $2$ & Overlap $\le 2^{-\Omega(k)}$ all frequencies; dict.\ $\ge \binom{N}{k}$ & $3{:}1$ cosine phase trap (\ref{app:E}) \\
\bottomrule
\end{tabular}%
}
\vspace{3pt}
\par\noindent{\footnotesize \textit{Note:} Adaptive linear probe ceilings hold universally across all matrices $M \in \mathbb{F}_q^{N \times N}$ against a single sparse perturbation, while adaptive univariate-polynomial ceilings hold across all polynomials and adaptive distributions for each fixed $M$ (Appendix~\ref{app:D}, Theorem~\ref{thm:D.1}).}
\end{table*}

Colliding this low-rank bucket approximation against \CharRigid{}'s high-error rigidity yields three circuit consequences (Corollary~\ref{cor:C.2}, Table~\ref{tab:ceilings}). First, any modulo-threshold circuit achieving uniform correlation advantage $\gamma$ above random guessing on our Cauchy-Trace or power-residue families requires logarithmic gate count, rendering both families inapproximable to sublinear-gate circuits. For Boolean parity-of-threshold circuits on $n$ input bits, this proves an average-case linear gate bound without random restrictions, removing the logarithmic loss of Nisan's communication argument \cite{Nis93} and matching worst-case bounds \cite{ROS94}. Second, splitting middle-layer nodes of any depth-two linear circuit into heavy-degree hubs and sparse residual wires certifies superlinear wire count proportional to dimension times logarithmic dimension, doubling the logarithmic exponent of classical rigidity wire bounds \cite{SSS97} (while sitting below non-rigidity superconcentrator code bounds \cite{GHKPV13}). Third, quantile bucketing bounds the distributional approximate sign-rank of depth-two threshold-of-threshold circuits quadratically in gate count, reducing stronger threshold circuit lower bounds directly to super-cubic or super-quintic approximate sign-rank \cite{KW16,CTW26} (Remark~\ref{rem:C.3}). Conversely, an adjacent-difference bijection shows that single-step sparse probes using only bucketed error sparsity cannot push modulo-threshold gate bounds past twice logarithmic dimension (Proposition~\ref{prop:C.4}).

\subsection{The Square-Root Sparsity Phase Transition for Adaptive and Dense Probes}\label{sec:5.2}

Could richer correlation probes (nonlinear polynomial phases, tensor products, error-correcting code pools, or adaptive probes chosen after inspecting the target matrix and low-rank decomposition) surpass squared-logarithmic rank using edit sparsity $\delta$ alone? In Appendix~\ref{app:D} (Theorem~\ref{thm:D.1} and Propositions~\ref{prop:D.2} and~\ref{prop:D.3}), we prove that every one of these extensions hits a hard ceiling. Together, they reveal a sharp phase transition around square-root probe sparsity divided by logarithmic dimension.

\begin{enumerate}
\item \emph{Oblivious nonlinear and tensor ceilings.} Every probe distribution obeys a spectral collision floor in Equation~\eqref{eq:corr} bounded below by its maximum point mass and inverse dimension powers. Under sparse random noise, oblivious linear phases, univariate polynomial phases, product probes, and Bell-stratified diagonal tensor powers never certify rank above squared-logarithmic scale divided by error density, because high-weight probes decay exponentially while low-weight probes collide inside a small Hamming ball.
\item \emph{Adaptive sparsity phase transition.} Even an adversarial prover who inspects the target matrix, perturbation, and low-rank residual before selecting a sparse probe distribution and univariate polynomial remains locked at squared-logarithmic rank whenever probe weight stays below square-root dimension divided by logarithmic dimension. Because that sparse Hamming ball has sub-exponential cardinality, Hoeffding's inequality across independent rows controls every sparse vector simultaneously \cite{Hoe63}. Lifting the sparsity cap to a quarter of dimension, however, lets an adaptive prover pigeonhole sparse vectors into a single Hamming-ball coset of the perturbation image, jumping certified log-ratio straight to linear scale on random matrices without invoking low rank (Theorem~\ref{thm:D.1}(c) and~(d)).
\item \emph{Dense code pools and kernel duality.} Restricting dense adaptive probes to a pre-fixed pairwise-incoherent binary pool cannot bypass this ceiling either. Any incoherent probe image forms a binary error-correcting code whose maximum rate under the second McEliece-Rodemich-Rumsey-Welch linear-programming bound sits strictly below Sanov's large-deviation exponent due to a negative right derivative at the Elias-Bassalygo endpoint \cite{Bas65,MRRW77,Aal90} (Proposition~\ref{prop:D.2}). Meanwhile, sampling purely from the low-rank kernel collapses dictionary size to one, and general adaptive tilts reduce via Fourier duality to transpose preimage collisions that lose Hamming bias past logarithmic weight (Proposition~\ref{prop:D.3}).
\end{enumerate}

\subsection{Operating Boundaries: Matrix-LPN Immunity, Natural Proofs, and Real Sign-Rank}\label{sec:5.3}

Global matrix discriminators encounter an exact parallel barrier governed by planted \emph{matrix learning parity with noise} (\textsf{LPN}), defined over the binary field by adding Bernoulli noise of rate $\delta$ to a random rank-$r$ matrix product. Because typical draws have rigidity near $\delta N^2$ at rank $r$, any global invariant certifying stronger rigidity must distinguish this planted ensemble from a uniform random matrix. In Theorem~\ref{thm:D.4}, we compute the exact Fourier transform of this planted distribution at every binary mask matrix $S$.
\begin{equation}\label{eq:lpn}
\widehat{\mu}(S) \;:=\; \mathbb{E}_{M \sim U V^\top + E}\!\left[(-1)^{\langle M, S\rangle}\right]
\;=\; (1 - 2\delta)^{|S|} \cdot 2^{-r \cdot \mathrm{rank}(S)}.
\end{equation}

Interpreting any nonzero mask as a bipartite biadjacency graph without isolated vertices shows that active rows plus active columns never exceed edge count plus matrix rank, because every connected component contributes at least one rank unit while spanning its vertices. Summing squared Fourier coefficients over all masks up to degree proportional to target rank divided by logarithmic dimension bounds total low-degree chi-squared advantage exponentially close to zero unconditionally (Theorem~\ref{thm:D.4}(c)), ruling out Schatten norms, Gowers norms, and subgraph counts right up to \CharRigid{}'s probe arity. Extending to arbitrary polynomial-time natural rigidity properties \cite{RR97}, a column-hybrid reduction converts any natural distinguisher into a solver for single-secret \textsf{LPN} \cite{RWZ26,LRZ26} (Theorem~\ref{thm:D.5}). Standard decoding runs in polynomial time only when error times rank stays logarithmic (matching untouched minors), whereas \CharRigid{}'s polynomial-rank curve and constant-error squared-logarithmic rank enter superpolynomial \textsf{LPN} hardness \cite{BKW03,Lyu05,BLVW19}. Likewise, compressing non-explicit rectangular-PCP rigid tables into \textsf{P} or \textsf{NC} would collapse \textsf{NEXP} to \textsf{BPP} or \textsf{MA} and violate nondeterministic time hierarchies \cite{AC19,BHPT20,IKW02,Zak83} (Remark~\ref{rem:D.6}).

Two remaining operating boundaries clarify where new ideas are required. Over growing alphabets exceeding twice matrix dimension, classical Cauchy minors already give exact minor rigidity. Reaching Razborov communication lower bounds via Kronecker amplification instead requires super-squared-logarithmic rank-proximity products plus tensor self-reducibility absent from group-difference and circulant families \cite{Raz89,Wun12,AL25} (Remark~\ref{rem:B.3}). Over the real numbers, transferring correlation probes to approximate sign-rank confronts unconstrained entry magnitudes \cite{For02,FKL+01,HHPTZ22,CMW25,BHKR26}. Even when a low-rank real matrix has every row and column normalized to equal Euclidean norm, a three-to-one entry magnitude ratio traps paired cosine factors strictly below one across every real frequency. That magnitude spread causes exponential phase cancellation in arity alongside binomial post-sign dictionary blowup already at sign-block-rank two (Propositions~\ref{prop:E.1} and~\ref{prop:E.2}, Remark~\ref{rem:E.3}).

\begin{insightcallout}
\textup{\textcolor{accent}{\textbf{Insight 3.}}} Sparsity-only correlation probes, pre-fixed incoherent code pools, low-degree global polynomials, and efficient natural proofs all hit a shared certification ceiling where error rate times rank reaches squared-logarithmic scale. Surpassing character-sum rigidity toward Razborov or Valiant parameters requires white-box invariants that jointly exploit global low-rank structure and explicit algebraic self-reducibility beyond learning-parity hardness.
\end{insightcallout}

\section{Related Work}\label{sec:6}

\noindent\textbf{Explicit and Oracle Finite-Field Rigidity.} Untouched-minor arguments on linear and algebraic-geometry codes established the thirty-year explicit benchmark over fixed finite fields \cite{Fri93,PR94,SSS97}. Stronger bounds were known only for random binary Toeplitz ensembles above square-root rank \cite{GT18} or rectangular-PCP witnesses in \textsf{FNP} and \textsf{P}\textsuperscript{\textsf{NP}} \cite{AC19,BHPT20}. \CharRigid{} provides the first deterministic polynomial-time improvement over untouched-minor bounds across all fixed finite fields from superlogarithmic rank up to square-root times logarithmic rank.

\noindent\textbf{Algebraic Non-Rigidity vs.\ Sub-Square-Root Rigidity.} Polynomial-method decompositions showed that Walsh-Hadamard, group-difference, Fourier, circulant, and Kronecker-power matrices fail Valiant rigidity near linear rank and yield faster linear transforms \cite{AW17,DE19,DL20,Alm21,AR23}. At high error, correlation inequalities gave logarithmic-rank bounds near half error on Hadamard and inner-product matrices \cite{AL25} and squared-logarithmic rank at one-percent ternary error \cite{Alm26}. Our Cauchy-Trace and Paley circulant families bridge both regimes, showing that group-difference and circulant matrices surpass untouched-minor rigidity across all sub-square-root ranks and reach inverse-twelfth-root proximity to random guessing over every finite field.

\noindent\textbf{Bounded-Depth Circuits and Sign-Rank.} Zero-error communication complexity gives linear gate bounds for inner product against modulo-threshold circuits \cite{ROS94}, while randomized threshold communication gives sublinear average-case gate bounds losing a logarithmic factor \cite{Nis93,KNR99}. \CharRigid{} removes that logarithmic loss in the average-case setting over every finite field without random restrictions. Superlinear and super-quadratic gate bounds are known for top-threshold circuits in \textsf{P} and \textsf{E}\textsuperscript{\textsf{NP}} \cite{ACW16,KW16,Tam16,CTW26}, connecting closely to exact and approximate sign-rank \cite{FKL+01,For02,Lok09,AMY16,CM22,HHPTZ22,CMW25,BHKR26}. Meanwhile, our depth-two linear wire bound doubles the square-root logarithmic exponent of classical rigidity proofs \cite{SSS97}, complementing non-rigidity code-based wire bounds \cite{GHKPV13}.

\noindent\textbf{Natural-Proof, Coding, and Cryptographic Barriers.} Building on Razborov-Rudich natural proofs \cite{RR97} and learning-parity hardness \cite{BKW03,Lyu05,BLVW19}, recent demi-bits and planted low-rank constructions established natural-proof and proof-complexity barriers for range avoidance and rigidity \cite{RWZ26,LRZ26}. Our adaptive-probe phase transition, linear-programming code gap \cite{Bas65,MRRW77,Aal90}, and bipartite Matrix-\textsf{LPN} spectrum locate the exact quantitative wall matching \CharRigid{}'s positive bounds.

\section{Conclusion and Open Problems}\label{sec:7}

Replacing cross-characteristic sign lifting with native algebraic-curve character sums and continuous moment balancing breaks the thirty-year untouched-minor ceiling over every finite field while locating matching adaptive-probe, coding, and \textsf{LPN} limits. Four open problems define the next frontier.

\begin{enumerate}
\item \emph{Pushing explicit binary rigidity past square-root rank.} Can deterministic polynomial-time binary matrices beat three-halves-power edit bounds above square-root rank toward random-Toeplitz scaling \cite{GT18}, or surpass squared-logarithmic rank-proximity trade-offs using white-box algebraic invariants beyond low-degree polynomials?
\item \emph{Fusing self-reducibility with superlogarithmic binary rigidity.} Can an explicit self-reducible binary matrix family combine algebraic-curve character cancellation with hardness amplification \cite{AL25} to separate polynomial-hierarchy and polynomial-space communication \cite{Raz89,Wun12}?
\item \emph{Super-cubic distributional approximate sign-rank in \textsf{P}.} Can multi-scale radial normalization \cite{For02} bypass fixed-frequency cosine cancellation to prove super-cubic distributional approximate sign-rank on an explicit Boolean matrix, improving depth-two threshold gate bounds \cite{KW16,CTW26,BHKR26}?
\item \emph{Superlinear gates for unrestricted parity-of-threshold circuits.} Can multi-gate algebraic structure beyond row-bucketed error sparsity overcome the logarithmic monotone dictionary ceiling of Proposition~\ref{prop:C.4} to yield superlinear gate bounds in \textsf{P} \cite{ACW16,Tam16}?
\end{enumerate}

\appendix

\section{Preliminaries, Weighted Correlation Inequality, and Weil Bounds}\label{app:A}

For an integer $n \ge 1$, write $[n] := \{1, \dots, n\}$. Write $I_k$ and $J_k$ for the $k \times k$ identity and all-ones matrices, $\mathbf{1}_X$ for the all-ones vector on a finite set $X$, and $U_X$ for the uniform distribution on $X$. Given $f : X \times Y \to \mathcal{Y}$ (or a circuit $C$), write $M_f \in \mathcal{Y}^{X \times Y}$ for its evaluation matrix $M_f[x, y] := f(x, y)$. Let $\binom{\Omega}{k}$ denote the family of $k$-element subsets of $\Omega$, and $\mathcal{P}(\Omega)$ the simplex of probability distributions on $\Omega$. For $u, v \in \mathbb{C}^N$, write $\langle u, v\rangle := \sum_{x=1}^N \overline{u(x)}\,v(x)$ and $\|u\|_2 := \sqrt{\langle u, u\rangle}$; over $\mathbb{F}_q$, write $\langle u, v\rangle := \sum_{x=1}^N u_x v_x \in \mathbb{F}_q$ for $u, v \in \mathbb{F}_q^N$ and $\langle M, S\rangle := \sum_{x, y} M[x, y] S[x, y] \in \mathbb{F}_q$ for $M, S \in \mathbb{F}_q^{N \times N}$. For $a \in \mathbb{F}_q^Y$, set $\mathrm{supp}(a) := \{y \in Y : a_y \ne 0\}$ and $w(a) := \mathrm{wt}_{\mathrm{Ham}}(a) := |\mathrm{supp}(a)|$. Throughout the appendices, $\log_2$ and $\ln$ denote base-$2$ and natural logarithms, and we write $m_2 := \log_2 N$ (matching $m = \log_2 N$ in Section~\ref{sec:4}) so extension-field degree $m$ in $N = q^m$ remains distinct.

Let $q = p^e$ ($p$ prime, $e \ge 1$). Set $\omega := e^{2\pi i / p}$ and define the canonical nontrivial additive character $\psi_q : \mathbb{F}_q \to \mathbb{C}^\times$ by $\psi_q(z) := \omega^{\mathrm{Tr}_{\mathbb{F}_q/\mathbb{F}_p}(z)}$. Note that $\sum_{z \in \mathbb{F}_q} \psi_q(\eta z) = 0$ whenever $\eta \in \mathbb{F}_q^\times$, so $\mathbb{E}_{\eta \sim U_{\mathbb{F}_q^\times}}[\psi_q(\eta c)] = -\frac{1}{q - 1}$ for every $c \in \mathbb{F}_q^\times$. For $C \ge 1$, a matrix $M \in \mathbb{F}_q^{N \times N}$ is \emph{$C$-character-pseudorandom} if for every non-empty $S \subseteq [N]$ and every $(c_u)_{u \in S} \in (\mathbb{F}_q^\times)^S$,
\[
\left|\frac{1}{N}\sum_{x=1}^N \psi_q\!\left(\sum_{u \in S} c_u M[x, u]\right)\right| \;\le\; \frac{C |S|}{\sqrt{N}}.
\]

Given a field $\mathbb{F}$, $M \in \mathbb{F}^{X \times Y}$, and an integer $r \ge 0$, the $\mathbb{F}$-rigidity of $M$ at rank $r$ (written $R_M(r)$ in the main text when $\mathbb{F} = \mathbb{F}_q$ is clear from context) is
\[
\mathcal{R}^{\mathbb{F}}_M(r) := \min\Bigl\{\bigl|\mathrm{supp}(M - L)\bigr| \;:\; L \in \mathbb{F}^{X \times Y},\; \mathrm{rank}_{\mathbb{F}}(L) \le r\Bigr\},
\]
where $\mathrm{supp}(\Delta) := \{(x, y) \in X \times Y : \Delta[x, y] \ne 0\}$. Define $\mathrm{sign}(z) := +1$ for $z \ge 0$ and $-1$ for $z < 0$. The \emph{exact sign-rank} $\mathrm{sr}(S)$ of $S \in \{\pm 1\}^{X \times Y}$ is the minimum $\mathrm{rank}_{\mathbb{R}}(A)$ over $A \in \mathbb{R}^{X \times Y}$ with $A[x, y] \ne 0$ and $\mathrm{sign}(A[x, y]) = S[x, y]$ everywhere. For $\mu \in \mathcal{P}(X \times Y)$ and $\varepsilon \in (0, 1)$, the \emph{distributional $\varepsilon$-approximate sign-rank} of $M \in \{\pm 1\}^{X \times Y}$ is
\[
\mathrm{sr}_{\mu, \varepsilon}(M) := \min\Bigl\{\mathrm{sr}(S) \;:\; S \in \{\pm 1\}^{X \times Y},\; \Pr_{(x, y) \sim \mu}\bigl[S(x, y) \ne M(x, y)\bigr] \le \varepsilon\Bigr\}.
\]
A matrix $Q \in \{0, 1\}^{X \times Y}$ is a \emph{block matrix} if $\mathrm{supp}(Q) = \bigsqcup_\ell (R_\ell \times C_\ell)$ for pairwise disjoint row sets $R_\ell \subseteq X$ and column sets $C_\ell \subseteq Y$. The \emph{sign-block-rank} $\mathsf{br}_\pm(S)$ is the smallest $b$ with $S = \mathrm{sign}(\sum_{i=1}^b \lambda_i Q_i)$ for block matrices $Q_i$ and $\lambda_i \in \mathbb{R}$ with everywhere non-zero sum.

\begin{lemma}[Weighted Correlation Dictionary Inequality; cf.~{\cite[Lemma~2]{Alm26}}]
\label{lem:A.1}
Let $\Omega$ be a finite non-empty set, $\pi \in \mathcal{P}(\Omega)$, $N, M_{\mathrm{dict}} \ge 1$ be integers, and $s \ge 1$ be real. Suppose $\{p_\alpha\}_{\alpha \in \Omega}, \{q_\alpha\}_{\alpha \in \Omega} \subseteq \mathbb{C}^N$ satisfy $\|p_\alpha\|_2 \le 1$ and $\|q_\alpha\|_2 \le 1$ for all $\alpha \in \mathrm{supp}(\pi)$, and $|\{q_\alpha : \alpha \in \mathrm{supp}(\pi)\}| \le M_{\mathrm{dict}}$. Then
\[
\bigl|\mathbb{E}_{\alpha \sim \pi}\langle q_\alpha, p_\alpha\rangle\bigr|^{2s} \;\le\; M_{\mathrm{dict}} \cdot \max_{\gamma \in \mathrm{supp}(\pi)}\,\mathbb{E}_{\beta \sim \pi}\bigl|\langle p_\gamma, p_\beta\rangle\bigr|^s.
\]
\end{lemma}

\begin{proof}
Write $\{q_\alpha : \alpha \in \mathrm{supp}(\pi)\} = \{u_1, \dots, u_t\}$ with $1 \le t \le M_{\mathrm{dict}}$, partition $\mathrm{supp}(\pi)$ into non-empty fibers $\Omega_i := \{\alpha \in \mathrm{supp}(\pi) : q_\alpha = u_i\}$, and set $\pi_i := \sum_{\alpha \in \Omega_i} \pi(\alpha) > 0$, so $\sum_{i=1}^t \pi_i = 1$. Since $\|u_i\|_2 \le 1$, the triangle and Cauchy-Schwarz inequalities give
\[
\bigl|\mathbb{E}_{\alpha \sim \pi}\langle q_\alpha, p_\alpha\rangle\bigr|
= \left|\sum_{i=1}^t \left\langle u_i, \sum_{\alpha \in \Omega_i} \pi(\alpha) p_\alpha\right\rangle\right|
\;\le\; \sum_{i=1}^t \pi_i^{\frac{2s-1}{2s}}\left(\pi_i^{-\frac{2s-1}{2s}}\left\|\sum_{\alpha \in \Omega_i} \pi(\alpha) p_\alpha\right\|_2\right).
\]
Applying H\"older's inequality with conjugate exponents $(\frac{2s}{2s-1}, 2s)$ and raising both sides to the $2s$-th power yields
\begin{align*}
\bigl|\mathbb{E}_{\alpha \sim \pi}\langle q_\alpha, p_\alpha\rangle\bigr|^{2s}
&\;\le\; \left(\sum_{i=1}^t \pi_i\right)^{2s - 1} \sum_{i=1}^t \pi_i^{-(2s - 1)} \left\|\sum_{\alpha \in \Omega_i} \pi(\alpha) p_\alpha\right\|_2^{2s} \\
&\;\le\; \sum_{i=1}^t \pi_i \left(\sum_{\gamma, \beta \in \Omega_i} \frac{\pi(\gamma)}{\pi_i}\frac{\pi(\beta)}{\pi_i} \bigl|\langle p_\gamma, p_\beta\rangle\bigr|\right)^s.
\end{align*}
For each $i \in [t]$, Jensen's inequality for the convex map $z \mapsto z^s$ ($s \ge 1$) on $\frac{\pi|_{\Omega_i}}{\pi_i} \times \frac{\pi|_{\Omega_i}}{\pi_i}$, together with extending the inner non-negative sum over $\beta$ from $\Omega_i$ to $\Omega$, gives
\begin{align*}
\bigl|\mathbb{E}_{\alpha \sim \pi}\langle q_\alpha, p_\alpha\rangle\bigr|^{2s}
&\;\le\; \sum_{i=1}^t \frac{1}{\pi_i} \sum_{\gamma \in \Omega_i} \pi(\gamma) \sum_{\beta \in \Omega} \pi(\beta)\bigl|\langle p_\gamma, p_\beta\rangle\bigr|^s \\
&\;\le\; \sum_{i=1}^t \frac{1}{\pi_i}\left(\sum_{\gamma \in \Omega_i} \pi(\gamma)\right) \max_{\gamma' \in \mathrm{supp}(\pi)}\,\mathbb{E}_{\beta \sim \pi}\bigl|\langle p_{\gamma'}, p_\beta\rangle\bigr|^s.
\end{align*}
Since $\sum_{\gamma \in \Omega_i} \pi(\gamma) = \pi_i$ and $t \le M_{\mathrm{dict}}$, the inequality holds.
\end{proof}

\begin{fact}[Additive Simple-Pole Bound \cite{Bom66,Per69,MM91}]
\label{fact:A.2}
Let $Q = p^n$ be a prime power, $\omega := e^{2\pi i / p}$, and $\psi_Q(z) := \omega^{\mathrm{Tr}_{\mathbb{F}_Q/\mathbb{F}_p}(z)}$. Let $S_{\mathrm{pole}} \subseteq \mathbb{F}_Q$ be non-empty of size $d_{\mathrm{pole}} := |S_{\mathrm{pole}}| \ge 1$, and let $c_u \in \mathbb{F}_Q^\times$ for $u \in S_{\mathrm{pole}}$. With $0^{Q - 2} := 0$,
\[
\left|\sum_{x \in \mathbb{F}_Q} \psi_Q\!\left(\sum_{u \in S_{\mathrm{pole}}} c_u (x - u)^{Q - 2}\right)\right| \;\le\; (2 d_{\mathrm{pole}} - 2)\sqrt{Q} + d_{\mathrm{pole}} + 1.
\]
\end{fact}

\begin{proof}[Justification]
On $\mathbb{F}_Q \setminus S_{\mathrm{pole}}$, the inner sum equals $R(x) := \sum_{u \in S_{\mathrm{pole}}} \frac{c_u}{x - u} \in \mathbb{F}_Q(x)$, which is regular at $\infty$ with $R(\infty) = 0$ and has a pole of exact multiplicity $1$ at each $u \in S_{\mathrm{pole}}$. For any $h \in \overline{\mathbb{F}}_Q(x)$ and $\beta \in \overline{\mathbb{F}}_Q$, at any $u \in S_{\mathrm{pole}}$, if $h$ is regular at $u$ then $h(x)^p - h(x) + \beta$ is regular at $u$, whereas if $h$ has a pole of order $\nu \ge 1$ at $u$ then $h(x)^p - h(x) + \beta$ has pole order $p \nu \ge 2 \ne 1$ at $u$. Hence $R(x)$ is not of the degenerate Artin-Schreier form $h(x)^p - h(x) + \beta$ over $\overline{\mathbb{F}}_Q(x)$. For each nontrivial additive character $\psi_Q$, the $L$-function $L(\psi_Q \circ R, T)$ over $\mathbb{P}^1 \setminus S_{\mathrm{pole}}$ is a polynomial of degree $\sum_{u \in S_{\mathrm{pole}}}(1+1) - 2 = 2 d_{\mathrm{pole}} - 2$ whose reciprocal roots have modulus $Q^{1/2}$ \cite[Theorem~5]{Bom66}, \cite{Per69,MM91} (when $d_{\mathrm{pole}} = 1$, $R$ maps $\mathbb{P}^1(\mathbb{F}_Q) \setminus \{u_1\}$ bijectively onto $\mathbb{F}_Q$, so the projective sum equals $0$). Subtracting $x = \infty$ (where $\psi_Q(0) = 1$) and restoring the $d_{\mathrm{pole}}$ points in $S_{\mathrm{pole}}$ adds at most $1 + d_{\mathrm{pole}}$ in modulus.
\end{proof}

\begin{fact}[Multiplicative Character-Sum Bound \cite{Wei48}, {\cite[Theorem~5.41]{LN97}}]
\label{fact:A.3}
Let $Q$ be a prime power, let $\chi : \mathbb{F}_Q^\times \to \mathbb{C}^\times$ be a multiplicative character of exact order $p > 1$ (extended by $\chi(0) := 0$), and let $f \in \mathbb{F}_Q[x]$ be a polynomial having $d \ge 1$ distinct roots in $\overline{\mathbb{F}}_Q$ that is not of the form $c \cdot g(x)^p$ for any $c \in \overline{\mathbb{F}}_Q$ and $g \in \overline{\mathbb{F}}_Q[x]$. Then
\[
\left|\sum_{x \in \mathbb{F}_Q} \chi(f(x))\right| \;\le\; (d - 1)\sqrt{Q}.
\]
\end{fact}

\section{Full Proofs of Character-Sum Rigidity and Explicit Constructions}\label{app:B}

\begin{theorem}[Character-Sum Rigidity Meta-Theorem]
\label{thm:B.1}
Let $q = p^e$ be a prime power, $C \ge 1$, $N \ge 2$, and $m_2 := \log_2 N$. Assume $M \in \mathbb{F}_q^{N \times N}$ is $C$-character-pseudorandom and $\sqrt{N} \ge 640 C$.

(a) (Full-spectrum bound.) For every integer $r$ with $0 \le r \le \frac{m_2 \sqrt{N}}{400 C \log_2 q}$, setting $k := \allowbreak 2\lceil \frac{5(r \log_2 q + 1)}{m_2}\rceil \ge 2$ and $\lambda(r) := \allowbreak \frac{3}{8 k}\log_2(\frac{\sqrt{N}}{2 C k}) > 0$, we have
\[
\mathcal{R}^{\mathbb{F}_q}_M(r) \;>\; \frac{q - 1}{q}\bigl(1 - 2^{-\lambda(r)}\bigr) N^2.
\]

(b) (Polynomial-rank improvement.) Assume $m_2 \ge 40$ and $\sqrt{N} \ge 20 C m_2$ (so the rank interval below is non-empty whenever $q \le N$). For every integer $r$ with $\frac{3 m_2^2}{160 \log_2 q} \le r \le \frac{m_2 \sqrt{N}}{400 C \log_2 q}$,
\[
\mathcal{R}^{\mathbb{F}_q}_M(r) \;>\; \frac{q - 1}{q}\cdot\frac{3}{320\, r \log_2 q}\, m_2 \log_2\!\left(\frac{m_2 \sqrt{N}}{40 C\, r \log_2 q}\right) N^2.
\]
At $r = \lfloor N^\alpha\rfloor$ for any constant $\alpha \in (0, 1/2)$, this gives $\mathcal{R}^{\mathbb{F}_q}_M(r) = \Omega_q\bigl((1/2 - \alpha)\frac{N^2}{r}\log^2 N\bigr)$; at $r = \lfloor \frac{m_2\sqrt{N}}{400 C \log_2 q}\rfloor$, $\mathcal{R}^{\mathbb{F}_q}_M(r) = \Omega_{q,C}(N^{3/2})$; and for fixed $q, C$ and sufficiently large $N$ at $r = \lfloor \sqrt{N}\rfloor$, $\mathcal{R}^{\mathbb{F}_q}_M(r) = \Omega_{q,C}(N^{3/2}\log N \log\log N)$.

(c) (High-error superlogarithmic regime.) Assume $C \in [1, 2]$ and $m_2 \ge 80$. For every $\eta \in [N^{-1/12}, \frac{1}{2}]$ (equivalently $\delta = \frac{q - 1}{q}(1 - \eta)$ with $\Lambda_q(\delta) := \log_2(1/\eta) \in [1, \frac{m_2}{12}]$), any integer $0 \le r \le \frac{m_2^2}{128 \log_2(1/\eta) \log_2 q} - \frac{1}{\log_2 q}$ satisfies $\mathcal{R}^{\mathbb{F}_q}_M(r) > \frac{q - 1}{q}(1 - \eta) N^2$, and at $\eta = N^{-1/12}$ this holds for $r = \lfloor \frac{m_2 / 5 - 1}{\log_2 q}\rfloor$. For every constant error fraction $\delta \in (0, \frac{q-1}{2q}]$, setting $\eta = \frac{1}{2}$ already gives $\mathcal{R}^{\mathbb{F}_q}_M(\lfloor \frac{m_2^2}{128\log_2 q} - \frac{1}{\log_2 q}\rfloor) > \frac{q-1}{2q} N^2 \ge \delta N^2$ (rank $\Omega_q(\log^2 N)$). For fixed $q$, constant $\alpha \in (0, 1/2)$, and sufficiently large $N$ at sub-constant error $\delta = N^{-\alpha}$, Part~(b) gives $\mathcal{R}^{\mathbb{F}_q}_M(\Omega_q((1/2 - \alpha)\frac{\log^2 N}{\delta})) > \delta N^2$.
\end{theorem}

\begin{proof}
Let $q = p^e$, $C \ge 1$, $N \ge 2$, and $m_2 = \log_2 N$, and assume $M \in \mathbb{F}_q^{N \times N}$ is $C$-character-pseudorandom with $\sqrt{N} \ge 640 C$ (so $m_2 > 18$). For $\delta \in (0, \frac{q - 1}{q})$, set $\Lambda_q(\delta) := \log_2(1 / (1 - \frac{q}{q - 1}\delta)) > 0$.

We first establish a general even-sparsity rigidity step. Let $k \ge 2$ be any even integer satisfying $u := \frac{2 C k}{\sqrt{N}} \le \frac{1}{16}$ (so $L(k) := \log_2(1 / u) = \frac{1}{2} m_2 - \log_2(2 C k) \ge 4$), and let $\delta \in (0, \frac{q - 1}{q})$ satisfy $\Lambda_q(\delta) k \le \frac{3}{8} L(k)$. We claim that every $L \in \mathbb{F}_q^{N \times N}$ with $\mathrm{rank}_{\mathbb{F}_q}(L) \le r$ and $|\mathrm{supp}(M - L)| \le \delta N^2$ obeys
\[
r \log_2 q \;>\; \frac{1}{5}(m_2 - \log_2 k) k - 1 \;>\; \frac{m_2}{10} k - 1.
\]

To verify this claim, set $\Delta := M - L$ and $d_x := \frac{1}{N}|\{y \in [N] : \Delta[x, y] \ne 0\}|$, so $\bar{d} := \frac{1}{N}\sum_{x=1}^N d_x \le \delta < \frac{q - 1}{q}$. Since $k \le \frac{\sqrt{N}}{32 C} < N$, we may define the uniform probe space $\Omega := \binom{[N]}{k} \times (\mathbb{F}_q^\times)^k$ of size $|\Omega| = \binom{N}{k}(q - 1)^k$, where $\varepsilon \in (\mathbb{F}_q^\times)^k$ is indexed by $y \in A$ along the natural order of $[N]$. Identifying $\alpha = (A, \varepsilon) \in \Omega$ with $a_\alpha := \sum_{y \in A} \varepsilon_y e_y \in \mathbb{F}_q^N$, define unit vectors $q_\alpha, p_\alpha \in \mathbb{C}^N$ by $q_\alpha(x) := N^{-1/2}\psi_q((L a_\alpha)_x)$ and $p_\alpha(x) := N^{-1/2}\psi_q((M a_\alpha)_x)$. Because $L a_\alpha$ lies in the column space of $L$, $|\{q_\alpha : \alpha \in \Omega\}| \le q^r =: M_{\mathrm{dict}}$.

Sample $Y_1, \dots, Y_k \in [N]$ and $\eta_1, \dots, \eta_k \in \mathbb{F}_q^\times$ independently and uniformly, and set $Z := \frac{1}{N}\sum_{x=1}^N \prod_{j=1}^k \psi_q(\eta_j \Delta[x, Y_j])$. For fixed $x$ and $j$, $\psi_q(\eta_j \Delta[x, Y_j])$ equals $1$ with probability $1 - d_x$, and when $\Delta[x, Y_j] \ne 0$ (probability $d_x$) its conditional expectation over $\eta_j \sim U_{\mathbb{F}_q^\times}$ is $-\frac{1}{q - 1}$. Independence across $j \in [k]$ gives
\[
\mathbb{E}[Z] \;=\; \frac{1}{N}\sum_{x=1}^N \left(1 - \frac{q}{q - 1} d_x\right)^k \;\ge\; \left(1 - \frac{q}{q - 1}\bar{d}\right)^k \;\ge\; 2^{-\Lambda_q(\delta) k},
\]
using convexity of $t \mapsto (1 - \frac{q}{q - 1} t)^k$ on $\mathbb{R}$ (for even $k \ge 2$) and $1 - \frac{q}{q - 1}\bar{d} \ge 1 - \frac{q}{q - 1}\delta = 2^{-\Lambda_q(\delta)} > 0$. Let $E_{\mathrm{dist}}$ be the event that $Y_1, \dots, Y_k$ are pairwise distinct, so $\mathbb{E}[Z \mid E_{\mathrm{dist}}] = \mathbb{E}_{\alpha \in \Omega}\langle q_\alpha, p_\alpha\rangle$. Because $C \ge 1$, $L(k) \ge 4$, and $\Lambda_q(\delta) k \le \frac{3}{8} L(k)$, we have $p_0 := \Pr[\neg E_{\mathrm{dist}}] \le \binom{k}{2}\frac{1}{N} < \frac{k^2}{2 N} = \frac{u^2}{8 C^2} \le 2^{-3 - 2 L(k)}$ and
\[
\frac{p_0}{2^{-\Lambda_q(\delta) k}} \;<\; 2^{-3 - 2 L(k) + \frac{3}{8} L(k)} \;=\; 2^{-3 - \frac{13}{8} L(k)} \;\le\; 2^{-9.5}.
\]
Since $|Z| \le 1$ and $\mathbb{E}[Z] \in \mathbb{R}$, we get $(1 - p_0)\,\mathrm{Re}(\mathbb{E}[Z \mid E_{\mathrm{dist}}]) \ge \mathbb{E}[Z] - p_0 > (1 - 2^{-9.5}) 2^{-\Lambda_q(\delta) k} > 0$. Dividing by $1 - p_0 \le 1$ gives $|\mathbb{E}_{\alpha \in \Omega}\langle q_\alpha, p_\alpha\rangle| > (1 - 2^{-9.5}) 2^{-\Lambda_q(\delta) k}$.

Next, fix $\gamma = (A, \varepsilon) \in \Omega$ and consider $\beta = (A', \varepsilon') \in \Omega$. When $\beta = \gamma$, $|\langle p_\gamma, p_\gamma\rangle| = 1$, contributing probability $\frac{1}{|\Omega|} \le (\frac{k}{N})^k = 2^{-(m_2 - \log_2 k) k}$ (as $(q - 1)^k \ge 1$ and $\binom{N}{k} \ge (\frac{N}{k})^k$). When $\beta \ne \gamma$, $S := \mathrm{supp}(a_\beta - a_\gamma)$ has size $1 \le |S| \le 2k$, so $C$-character-pseudorandomness gives
\[
\bigl|\langle p_\gamma, p_\beta\rangle\bigr| \;=\; \left|\frac{1}{N}\sum_{x=1}^N \psi_q\!\left(\sum_{u \in S} (a_\beta - a_\gamma)_u M[x, u]\right)\right| \;\le\; \frac{C |S|}{\sqrt{N}} \;\le\; \frac{2 C k}{\sqrt{N}} \;=\; u \;=\; 2^{-L(k)}.
\]
Choose the real exponent
\[
s \;:=\; \frac{m_2 - \log_2 k}{L(k)}\, k.
\]
Because $C \ge 1$ and $k \ge 2$, we have $\log_2(2 C k) \ge 2 + \log_2 k > \frac{1}{2}\log_2 k$, so $L(k) = \frac{1}{2} m_2 - \log_2(2 C k) < \frac{1}{2}(m_2 - \log_2 k)$ and therefore $s > 2 k \ge 4 > 1$. Moreover, $2^{-(m_2 - \log_2 k) k} = 2^{-s L(k)} = u^s$, so $\max_{\gamma \in \Omega}\mathbb{E}_{\beta \in \Omega}|\langle p_\gamma, p_\beta\rangle|^s \le \frac{1}{|\Omega|} + u^s \le 2 \cdot 2^{-s L(k)}$. Applying Lemma~\ref{lem:A.1} with $M_{\mathrm{dict}} \le q^r$ and taking base-$2$ logarithms yields
\[
r \log_2 q \;>\; s\Bigl(L(k) - 2\Lambda_q(\delta) k - 2\log_2\bigl(\tfrac{1}{1 - 2^{-9.5}}\bigr)\Bigr) - 1.
\]
Since $2\log_2(\frac{1}{1 - 2^{-9.5}}) < 0.004$, $2\Lambda_q(\delta) k \le \frac{3}{4} L(k)$, and $L(k) \ge 4$, the parenthesized factor is at least $\frac{1}{4} L(k) - 0.004 > \frac{1}{5} L(k)$. Substituting $s = \frac{m_2 - \log_2 k}{L(k)} k$ gives $r\log_2 q > \frac{1}{5}(m_2 - \log_2 k) k - 1$, and $k < \sqrt{N}$ (from $u \le \frac{1}{16}$) gives $m_2 - \log_2 k > \frac{1}{2} m_2$, proving the claimed inequality $r\log_2 q > \frac{m_2}{10} k - 1$.

\emph{Part~(a): Full-spectrum bound.} Fix any integer $r$ with $0 \le r \le \frac{m_2\sqrt{N}}{400 C\log_2 q}$, and define the even integer
\[
k \;:=\; 2\left\lceil \frac{5(r \log_2 q + 1)}{m_2}\right\rceil \;\ge\; 2.
\]
By definition of the ceiling, $\frac{m_2}{10} k - 1 \ge r \log_2 q$. Since $m_2 > 18$ and $\sqrt{N} \ge 640 C$, we also have
\[
k \;<\; \frac{10(r\log_2 q + 1)}{m_2} + 2 \;\le\; \frac{\sqrt{N}}{40 C} + \frac{10}{18} + 2 \;<\; \frac{\sqrt{N}}{40 C} + 4 \;\le\; \frac{\sqrt{N}}{32 C},
\]
so $u = \frac{2 C k}{\sqrt{N}} \le \frac{1}{16}$ and $L(k) \ge 4$. Set $\lambda(r) := \frac{3}{8 k} L(k) = \frac{3}{8 k}\log_2(\frac{\sqrt{N}}{2 C k}) > 0$. For any perturbation of sparsity at most $\delta N^2$ with $\delta := \frac{q - 1}{q}(1 - 2^{-\lambda(r)})$, we have $\Lambda_q(\delta) k = \lambda(r) k = \frac{3}{8} L(k)$, so the even-sparsity claim would force $r \log_2 q > \frac{m_2}{10} k - 1 \ge r \log_2 q$, a contradiction. Therefore $\mathcal{R}^{\mathbb{F}_q}_M(r) > \frac{q - 1}{q}(1 - 2^{-\lambda(r)}) N^2$.

\emph{Part~(b): Polynomial-rank improvement.} Assume $m_2 \ge 40$, $\sqrt{N} \ge 20 C m_2$ (note that when $q \le N$, $\frac{m_2 \sqrt{N}}{400 C \log_2 q} - \frac{3 m_2^2}{160 \log_2 q} \ge \frac{m_2^2}{32 \log_2 q} \ge \frac{40}{32} > 1$, ensuring an integer $r$ exists; for $C \in [1, 2]$, $m_2 \ge 40$ already gives $\sqrt{N} \ge 2^{20} > 20 C m_2$), and $\frac{3 m_2^2}{160 \log_2 q} \le r \le \frac{m_2 \sqrt{N}}{400 C \log_2 q}$. For $k = 2\lceil \frac{5(r\log_2 q + 1)}{m_2}\rceil$, we have $k \ge \frac{10 r\log_2 q}{m_2} \ge \frac{3}{16} m_2$, so $L(k) < \frac{1}{2} m_2$ gives $\lambda(r) < \frac{3 m_2}{16 k} \le 1$. By concavity of $x \mapsto 1 - 2^{-x}$ on $[0, 1]$, we have $1 - 2^{-\lambda(r)} \ge \frac{1}{2}\lambda(r) = \frac{3}{16 k}\log_2(\frac{\sqrt{N}}{2 C k})$. Furthermore, since $\frac{10 r\log_2 q}{m_2} \ge \frac{3}{16} m_2 \ge 7.5 > 2.25 \ge 2 + \frac{10}{m_2}$, we have $k < \frac{10 r\log_2 q}{m_2} + \frac{10}{m_2} + 2 < \frac{20 r\log_2 q}{m_2}$. Substituting this upper bound on $k$ into $\frac{1}{2}\lambda(r)$ yields
\[
1 - 2^{-\lambda(r)} \;>\; \frac{3}{320\, r \log_2 q}\, m_2 \log_2\!\left(\frac{m_2 \sqrt{N}}{40 C\, r \log_2 q}\right),
\]
which combines with Part~(a) to give the stated bound. Notice that at $r = \lfloor \frac{m_2 \sqrt{N}}{400 C \log_2 q}\rfloor$ the argument of $\log_2$ is at least $10 > 1$, so the bound remains $\Omega_{q, C}(N^{3/2})$, while for $r = \lfloor \sqrt{N}\rfloor$ (for sufficiently large $N$ with fixed $q, C$) it yields $\Omega_{q, C}(N^{3/2}\log N \log\log N)$, and for every fixed $\alpha \in (0, 1/2)$ at $r = \lfloor N^\alpha\rfloor$ it yields $\Omega_q((1/2 - \alpha)\frac{N^2}{r}\log^2 N)$.

\emph{Part~(c): High-error superlogarithmic regime.} Assume $C \in [1, 2]$ and $m_2 \ge 80$. Fix $\eta \in [N^{-1/12}, \frac{1}{2}]$ and set $\lambda_{\mathrm{t}} := \log_2(1/\eta) \in [1, \frac{m_2}{12}]$. Consider any integer $0 \le r \le \frac{m_2^2}{128 \lambda_{\mathrm{t}} \log_2 q} - \frac{1}{\log_2 q}$. Notice first that $r \log_2 q + 1 \le \frac{m_2^2}{128} < \frac{m_2 \sqrt{N}}{400 C}$ since $m_2 \ge 80$ and $C \le 2$ (as $\sqrt{N} \ge 2^{40} \gg 7 m_2$), so $r$ lies in the range of Part~(a) with $k = 2\lceil X\rceil$, $X := \frac{5(r\log_2 q + 1)}{m_2} \le \frac{5 m_2}{128\lambda_{\mathrm{t}}}$. We verify $\lambda(r) \ge \lambda_{\mathrm{t}}$ in both cases:
\begin{itemize}
\item If $X \le 1$, then $k = 2$ and $L(2) = \frac{1}{2} m_2 - \log_2(4 C) \ge \frac{1}{2} m_2 - 3$, so $\lambda(r) = \frac{3}{16} L(2) \ge \frac{3}{32} m_2 - \frac{9}{16} > \frac{m_2}{12} \ge \lambda_{\mathrm{t}}$ because $m_2 \ge 80$.
\item If $X > 1$, then $k = 2\lceil X\rceil < 4 X \le \frac{5 m_2}{32\lambda_{\mathrm{t}}} \le \frac{5 m_2}{32}$ (since $\lambda_{\mathrm{t}} \ge 1$). Because $C \le 2$ and $m_2 \ge 80$ satisfy $\frac{1}{12} m_2 > \log_2(\frac{5}{8} m_2)$ (at $m_2 = 80$, $80/12 > 6.66 > 5.65 > \log_2 50$), we have $L(k) \ge \frac{1}{2} m_2 - \log_2(\frac{5}{8} m_2) > \frac{5}{12} m_2$, and hence $\lambda(r) = \frac{3}{8 k} L(k) > \frac{3}{8 \cdot \frac{5 m_2}{32\lambda_{\mathrm{t}}}} \cdot \frac{5}{12} m_2 = \lambda_{\mathrm{t}}$.
\end{itemize}
Thus $1 - 2^{-\lambda(r)} \ge 1 - \eta$, and Part~(a) gives $\mathcal{R}^{\mathbb{F}_q}_M(r) > \frac{q-1}{q}(1 - \eta) N^2$. At the boundary $\eta = N^{-1/12}$ ($\lambda_{\mathrm{t}} = \frac{m_2}{12}$) and $r = \lfloor \frac{m_2 / 5 - 1}{\log_2 q}\rfloor$, we have $r \log_2 q + 1 \le \frac{m_2}{5}$ and hence $X \le 1$ directly, so $k = 2$ and $\lambda(r) > \frac{m_2}{12}$. Taking $\eta = \frac{1}{2}$ gives the bound at every constant error $\delta \in (0, \frac{q-1}{2q}]$, while for $\delta = N^{-\alpha}$ ($\alpha \in (0, 1/2)$) and fixed $q, C$, setting $r = \lfloor \frac{3(q-1)}{640 q}(1/2 - \alpha)\frac{m_2^2 N^\alpha}{\log_2 q}\rfloor$ in Part~(b) yields $\mathcal{R}^{\mathbb{F}_q}_M(r) > \frac{q-1}{q}\cdot \frac{3}{320\, r \log_2 q} m_2 \cdot (\frac{1}{2} - \alpha) m_2 (1 - o(1)) N^2 > \delta N^2$ for sufficiently large $N$.
\end{proof}

Under the convention $0^{q^m - 2} := 0$ in $\mathbb{F}_{q^m}$, define the $N \times N$ ($N = q^m$) \emph{Cauchy-Trace matrix} $M_{\mathrm{CT}}^{(q)} \in \mathbb{F}_q^{\mathbb{F}_{q^m} \times \mathbb{F}_{q^m}}$ by
\[
M_{\mathrm{CT}}^{(q)}[x, y] \;:=\; \mathrm{Tr}_{\mathbb{F}_{q^m}/\mathbb{F}_q}\!\left((x - y)^{q^m - 2}\right), \qquad x, y \in \mathbb{F}_{q^m}.
\]
For a prime $p \ge 2$ and a prime power $Q$ with $p \mid (Q - 1)$, set $N := Q$, fix an element $\zeta \in \mathbb{F}_Q^\times$ of multiplicative order $p$, and define the order-$p$ multiplicative character $\chi = \chi_\zeta : \mathbb{F}_Q^\times \to \{\omega^0, \dots, \omega^{p-1}\}$ ($\omega = e^{2\pi i / p}$) and discrete-index map $\mathrm{ind}_\chi : \mathbb{F}_Q \to \mathbb{F}_p$ by $z^{(Q-1)/p} = \zeta^{\mathrm{ind}_\chi(z)}$ for $z \in \mathbb{F}_Q^\times$ (so $\chi(z) = \omega^{\mathrm{ind}_\chi(z)}$) and $\mathrm{ind}_\chi(0) := 0$. Define the $N \times N$ \emph{power-residue matrix} $M_{\mathrm{PR}}^{(p)} \in \mathbb{F}_p^{\mathbb{F}_Q \times \mathbb{F}_Q}$ by
\[
M_{\mathrm{PR}}^{(p)}[x, y] \;:=\; \mathrm{ind}_\chi(x - y), \qquad x, y \in \mathbb{F}_Q.
\]
When $p = 2$ and $N = Q$ is any odd prime, this is the binary \emph{Paley quadratic-residue matrix} $M_{\mathrm{Paley}}[x, y] = \mathbf{1}[(x - y)^{(N-1)/2} \equiv -1 \pmod N] \in \mathbb{F}_2^{N \times N}$.

\begin{theorem}[Explicit Character-Pseudorandom Constructions]
\label{thm:B.2}
(a) (Cauchy-Trace matrices over $\mathbb{F}_q$.) For every prime power $q = p^e$ ($p$ prime, $e \ge 1$) and integer $m \ge 1$ ($N = q^m$), each $c \in \mathbb{F}_q$ appears $N/q$ times in every row and every column of $M_{\mathrm{CT}}^{(q)}$. Its exact $\mathbb{F}_q$-rank equals $2$ when $(q, m) = (2, 1)$, and for all $(q, m) \ne (2, 1)$ depends only on the characteristic $p$:
\[
\mathrm{rank}_{\mathbb{F}_q}\!\left(M_{\mathrm{CT}}^{(q)}\right) \;=\; \frac{p - 1}{p}\, N \;=\; (p - 1) p^{em - 1}.
\]
For every fixed $q$, $M_{\mathrm{CT}}^{(q)}$ is $2$-character-pseudorandom over $\mathbb{F}_q$ and strongly explicit: given $(x, y) \in \mathbb{F}_q^m \times \mathbb{F}_q^m$, each entry $M_{\mathrm{CT}}^{(q)}[x, y]$ is computable in deterministic $\mathrm{poly}(\log N)$ time using \cite{Sho90} and Frobenius subfield linear algebra. For growing $q$, the same deterministic $\mathrm{poly}(\log N)$ entry bound holds given a degree-$e m$ irreducible polynomial over $\mathbb{F}_p$ as $O(\log N)$-bit per-length advice (since \cite{Sho90} runs in $\mathrm{poly}(p, e m)$ time). Hence $M_{\mathrm{CT}}^{(q)}$ satisfies Theorem~\ref{thm:B.1} with $C = 2$.

(b) (Paley and power-residue circulant matrices over $\mathbb{F}_p$.) For every prime $p \ge 2$ and prime power $N = Q$ with $p \mid (Q - 1)$, each row and column of $M_{\mathrm{PR}}^{(p)}$ contains $1 + \frac{N-1}{p}$ zeros and $\frac{N-1}{p}$ copies of each $c \in \mathbb{F}_p^\times$. The matrix $M_{\mathrm{PR}}^{(p)}$ is $1$-character-pseudorandom over $\mathbb{F}_p$, so it satisfies Theorem~\ref{thm:B.1} with $C = 1$. Whenever $N = Q$ is prime ($N \equiv 1 \pmod p$), choosing $\zeta := g^{(N-1)/p} \bmod N$ for the least $g \in \{2, \dots, N - 1\}$ with $g^{(N-1)/p} \not\equiv 1 \pmod N$ makes $M_{\mathrm{PR}}^{(p)}$ a circulant (and hence Toeplitz) matrix over $\mathbb{F}_p$, computable deterministically in $O(N^2 \log p + N \log^3 N) = \mathrm{poly}(N)$ bit operations for arbitrary $p \mid (N - 1)$. For fixed $p \ge 3$ and prime $N \equiv 1 \pmod p$, evaluating a single entry takes deterministic $\mathrm{poly}(\log N)$ time given an order-$p$ element $\zeta \in \mathbb{F}_N^\times$ as $O(\log N)$-bit per-length advice ($\mathsf{P}/\log$, or unconditionally in $\mathsf{P}$ under GRH). Unconditionally without advice, $M_{\mathrm{Paley}}$ ($p = 2$, odd prime $N$) is strongly explicit in deterministic $\mathrm{poly}(\log N)$ time via Euler's criterion ($\zeta = -1$), and for any fixed prime $p \ge 3$ and $Q = r^t$ with fixed prime $r \equiv 1 \pmod p$, $M_{\mathrm{PR}}^{(p)}$ is strongly explicit in deterministic $\mathrm{poly}(\log N)$ time via \cite{Sho90}.
\end{theorem}

\begin{proof}
\emph{Part~(a): Cauchy-Trace matrices over every $\mathbb{F}_q$.} Let $q = p^e$ ($p$ prime, $e \ge 1$), $m \ge 1$, and $N = q^m = p^{em}$. Under $0^{q^m - 2} = 0$, the inversion map $z \mapsto z^{q^m - 2}$ is a bijection on $\mathbb{F}_{q^m}$. Since $\mathrm{Tr}_{\mathbb{F}_{q^m}/\mathbb{F}_q}(z) = \sum_{j=0}^{m-1} z^{q^j}$ has degree $q^{m-1} < q^m$, it is a non-zero surjective $\mathbb{F}_q$-linear functional on $\mathbb{F}_{q^m}$, so $|\mathrm{Tr}_{\mathbb{F}_{q^m}/\mathbb{F}_q}^{-1}(c)| = q^{m-1} = N/q$ for every $c \in \mathbb{F}_q$. Because $y \mapsto x - y$ and $x \mapsto x - y$ permute $\mathbb{F}_{q^m}$, every $c \in \mathbb{F}_q$ appears $N/q$ times in each row and column of $M_{\mathrm{CT}}^{(q)}$.

For the exact $\mathbb{F}_q$-rank, when $(q, m) = (2, 1)$, $M_{\mathrm{CT}}^{(2)} = \bigl(\begin{smallmatrix}0 & 1 \\ 1 & 0\end{smallmatrix}\bigr)$ has rank $2$. Assume henceforth that $(q, m) \ne (2, 1)$. Since matrix rank is invariant under field extension, $\mathrm{rank}_{\mathbb{F}_q}(M_{\mathrm{CT}}^{(q)}) = \mathrm{rank}_{\mathbb{F}_{q^m}}(M_{\mathrm{CT}}^{(q)})$. For each $j \in \{0, \dots, m - 1\}$, set $E_j := (p^{em} - 1) - p^{ej}$. When $m = 1$ ($q \ge 3$), $E_0 = q - 2 \ge 1$; when $m \ge 2$, $E_j \ge p^{em} - 1 - p^{e(m-1)} \ge 1$. Because $(q^m - 2) q^j \equiv E_j \pmod{q^m - 1}$ and $0^{E_j} = 0$, we have for all $x, y \in \mathbb{F}_{q^m}$,
\[
M_{\mathrm{CT}}^{(q)}[x, y] \;=\; \sum_{j=0}^{m-1} (x - y)^{E_j} \;=\; \sum_{j=0}^{m-1} \sum_{a + b = E_j} \binom{E_j}{a} x^a (-y)^b.
\]
Write each $0 \le a \le N - 1$ in base $p$ as $a = \sum_{t=0}^{em-1} a_t p^t$ ($a_t \in \{0, \dots, p - 1\}$). Because $E_j$ has base-$p$ digit $p - 2$ at index $t = e j$ and $p - 1$ at every $t \ne e j$, Lucas's theorem modulo $p$ together with $\binom{p-1}{d} \equiv (-1)^d \pmod p$ and $\binom{p-2}{d} \equiv (-1)^d (d + 1)\mathbf{1}[d \le p - 2] \pmod p$ yields
\[
\binom{E_j}{a} \;\equiv\; (-1)^{\sum_{t=0}^{em-1} a_t} (a_{ej} + 1)\mathbf{1}[a_{ej} \le p - 2] \pmod p,
\]
with $b = E_j - a$ and reversed column index $b' := (N - 1) - b = a + p^{ej}$ whenever $a_{ej} \le p - 2$. Let $V[x, a] := x^a$ ($x^0 := 1$) be the invertible $\mathbb{F}_{q^m}$-Vandermonde matrix, $D_{\mathrm{row}}[a, a] := (-1)^{\sum_t a_t}$, $D_{\mathrm{col}}[b, b] := (-1)^b$, and $\Pi_{\mathrm{rev}}[b', b] := \mathbf{1}[b' = (N - 1) - b]$. Factoring out these invertible matrices gives
\[
M_{\mathrm{CT}}^{(q)} \;=\; V D_{\mathrm{row}} \widetilde{U}_{p, e, m} \Pi_{\mathrm{rev}} D_{\mathrm{col}} V^\top,
\]
where $\widetilde{U}_{p, e, m} \in \mathbb{F}_p^{N \times N}$ acts on $(\mathbb{F}_p^p)^{\otimes em}$ as the sum over $j \in \{0, \dots, m - 1\}$ of the $p \times p$ nilpotent shift derivation $S_p$ ($(S_p)_{d, d+1} := d + 1$ for $0 \le d \le p - 2$ and $0$ elsewhere, $S_p^p = 0$) on tensor factor $t = e j$ and the identity on all other $e m - 1$ tensor factors. Permuting the $e m$ tensor coordinates to group the $m$ active digits $(a_{e(m-1)}, a_{e(m-2)}, \dots, a_0)$ first and the $(e - 1)m$ remaining digits second makes $\widetilde{U}_{p, e, m}$ permutation-similar to $U_p^{(m)} \otimes I_{p^{(e-1)m}}$, where
\[
U_p^{(m)} \;:=\; \sum_{j=0}^{m-1} I_p^{\otimes (m - 1 - j)} \otimes S_p \otimes I_p^{\otimes j} \;\in\; \mathbb{F}_p^{p^m \times p^m}.
\]
Writing $U_p^{(m)} = S_p \otimes I_{p^{m-1}} + I_p \otimes B_{m-1}$ along the leading active digit $d \in \{0, \dots, p - 1\}$ (with $B_0 := 0$ for $m = 1$, and $B_{m-1}$ a sum of $m - 1$ commuting Kronecker factors of $S_p$ for $m \ge 2$, hence $B_{m-1}^p = 0$ in characteristic $p$), the system $U_p^{(m)} v = 0$ for $v = (v_0, \dots, v_{p-1})^\top$ reads $(d + 1) v_{d+1} + B_{m-1} v_d = 0$ ($0 \le d \le p - 2$) and $B_{m-1} v_{p-1} = 0$. Since $1, \dots, p - 1 \in \mathbb{F}_p^\times$, each $v_0 \in \mathbb{F}_p^{p^{m-1}}$ uniquely determines $v_{d+1} = -(d + 1)^{-1} B_{m-1} v_d$ and satisfies
\[
B_{m-1} v_{p-1} \;=\; (-1)^{p-1}\bigl((p - 1)!\bigr)^{-1} B_{m-1}^p v_0 \;=\; 0.
\]
Thus $\dim_{\mathbb{F}_p}\ker(U_p^{(m)}) = p^{m-1}$ and $\mathrm{rank}_{\mathbb{F}_p}(U_p^{(m)}) = (p - 1) p^{m-1}$; multiplying by the identity-factor rank $p^{(e-1)m}$ gives $\mathrm{rank}_{\mathbb{F}_q}(M_{\mathrm{CT}}^{(q)}) = \frac{p - 1}{p} N$.

To verify $2$-character-pseudorandomness of $M_{\mathrm{CT}}^{(q)}$, let $S \subseteq \mathbb{F}_{q^m}$ be non-empty of size $d := |S| \ge 1$ and let $c_u \in \mathbb{F}_q^\times \subseteq \mathbb{F}_{q^m}^\times$ for $u \in S$. By $\mathbb{F}_q$-linearity and trace transitivity ($\mathrm{Tr}_{\mathbb{F}_q/\mathbb{F}_p} \circ \mathrm{Tr}_{\mathbb{F}_{q^m}/\mathbb{F}_q} = \mathrm{Tr}_{\mathbb{F}_{q^m}/\mathbb{F}_p}$),
\[
\mathrm{Tr}_{\mathbb{F}_q/\mathbb{F}_p}\!\left(\sum_{u \in S} c_u M_{\mathrm{CT}}^{(q)}[x, u]\right) \;=\; \mathrm{Tr}_{\mathbb{F}_{q^m}/\mathbb{F}_p}\!\left(\sum_{u \in S} c_u (x - u)^{q^m - 2}\right).
\]
If $d + 1 \le 2\sqrt{N}$, Fact~\ref{fact:A.2} with $Q = q^m = N$ bounds the average modulus by $\frac{(2 d - 2)\sqrt{N} + d + 1}{N} \le \frac{2 d}{\sqrt{N}}$; if $d + 1 > 2\sqrt{N}$, then $\frac{2 d}{\sqrt{N}} > 4 - \frac{2}{\sqrt{N}} \ge 2 > 1$, so the trivial bound $1$ is already below $\frac{2 d}{\sqrt{N}}$. Thus $M_{\mathrm{CT}}^{(q)}$ is $2$-character-pseudorandom over $\mathbb{F}_q$. For explicitness when $q$ is fixed, Shoup's algorithm \cite{Sho90} finds an irreducible polynomial of degree $e m$ over $\mathbb{F}_p$ in deterministic $\mathrm{poly}(e m) = \mathrm{poly}(\log N)$ time, constructing $\mathbb{F}_{q^m}$. Evaluating $z \mapsto z^q$ on an $\mathbb{F}_p$-basis of $\mathbb{F}_{q^m}$ via repeated $p$-th powering and solving $(z^q - z = 0)$ over $\mathbb{F}_p$ explicitly identifies the $e$-dimensional subfield $\mathbb{F}_q \subseteq \mathbb{F}_{q^m}$ in $\mathrm{poly}(\log N)$ time, after which $(x - y)^{q^m - 2}$ and $\mathrm{Tr}_{\mathbb{F}_{q^m}/\mathbb{F}_q}$ take $O(\log N)$ operations in $\mathbb{F}_{q^m}$ (and the same applies for growing $q$ once an irreducible polynomial defining $\mathbb{F}_{q^m}$ over $\mathbb{F}_p$ is given). Applying Theorem~\ref{thm:B.1} with $C = 2$ proves Part~(a).

\emph{Part~(b): Paley and power-residue matrices over $\mathbb{F}_p$.} Let $p \ge 2$ be prime and $N = Q$ be a prime power with $p \mid (Q - 1)$, with multiplicative character $\chi : \mathbb{F}_Q^\times \to \{\omega^0, \dots, \omega^{p-1}\}$ of exact order $p$. Since $\chi$ is a surjective homomorphism onto the $p$ roots of unity, $\chi^{-1}(\omega^c)$ has size $\frac{N - 1}{p}$ for each $c \in \mathbb{F}_p$; adding $z = 0$ (where $\mathrm{ind}_\chi(0) := 0$) and permuting via $x - y$ shows that every row and column of $M_{\mathrm{PR}}^{(p)}$ contains $1 + \frac{N - 1}{p}$ zeros and $\frac{N - 1}{p}$ copies of each $c \in \mathbb{F}_p^\times$.

For $1$-character-pseudorandomness, let $S \subseteq \mathbb{F}_Q$ be non-empty of size $d := |S| \ge 1$ and let $(c_u)_{u \in S} \in (\mathbb{F}_p^\times)^S$, represented as integers $c_u \in \{1, \dots, p - 1\}$. Define $f_S(x) := \prod_{u \in S} (x - u)^{c_u} \in \mathbb{F}_Q[x]$. For every $x \in \mathbb{F}_Q \setminus S$, multiplicativity of $\chi$ gives $\omega^{\sum_{u \in S} c_u M_{\mathrm{PR}}^{(p)}[x, u]} = \chi(f_S(x))$, while at the $d$ points $x \in S$ we have $|\omega^{\sum_u c_u M_{\mathrm{PR}}^{(p)}[x, u]} - \chi(f_S(x))| = 1$ (since $\chi(0) = 0$). Because $S$ has $d \ge 1$ distinct roots in $\mathbb{F}_Q$ and every multiplicity $c_u \in \{1, \dots, p - 1\}$ is strictly between $0$ and $p$, $f_S(x)$ cannot equal $c \cdot g(x)^p$ for any $c \in \overline{\mathbb{F}}_Q$ and $g \in \overline{\mathbb{F}}_Q[x]$. Applying Fact~\ref{fact:A.3} and adding back the $d$ points of $S$ yields
\[
\left|\frac{1}{N}\sum_{x \in \mathbb{F}_Q} \omega^{\sum_{u \in S} c_u M_{\mathrm{PR}}^{(p)}[x, u]}\right| \;\le\; \frac{(d - 1)\sqrt{N} + d}{N} \;\le\; \frac{d}{\sqrt{N}}
\]
whenever $d \le \sqrt{N}$ (and for $d > \sqrt{N}$, $\frac{d}{\sqrt{N}} > 1$ exceeds the trivial bound $1$). Thus $M_{\mathrm{PR}}^{(p)}$ is $1$-character-pseudorandom over $\mathbb{F}_p$, and Theorem~\ref{thm:B.1} applies with $C = 1$.

Finally, whenever $N = Q$ is prime ($N \equiv 1 \pmod p$), identifying $\mathbb{F}_N$ with $\{0, 1, \dots, N - 1\}$ modulo $N$ gives $M_{\mathrm{PR}}^{(p)}[x, y] = \mathrm{ind}_\chi((x - y) \bmod N)$, so each row is a one-step cyclic right shift of the preceding row and $M_{\mathrm{PR}}^{(p)}$ is circulant (and hence Toeplitz). Given $\zeta \in \mathbb{F}_Q^\times$ of order $p$, for fixed $p$ a single entry $\mathrm{ind}_\chi(z)$ is evaluated in $\mathrm{poly}(\log N)$ time by computing $z^{(Q-1)/p} \in \{1, \zeta, \dots, \zeta^{p-1}\}$ and matching against the $p$ powers of $\zeta$. For $p = 2$, $\zeta = -1$ requires no search, so $M_{\mathrm{Paley}}$ is strongly explicit at every odd prime $N$ via Euler's criterion $(x - y)^{(N-1)/2} \bmod N$. For fixed $p \ge 3$ and $Q = r^t$ ($r \equiv 1 \pmod p$ fixed), \cite{Sho90} constructs $\mathbb{F}_{r^t}$ in $\mathrm{poly}(\log N)$ time and $\zeta$ lies in the constant-size subfield $\mathbb{F}_r^\times$. For arbitrary prime $p \mid (N - 1)$ and prime $N$, testing $g = 2, 3, \dots$ until $g^{(N-1)/p} \not\equiv 1 \pmod N$ finds $\zeta := g^{(N-1)/p} \bmod N$ in at most $\frac{N - 1}{p} + 1 \le N$ exponentiations ($O(N\log^3 N)$ bit operations). Tabulating a size-$N$ direct-address array $T[\zeta^c \bmod N] := c$ for $0 \le c < p$ in $O(p\log^2 N)$ bit operations, evaluating the first circulant row via $N - 1$ modular exponentiations and $O(1)$ table lookups in $O(N\log^3 N)$ bit operations, and cyclically shifting across all $N$ rows constructs $M_{\mathrm{PR}}^{(p)}$ deterministically in $O(N^2 \log p + N \log^3 N) = \mathrm{poly}(N)$ bit operations.
\end{proof}

\begin{remark}[Regime Crossover, Non-Prime Characteristic, and Kronecker Amplification]
\label{rem:B.3}
Classical untouched-minor bounds \cite{Fri93,PR94,SSS97} give $\mathcal{R}^{\mathbb{F}_q}_M(r) = \Omega_q(\frac{N^2}{r}\log\frac{N}{r})$ over fixed $\mathbb{F}_q$, which falls to $r = O_q(\frac{\log N}{\delta})$ at fixed $\delta > 0$. Theorems~\ref{thm:B.1} and~\ref{thm:B.2} surpass this bound across every rank $r \in [\omega_q(\log N), o_{q, C}(\sqrt{N}\log N)]$, crossing near $r = \Theta_{q, C}(\sqrt{N}\log N)$ ($\delta = \Theta_{q, C}(N^{-1/2}/\log N)$) where both yield $\Omega_q(N^{3/2})$. At $q = 4$, $M_{\mathrm{CT}}^{(4)}$ has $\mathbb{F}_4$-rank $\frac{1}{2}N$ (below $\frac{3}{4}N$, since $\frac{p-1}{p} = \frac{1}{2}$ in characteristic $p = 2$), yet its $\mathbb{F}_4$-rigidity still exceeds $\frac{3}{4}(1 - N^{-1/12})N^2$ at rank $\Omega(\log N)$; by \cite{DE19,DL20}, both $M_{\mathrm{CT}}^{(q)}$ and prime-order circulant $M_{\mathrm{PR}}^{(p)}$ fail to be Valiant-rigid at rank $N^{1-\Omega(1)}$. Note also that the $\Theta(\log N)$ polynomial-rank gain, superlogarithmic high-error rank, and non-trivial circuit bounds of Corollary~\ref{cor:C.2} operate in the small-field regime $\log_2 q = o(\log N)$ ($m = \omega(1)$ in $N = q^m$); when $\log_2 q = \Theta(\log N)$ (such as MDS Cauchy matrices $M_{\mathrm{CT}}^{(q)}$ at $m = 1$, $N = q$), the $\frac{1}{\log_2 q}$ factors reduce Theorem~\ref{thm:B.1}(b) to $\Omega(\frac{N^2}{r}\log\frac{N}{r})$ and Theorem~\ref{thm:B.1}(c) to $r = O(1)$, whereas Cauchy MDS minors already give exact rigidity $(N - r)^2$ over $|\mathbb{F}| \ge 2N$. Finally, comparing with Alman and Liang's hardness amplification theorem \cite[Theorem~1.7]{AL25} clarifies the remaining gap to $\mathsf{PH}^{cc} \ne \mathsf{PSPACE}^{cc}$ \cite{Raz89,Wun12}: amplifying a Kronecker power $A^{\otimes m}$ ($A \in \{\pm 1\}^{d \times d}$ with $\mathrm{rank}_{\mathbb{F}_p}(A) > 1$ for odd $p \ge 3$, or $\{0, 1\}$ Majority powers over $\mathbb{F}_2$) requires Boolean-rigidity parameters $r = m^{1+\varepsilon}$ and proximity $2^{-m / 2^{(\log m)^{o(1)}}}$, i.e., $r\log(1/\eta) = \omega(\log^2 N)$ on a tensor power, whereas Theorems~\ref{thm:B.1} and~\ref{thm:B.2} reach $r\log(1/\eta) = \Theta(\log^2 N)$ on non-Kronecker matrices.
\end{remark}

\begin{proposition}[Centered Uniform-$\mathbb{F}_3$ Probes on $H_m$ and Single-Collision Obstruction]
\label{prop:B.4}
Let $N = 2^m \ge 16$, view $H_m \in \{\pm 1\}^{N \times N}$ as a matrix over $\mathbb{F}_3$ indexed by $\mathbb{F}_2^m \times \mathbb{F}_2^m$, set $Y^* := \mathbb{F}_2^m \setminus \{0\}$ ($|Y^*| = N - 1$), and let $\Pi := I_N - e_0 e_0^*$ where $e_0 := N^{-1/2}\mathbf{1}_N$ and $\omega := e^{2\pi i / 3}$. For any matrix $L \in \mathbb{F}_3^{N \times N}$ and integer $k \ge 1$, let $\pi_k$ sample $a = \sum_{j=1}^k \varepsilon_j e_{y_j} \in \mathbb{F}_3^{\mathbb{F}_2^m}$ with $y_1, \dots, y_k \sim U_{Y^*}$ and $\varepsilon_1, \dots, \varepsilon_k \sim U_{\mathbb{F}_3}$ independently, and set $p_a(x) := N^{-1/2}\omega^{(H_m a)_x}$ and $q_a(x) := N^{-1/2}\omega^{(L a)_x}$.

(a) (Centered correlation, spectrum, and error $\frac{1}{2} - N^{-c}$.) Assume $\mathrm{rank}_{\mathbb{F}_3}(L) \le r$ and $|\mathrm{supp}(H_m - L)| \le (\frac{1}{2} - \eta) N^2$ for some $\eta \in (0, \frac{1}{2}]$. Define $c_N := \frac{N/2 - 1}{N - 1} < \frac{1}{2}$ and $\rho_{\pi_k, 1} := \mathbb{E}_{a \sim \pi_k}[p_a p_a^*]$. Then
\[
\Pi \rho_{\pi_k, 1} \Pi \;=\; \frac{1 - c_N^k}{N}\,\Pi, \qquad \mathbb{E}_{a \sim \pi_1}\langle \Pi q_a, \Pi p_a\rangle \;\ge\; \eta - \frac{1}{2(N - 1)},
\]
and for every $2 \le k \le N - 1$,
\[
\mathbb{E}_{a \sim \pi_k}\langle \Pi q_a, \Pi p_a\rangle \;\ge\; \left(\frac{1}{2} + \eta - \frac{1}{2(N - 1)}\right)^k - 2^{-k} - \frac{2}{N}.
\]
In particular, taking $k = 1$ yields $3^r > \frac{1}{4} N \eta^2$ whenever $\eta \ge \frac{1}{N - 1}$, so $\mathcal{R}^{\mathbb{F}_3}_{H_m}(\lfloor \log_3(\frac{1}{4} N \eta^2)\rfloor) > (\frac{1}{2} - \eta) N^2$ for every $\eta \in [\frac{2}{\sqrt{N}}, \frac{1}{2}]$ (achieving rank $\Omega_c(\log N)$ at error $\frac{1}{2} - N^{-c}$ for any constant $c \in (0, \frac{1}{2})$).

(b) (Single-collision floor and $s$-boosting ceiling.) For every integer $k \ge 1$ and every real $s \ge 1$,
\[
\max_{\gamma \in \mathrm{supp}(\pi_k)}\,\mathbb{E}_{\beta \sim \pi_k}\bigl|\langle \Pi p_\gamma, \Pi p_\beta\rangle\bigr|^s \;\ge\; \mathbb{E}_{a, b \sim \pi_k}\bigl|\langle \Pi p_a, \Pi p_b\rangle\bigr|^s \;\ge\; \frac{2}{N - 1}\,3^{-2k}\left(\frac{3}{4}\right)^s.
\]
Consequently, for any $L \in \mathbb{F}_3^{N \times N}$, writing $\mu_k(L) := \bigl|\mathbb{E}_{a \sim \pi_k}\langle \Pi q_a, \Pi p_a\rangle\bigr|$, the centered Lemma~\ref{lem:A.1} ratio obeys
\[
\frac{\bigl|\mathbb{E}_{a \sim \pi_k}\langle \Pi q_a, \Pi p_a\rangle\bigr|^{2s}}{\max_{\gamma \in \mathrm{supp}(\pi_k)} \mathbb{E}_{\beta \sim \pi_k}\bigl|\langle \Pi p_\gamma, \Pi p_\beta\rangle\bigr|^s} \;\le\; \frac{N - 1}{2}\,3^{2k}\left(\frac{4\,\mu_k(L)^2}{3}\right)^s \qquad \forall\, s \ge 1.
\]
Whenever $\mu_k(L) \le \frac{\sqrt{3}}{2}$---in particular, for every $1 \le k \le N - 1$ and any matrix $L \in \mathbb{F}_3^{N \times N}$ in which each row differs from $H_m$ on at least $(1 - \frac{\sqrt{3}}{2})(N - 1)$ coordinates of $Y^*$---this ratio is at most $\frac{N - 1}{2}\,3^{2k}$ for all $s \ge 1$ (and decays to $0$ as $s \to \infty$ when $\mu_k(L) < \frac{\sqrt{3}}{2}$), ruling out $s$-boosting beyond $\log_3(\frac{N - 1}{2}) + 2k$ (hence capping $O(\log N)$-arity centered probes at rank $O(\log N)$).
\end{proposition}

\begin{proof}
\emph{Part~(a).} For fixed $x, x' \in \mathbb{F}_2^m$, independence across $j \in [k]$ and $\mathbb{E}_{\varepsilon \sim U_{\mathbb{F}_3}}[\omega^{\varepsilon(u - v)}] = \allowbreak \mathbf{1}[u = v]$ give
\[
\mathbb{E}_{a \sim \pi_k}\bigl[\overline{q_a(x')}\,p_a(x)\bigr] \;=\; \frac{1}{N}\left(\Pr_{y \sim U_{Y^*}}\bigl[H_m[x, y] = L[x', y]\bigr]\right)^k \;=:\; \frac{1}{N}\, M[x, x']^k,
\]
and likewise $\rho_{\pi_k, 1}[x, x'] = \mathbb{E}_a[p_a(x)\overline{p_a(x')}] = \frac{1}{N}(\Pr_{y \sim U_{Y^*}}[H_m[x, y] = H_m[x', y]])^k$. When $x = x'$, this diagonal entry equals $\frac{1}{N}$; when $x \ne x'$, $H_m[x, \cdot]$ and $H_m[x', \cdot]$ agree on $N/2$ coordinates including $y = 0$, hence on $\frac{N}{2} - 1$ coordinates of $Y^*$, giving $\rho_{\pi_k, 1} = \frac{1}{N}(c_N^k J_N + (1 - c_N^k) I_N)$. Since $\Pi J_N = 0$ and $\Pi^2 = \Pi$, we obtain $\Pi \rho_{\pi_k, 1} \Pi = \frac{1 - c_N^k}{N}\Pi$.

Since $\Pi$ is self-adjoint idempotent, $\langle \Pi q_a, \Pi p_a\rangle = \langle q_a, p_a\rangle - \langle q_a, e_0\rangle\langle e_0, p_a\rangle$. Write $d_x^* := \frac{1}{N-1}\sum_{y \in Y^*} \allowbreak \mathbf{1}[L[x, y] \ne H_m[x, y]] \in [0, 1]$ and $\bar{d}^* := \allowbreak \frac{1}{N}\sum_x d_x^* \le \allowbreak \frac{(1/2 - \eta)N}{N - 1} \le \allowbreak \frac{1}{2} - \eta + \frac{1}{2(N - 1)}$. Convexity of $t \mapsto (1 - t)^k$ on $[0, 1]$ for $k \ge 1$ gives
\[
\mathbb{E}_a\langle q_a, p_a\rangle \;=\; \frac{1}{N}\sum_{x \in \mathbb{F}_2^m} (1 - d_x^*)^k \;\ge\; (1 - \bar{d}^*)^k \;\ge\; \left(\frac{1}{2} + \eta - \frac{1}{2(N - 1)}\right)^k.
\]
For the subtraction term $\mathbb{E}_a[\langle q_a, e_0\rangle\langle e_0, p_a\rangle] = \frac{1}{N^2}\sum_{x, x'} M[x, x']^k$, identify $\mathbb{F}_3$ with $\{0, \pm 1\} \subseteq \mathbb{R}$ and write $\tilde{L}_{x'}(y) \in \{0, \pm 1\}$ for the real lift of $L[x', y]$. Checking $(h, \ell) \in \{\pm 1\} \times \{0, \pm 1\}$ case by case gives $\mathbf{1}[h = \ell] = \frac{\ell^2 + h\ell}{2}$, so for each $x' \in \mathbb{F}_2^m$,
\begin{align*}
M[x, x'] &\;=\; \frac{1 - \beta_{x'}}{2} + \frac{\alpha_{x'}(x)}{2}, \\
\beta_{x'} &\;:=\; 1 - \frac{1}{N - 1}\sum_{y \in Y^*} \tilde{L}_{x'}(y)^2 \in [0, 1], \qquad
\alpha_{x'}(x) \;:=\; \frac{1}{N - 1}\sum_{y \in Y^*} H_m[x, y]\tilde{L}_{x'}(y).
\end{align*}
Because every $y \in Y^*$ satisfies $\sum_{x \in \mathbb{F}_2^m} H_m[x, y] = 0$, we have $\sum_x \alpha_{x'}(x) = 0$. Extending $\tilde{L}_{x'}$ by $0$ at $y = 0$, orthogonality $H_m^\top H_m = N I_N$ gives $\sum_{x \in \mathbb{F}_2^m} \alpha_{x'}(x)^2 \le \frac{N(N - 1)}{(N - 1)^2} = \frac{N}{N - 1}$. When $k = 1$, $\frac{1}{N}\sum_x M[x, x'] = \frac{1 - \beta_{x'}}{2} \le \frac{1}{2}$, yielding $\mathbb{E}_a\langle \Pi q_a, \Pi p_a\rangle \ge \eta - \frac{1}{2(N - 1)}$. When $2 \le k \le N - 1$, expanding $(\frac{1 - \beta_{x'}}{2} + \frac{\alpha_{x'}(x)}{2})^k$ cancels the $j = 1$ term (since $\sum_x \alpha_{x'}(x) = 0$), bounds the $j = 0$ term by $2^{-k}$, and bounds the remaining terms using $\sum_x |\alpha_{x'}(x)|^j \le (\sum_x \alpha_{x'}(x)^2)^{j/2} \le (1 + \frac{1}{N-1})^{k/2} \le e^{1/2} < 2$ and $\sum_{j=2}^k \binom{k}{j} 2^{-k} < 1$:
\[
\frac{1}{N}\sum_{x \in \mathbb{F}_2^m} M[x, x']^k \;\le\; 2^{-k} + \frac{1}{N}\sum_{j=2}^k \binom{k}{j} 2^{-j} 2^{-(k-j)}\left(\frac{N}{N - 1}\right)^{j/2} \;<\; 2^{-k} + \frac{2}{N}.
\]
Averaging over $x'$ proves the lower bound on $\mathbb{E}_a\langle \Pi q_a, \Pi p_a\rangle$. When $k = 1$ and $\eta \ge \frac{1}{N - 1}$, let $\Pi_Q$ be the orthogonal projection onto $\mathrm{span}\{\Pi q_a : a \in \mathrm{supp}(\pi_1)\}$, which has rank at most $|\{\Pi q_a\}| \le |\mathrm{col}(L)| \le 3^r$. By Cauchy-Schwarz,
\begin{align*}
\left(\eta - \frac{1}{2(N - 1)}\right)^2
&\;\le\; \bigl|\mathbb{E}_{a \sim \pi_1}\langle \Pi q_a, \Pi_Q \Pi p_a\rangle\bigr|^2
\;\le\; \mathbb{E}_{a \sim \pi_1}\|\Pi_Q \Pi p_a\|_2^2 \\
&\;=\; \mathrm{Tr}(\Pi_Q \Pi \rho_{\pi_1, 1} \Pi)
\;\le\; 3^r \frac{1 - c_N}{N} \;<\; \frac{3^r}{N}.
\end{align*}
Since $\eta - \frac{1}{2(N - 1)} \ge \frac{\eta}{2}$, we obtain $3^r > \frac{1}{4} N \eta^2$; whenever $\eta \ge \frac{2}{\sqrt{N}}$ we have $\eta \ge \frac{1}{N - 1}$ (as $N \ge 16$) and $\frac{1}{4} N \eta^2 \ge 1$, establishing the stated rigidity bound.

\emph{Part~(b).} In the product space supporting $\pi_k \times \pi_k$, consider the single-collision event where $y_1 = y'_1 \in Y^*$, $\varepsilon_1 = \varepsilon'_1 \in \{\pm 1\}$, and $\varepsilon_j = \varepsilon'_j = 0$ for all $2 \le j \le k$. This event has probability $\frac{1}{N - 1}\cdot \frac{2}{9}\cdot 3^{-2(k - 1)} = \frac{2}{N - 1} 3^{-2k}$, and on it $a = b = \varepsilon_1 e_{y_1}$ is a unit-weight vector with row entries balanced in $\{\pm 1\}$ ($N/2$ copies of each). Hence $\langle e_0, p_a\rangle = \frac{\omega + \omega^2}{2} = -\frac{1}{2}$, so $\langle \Pi p_a, \Pi p_b\rangle = \|\Pi p_a\|_2^2 = 1 - \frac{1}{4} = \frac{3}{4}$. Dropping all other pairs yields the lower bound $\frac{2}{N - 1} 3^{-2k}(\frac{3}{4})^s$. Dividing $\mu_k(L)^{2s}$ by this floor yields the $\frac{N - 1}{2} 3^{2k}(\frac{4\mu_k(L)^2}{3})^s$ ceiling (and $\|\Pi p_a\|_2, \|\Pi q_a\|_2 \le 1$ allows applying Lemma~\ref{lem:A.1} directly to $(\Pi p_a, \Pi q_a)$ with $M_{\mathrm{dict}} \le 3^r$). Finally, if every row $x \in \mathbb{F}_2^m$ satisfies $d_x^* \ge 1 - \frac{\sqrt{3}}{2}$ and $1 \le k \le N - 1$, then $A := \mathbb{E}_a\langle q_a, p_a\rangle = \frac{1}{N}\sum_x (1 - d_x^*)^k \in [0, (\frac{\sqrt{3}}{2})^k] \subseteq [0, \frac{\sqrt{3}}{2}]$, while Part~(a) gives $B := \mathbb{E}_a[\langle q_a, e_0\rangle\langle e_0, p_a\rangle] = \frac{1}{N^2}\sum_{x, x'} M[x, x']^k \in [0, \frac{1}{2}]$ for $k = 1$ and $B \in [0, 2^{-k} + \frac{2}{N}) \subseteq [0, \frac{3}{8})$ for $2 \le k \le N - 1$ (since $N \ge 16$). Because $A, B \ge 0$, we obtain $\mu_k(L) = |A - B| \le \max(A, B) \le \frac{\sqrt{3}}{2}$.
\end{proof}

\section{Full Proofs of Quantile Row Bucketing and Circuit Lower Bounds}\label{app:C}

\begin{lemma}[Quantile Row Bucketing; cf.~\cite{KNR99}]
\label{lem:C.1}
Let $X, Y$ be finite non-empty sets, $G \ge 1$ be an integer, $\varepsilon \in (0, 1)$, and $T_j(x, y) = \mathbf{1}[f_j(x) + g_j(y) \ge \theta_j]$ for arbitrary functions $f_j : X \to \mathbb{R}$, $g_j : Y \to \mathbb{R}$, and $\theta_j \in \mathbb{R}$ ($j \in [G]$).

(a) For every product distribution $\mu = \mu_X \times \mu_Y \in \mathcal{P}(X \times Y)$ and real-weight top gate $C(x, y) = \mathrm{sign}(\lambda_0 + \sum_{j=1}^G \lambda_j T_j(x, y))$, we have $\mathrm{sr}_{\mu, \varepsilon}(M_C) \le \frac{2 G^2}{\varepsilon} + 3 G + 1$.

(b) When $|X| = N = 2^m$ and $\mu_X = U_X$ is uniform on $X$, every product distribution $U_X \times \mu_Y$ satisfies $\mathrm{sr}_{U_X \times \mu_Y, \varepsilon}(M_C) \le \min(N, \lfloor \frac{2 G^2}{\varepsilon}\rfloor + 1)$.

(c) For every prime power $q = p^e$ and $\mathbb{F}_q$-linear top gate $C^{(q)}(x, y) := c_0 + \sum_{j=1}^G c_j T_j(x, y) \in \mathbb{F}_q$ ($c_0, c_j \in \mathbb{F}_q$, interpreting $T_j \in \{0, 1\} \subseteq \mathbb{F}_q$) on $|X| = |Y| = N$, we have $\mathcal{R}^{\mathbb{F}_q}_{M_{C^{(q)}}}(\lfloor \frac{2 G^2}{\varepsilon}\rfloor + 3 G + 1) < \varepsilon N^2$, and when $N$ is a power of $2$ we have $\mathcal{R}^{\mathbb{F}_q}_{M_{C^{(q)}}}(\lfloor \frac{2 G^2}{\varepsilon}\rfloor + 1) < \varepsilon N^2$.
\end{lemma}

\begin{proof}
First perturb $\lambda_0$ to eliminate zero values on $\{0, 1\}^G$: set $\eta := \frac{1}{2}\min\{|\lambda_0 + \sum_{j=1}^G \lambda_j z_j| : z \in \{0, 1\}^G,\; \lambda_0 + \sum_{j=1}^G \lambda_j z_j < 0\}$ (or $\eta := 1$ if empty) and $\lambda_0' := \lambda_0 + \eta$. For every $z \in \{0, 1\}^G$, $\lambda_0' + \sum_{j=1}^G \lambda_j z_j$ is strictly non-zero and preserves the original sign under $\mathrm{sign}(0) = +1$.

For Part~(a), set $K := \lceil G / \varepsilon\rceil \ge 1$, so $1/K \le \varepsilon / G$. Let $X_{\mathrm{heavy}} := \{x \in X : \mu_X(x) \ge 1/K\}$ and $h := |X_{\mathrm{heavy}}| \le K$, so $X_{\mathrm{light}} := X \setminus X_{\mathrm{heavy}}$ satisfies $\mu_X(X_{\mathrm{light}}) \le 1 - h/K$. Fix $j \in [G]$ and order $X_{\mathrm{light}} = \{x^{(1)}, \dots, x^{(n_0)}\}$ with $f_j(x^{(1)}) \le \dots \le f_j(x^{(n_0)})$.

Partition $X_{\mathrm{light}}$ greedily from left to right into contiguous non-empty intervals $I_{j, 1}, \dots, I_{j, L_j}$ by starting a new interval whenever adding the next element would bring the current interval's $\mu_X$-mass to at least $1/K$. Each light interval satisfies $\mu_X(I_{j, a}) < 1/K$, while $\mu_X(I_{j, 2u - 1}) + \mu_X(I_{j, 2u}) \ge 1/K$ for $1 \le u \le \lfloor L_j / 2\rfloor$; hence
\[
\frac{\lfloor L_j / 2\rfloor}{K} \;\le\; \mu_X(X_{\mathrm{light}}) \;\le\; 1 - \frac{h}{K}, \qquad B_j := h + L_j \;\le\; 2 K - h + 1 \;\le\; 2 K + 1.
\]
Set $T_j^{\mathrm{approx}}(x, y) := T_j(x, y)$ for $x \in X_{\mathrm{heavy}}$, and $T_j^{\mathrm{approx}}(x, y) := T_j(x_{j, a}^*, y)$ for $x \in I_{j, a}$, where $x_{j, a}^*$ is the rightmost element of $I_{j, a}$. For each fixed column $y \in Y$, the sequence $t \mapsto T_j(x^{(t)}, y) = \mathbf{1}[f_j(x^{(t)}) \ge \theta_j - g_j(y)] \in \{0, 1\}$ is monotone non-decreasing on $X_{\mathrm{light}}$. It jumps from $0$ to $1$ inside at most one interval $I_{j, a^*(y)}$ and agrees everywhere else with its interval endpoint, so $\Pr_{x \sim \mu_X}[T_j^{\mathrm{approx}}(x, y) \ne T_j(x, y)] \le \mu_X(I_{j, a^*(y)}) < 1/K \le \varepsilon / G$.

Define $A(x, y) := \lambda_0' + \sum_{j=1}^G \lambda_j T_j^{\mathrm{approx}}(x, y) \ne 0$. Spanning the columns of $A$ by $\mathbf{1}_X$ and the $\sum_{j=1}^G B_j$ bucket indicator vectors gives
\[
\mathrm{sr}\bigl(\mathrm{sign}(A)\bigr) \;\le\; \mathrm{rank}_{\mathbb{R}}(A) \;\le\; 1 + \sum_{j=1}^G B_j \;\le\; 1 + G(2K + 1) \;\le\; \frac{2 G^2}{\varepsilon} + 3 G + 1,
\]
and a union bound over $j \in [G]$ gives $\Pr_{(x, y) \sim \mu}[\mathrm{sign}(A(x, y)) \ne C(x, y)] < G \cdot (\varepsilon / G) = \varepsilon$.

For Part~(b), if $2^{\lceil \log_2(G/\varepsilon)\rceil} \ge N$, then $B_j = N$ via singleton rows and $\mathrm{sr}(M_C) \le N$; otherwise $K := 2^{\lceil \log_2(G/\varepsilon)\rceil} < \frac{2G}{\varepsilon}$ divides $N$. Splitting $X$ sorted by $f_j$ into $B_j = K$ equal blocks of size $N/K$ gives column error at most $\frac{(N/K) - 1}{N} < \frac{1}{K} \le \frac{\varepsilon}{G}$ and integer rank $\mathrm{rank}_{\mathbb{R}}(A) \le 1 + G K \le \lfloor \frac{2 G^2}{\varepsilon}\rfloor + 1$. Part~(c) follows analogously over $\mathbb{F}_q$ with $\mu = U_X \times U_Y$ and $A^{(q)} := c_0 + \sum_{j=1}^G c_j T_j^{\mathrm{approx}} \in \mathbb{F}_q^{X \times Y}$.
\end{proof}

\begin{corollary}[Threshold and Depth-Two Linear Circuit Lower Bounds]
\label{cor:C.2}
Let $q = p^e$ be a prime power, let $M \in \mathbb{F}_q^{X \times Y}$ ($|X| = |Y| = N$, $m_2 = \log_2 N$) be $C$-character-pseudorandom with $C \in [1, 2]$ whose $0$-gate agreement with any constant $c_0 \in \mathbb{F}_q$ is at most $\frac{1}{q} + \frac{1}{N}$ (in particular, $M = M_{\mathrm{CT}}^{(q)}$ or $M = M_{\mathrm{PR}}^{(p)}$). Consider any $\mathbb{F}_q$-valued circuit $C^{(q)}(x, y) := c_0 + \sum_{j=1}^G c_j \mathbf{1}[f_j(x) + g_j(y) \ge \theta_j]$ with $c_0, c_j \in \mathbb{F}_q$, $G$ bottom threshold gates, and arbitrary $f_j : X \to \mathbb{R}$, $g_j : Y \to \mathbb{R}$.

(a) (Average-case and sublinear-circuit inapproximability.) For any $\gamma \in (0, \frac{q-1}{q}]$ with $m_2 \ge \max(80, 12\log_2(2/\gamma))$, if $\Pr_{(x,y) \sim U_{X \times Y}}[C^{(q)}(x, y) = M[x, y]] \ge \frac{1}{q} + \gamma$, then
\[
G \;>\; \frac{1}{32\sqrt{2}}\sqrt{\frac{\gamma}{\log_2 q \cdot \log_2(2/\gamma)}}\,\log_2 N.
\]
For $m_2 \ge 80$ and any gate count $G$ satisfying $x := 2048\log_2 q \cdot (G / m_2)^2 \le \frac{1}{4}$ (including every sublinear circuit $G = o(m_2 / \sqrt{\log_2 q})$), every such circuit has uniform agreement strictly less than $\frac{1}{q} + \max(2 x \log_2(2/x), 2 N^{-1/12})$ with $M$.

(b) (Boolean $\mathsf{MOD}_2 \circ \mathsf{THR}_n$.) When $q = 2$ on $M_{\mathrm{CT}}^{(2)}$ ($N = 2^m$, $n = 2m$ bits, under $U_{\{0,1\}^n}$) or $M_{\mathrm{Paley}}$ (odd prime $N$, $n = 2\lceil \log_2 N\rceil$ bits encoding $\mathbb{F}_N \times \mathbb{F}_N$, under the uniform domain distribution $U_{\mathbb{F}_N \times \mathbb{F}_N}$), any arbitrary-weight $\mathsf{MOD}_2 \circ \mathsf{THR}_n$ circuit achieving agreement $\frac{1}{2} + \gamma$ requires $G = \Omega_\gamma(n)$ bottom gates, and any exact circuit computing $M_{\mathrm{CT}}^{(2)}$ or $M_{\mathrm{Paley}}$ on its domain for $m_2 \ge 80$ satisfies $G \ge \frac{\sqrt{6}}{40} m_2 - 1$.

(c) (Rigidity-based depth-two linear circuit wires.) Assume $m_2 \ge 80$. Any depth-two linear circuit over $\mathbb{F}_q$ (with arbitrary linear gates on three layers: inputs, middle layer, outputs) computing $x \mapsto M x$ requires strictly more than $\frac{m_2}{16\sqrt{\log_2 q}}\, N$ wires (non-trivial for $\log_2 q < \frac{m_2^2}{256}$, and $\Omega_q(N\log N)$ for fixed $q$).
\end{corollary}

\begin{proof}
\emph{Part~(a).} Suppose $\Pr_{(x, y) \sim U_{X \times Y}}[C^{(q)}(x, y) = M[x, y]] \ge \frac{1}{q} + \gamma$ for $\gamma \in (0, \frac{q-1}{q}]$ and $m_2 \ge \max(80, 12\log_2(2/\gamma))$. Since $m_2 \ge 80$, $\gamma \ge 2 N^{-1/12} > \frac{1}{N}$, so any $0$-gate constant circuit $c_0 \in \mathbb{F}_q$ (whose agreement is at most $\frac{1}{q} + \frac{1}{N}$) cannot match this agreement; hence $G \ge 1$. Applying Lemma~\ref{lem:C.1}(c) at $\varepsilon := \frac{\gamma}{2}$ yields $A^{(q)} \in \mathbb{F}_q^{N \times N}$ with $R_{\mathrm{ckt}} := \mathrm{rank}_{\mathbb{F}_q}(A^{(q)}) \le \lfloor \frac{4 G^2}{\gamma}\rfloor + 3 G + 1$ and $|\mathrm{supp}(M_{C^{(q)}} - A^{(q)})| < \frac{\gamma}{2} N^2$. By the triangle inequality, $|\mathrm{supp}(M - A^{(q)})| < (\frac{q-1}{q} - \frac{\gamma}{2}) N^2 =: \delta N^2$.

Set $\eta := 1 - \frac{q}{q-1}\delta = \frac{q}{2(q-1)}\gamma$. Because $\frac{1}{2} < \frac{q}{2(q-1)} \le 1$ and $\gamma \in [2 N^{-1/12}, \frac{q-1}{q}]$, we have $\eta \in [N^{-1/12}, \frac{1}{2}]$ and $\log_2(1/\eta) < \log_2(2/\gamma) \le \frac{m_2}{12}$. Since $M$ is $C$-character-pseudorandom with $C \in [1, 2]$ and $\mathcal{R}^{\mathbb{F}_q}_M(R_{\mathrm{ckt}}) < \delta N^2$, Theorem~\ref{thm:B.1}(c) implies
\[
R_{\mathrm{ckt}} \log_2 q \;>\; \frac{m_2^2}{128 \log_2(1/\eta)} - 1 \;>\; \frac{m_2^2}{128\log_2(2/\gamma)} - 1 \;>\; \frac{m_2^2}{256\log_2(2/\gamma)},
\]
where the last inequality uses $\frac{m_2^2}{\log_2(2/\gamma)} \ge 12 \cdot 80 = 960 > 256$. On the circuit side, $G \ge 1$ and $\gamma < 1$ imply $R_{\mathrm{ckt}} \le \frac{4 G^2}{\gamma} + 3 G + 1 \le (\frac{4}{\gamma} + 4) G^2 < \frac{8 G^2}{\gamma}$. Combining both bounds gives $\frac{8 G^2}{\gamma}\log_2 q > \frac{m_2^2}{256\log_2(2/\gamma)}$, which yields the claimed gate lower bound.

For sublinear-circuit inapproximability, let $m_2 \ge 80$ and $x := 2048\log_2 q \cdot (G / m_2)^2 \le \frac{1}{4}$ (with $0\log_2(2/0) := 0$). When $G = 0$, constant agreement is at most $\frac{1}{q} + \frac{1}{N} < \frac{1}{q} + 2 N^{-1/12}$. Assume $G \ge 1$, and suppose for contradiction that the agreement equals $\frac{1}{q} + \gamma$ with $\gamma \ge \max(2 x\log_2(2/x), 2 N^{-1/12})$. Because $\gamma \le \frac{q-1}{q} < 1$, we must have $t := 2 x\log_2(2/x) < 1$. Moreover $\gamma \ge 2 N^{-1/12}$ implies $m_2 \ge 12\log_2(2/\gamma)$, so the first bound of Part~(a) forces $\frac{\gamma}{\log_2(2/\gamma)} < 2048\log_2 q \cdot (G/m_2)^2 = x$. Yet $u \mapsto u / \log_2(2/u)$ is strictly increasing on $(0, 1)$, and $x \le \frac{1}{4}$ implies $\log_2(2/x) \ge 3 > 1$, so $\log_2(2/t) = \log_2(\frac{1}{x\log_2(2/x)}) < \log_2(\frac{1}{x}) < 2\log_2(\frac{2}{x})$ and hence
\[
\frac{\gamma}{\log_2(2/\gamma)} \;\ge\; \frac{t}{\log_2(2/t)} \;>\; \frac{2 x \log_2(2/x)}{2 \log_2(2/x)} \;=\; x,
\]
a contradiction.

\emph{Part~(b).} The average-case $\Omega_\gamma(n)$ bound follows from Part~(a) with $q = 2$ and $n = 2\lceil m_2\rceil = \Theta(m_2)$ (on $M_{\mathrm{CT}}^{(2)}$, $X \times Y = \{0, 1\}^n$ directly; on $M_{\mathrm{Paley}}$, $X \times Y = \mathbb{F}_N \times \mathbb{F}_N \subseteq \{0, 1\}^n$, and choosing a prime $N \ge \sqrt{1 - \gamma/2}\,2^{\lceil \log_2 N\rceil}$ also transfers full-cube agreement $\frac{1}{2} + \gamma$ on any total Boolean extension to $\frac{1}{2} + \frac{\gamma}{2}$ on $U_{\mathbb{F}_N \times \mathbb{F}_N}$). Consider an exact $\mathbb{F}_2$-circuit $C^{(2)}$ computing $M \in \{M_{\mathrm{CT}}^{(2)}, M_{\mathrm{Paley}}\}$ for $m_2 \ge 80$. Because $M$ has $0$-gate agreement at most $\frac{1}{2} + \frac{1}{N} < 1$, we have $G \ge 1$. Apply Lemma~\ref{lem:C.1}(c) at $\varepsilon := \frac{1}{16}$ ($q = 2$) to obtain $R_{\mathrm{ckt}} \le 32 G^2 + 3 G + 1$ and $|\mathrm{supp}(M - A^{(2)})| < \frac{1}{16} N^2$. Set $\delta := \frac{1}{16}$, so $\Lambda_2(\frac{1}{16}) = \log_2\frac{8}{7} < \frac{1}{5}$ (as $(8/7)^5 = 32768 / 16807 < 2$), and take the even integer $k := 2\lfloor m_2 / 3\rfloor \ge 52$. Since $C \in \{1, 2\}$, $k \le \frac{2}{3} m_2$, and $m_2 \ge 80$, we have $2 C k \le \frac{8}{3} m_2$, $L(k) = \frac{1}{2} m_2 - \log_2(2 C k) \ge \frac{1}{2} m_2 - \log_2(\frac{8}{3} m_2) > \frac{2}{5} m_2$ (with $u \le 2^{-32} < \frac{1}{16}$), and $\Lambda_2(\frac{1}{16}) k < \frac{2}{15} m_2 < \frac{3}{20} m_2 < \frac{3}{8} L(k)$. Moreover $m_2 - \log_2 k \ge m_2 - \log_2 m_2 > \frac{9}{10} m_2$. Applying the even-sparsity claim inside the proof of Theorem~\ref{thm:B.1} with $k > \frac{2}{3} m_2 - 2$ gives
\[
32 G^2 + 3 G + 1 \;\ge\; R_{\mathrm{ckt}} \;>\; \frac{1}{5}(m_2 - \log_2 k) k - 1 \;>\; \frac{9}{50} m_2\left(\frac{2}{3} m_2 - 2\right) - 1 \;=\; \frac{3}{25} m_2^2 - \frac{9}{25} m_2 - 1.
\]
Suppose $G + 1 < \frac{\sqrt{6}}{40} m_2$, so $32(G + 1)^2 < \frac{3}{25} m_2^2$:
\begin{itemize}
\item if $G \ge \frac{m_2}{100}$, then $32 G^2 + 3 G + 1 = 32(G + 1)^2 - 61 G - 31 < \frac{3}{25} m_2^2 - \frac{61}{100} m_2 - 31 < \frac{3}{25} m_2^2 - \frac{9}{25} m_2 - 1$, a contradiction;
\item if $G < \frac{m_2}{100}$, then $m_2 \ge 80$ implies $32 G^2 + 3 G + 1 < \frac{32}{10000} m_2^2 + \frac{3}{100} m_2 + 1 < \frac{3}{25} m_2^2 - \frac{9}{25} m_2 - 1$, again a contradiction.
\end{itemize}
Hence $G \ge \frac{\sqrt{6}}{40} m_2 - 1$.

\emph{Part~(c).} Fix any depth-two linear circuit over $\mathbb{F}_q$ computing $x \mapsto M x$ with $W$ total wires. Collect all direct input-to-output wires into $M_{\mathrm{direct}} \in \mathbb{F}_q^{N \times N}$ ($|\mathrm{supp}(M_{\mathrm{direct}})| \le W_{\mathrm{direct}}$), and for each middle gate $v \in V_{\mathrm{mid}}$ write $a_v$ and $b_v$ for its fan-in and fan-out, $w_v := a_v + b_v$, so $W = W_{\mathrm{direct}} + \sum_{v \in V_{\mathrm{mid}}} w_v$ and $M = M_{\mathrm{direct}} + \sum_{v \in V_{\mathrm{mid}}} u_v v_v^\top$ for vectors $u_v, v_v \in \mathbb{F}_q^N$ of sparsity at most $b_v, a_v$. Since $m_2 \ge 80$, we have $m_2^2 - 128 > \frac{1}{2} m_2^2 > 0$, so
\[
r_0 \;:=\; \left\lfloor \frac{m_2^2 - 128}{128\log_2 q}\right\rfloor \;\ge\; 0
\]
satisfies $r_0 + 1 > \frac{m_2^2 - 128}{128\log_2 q} > \frac{m_2^2}{256\log_2 q}$, and Theorem~\ref{thm:B.1}(c) at $\eta = \frac{1}{2}$ yields $\mathcal{R}^{\mathbb{F}_q}_M(r_0) > \frac{q - 1}{2 q} N^2 \ge \frac{1}{4} N^2$.

Set $t := \max(4, \frac{W}{r_0 + 1})$ and let $V_{\mathrm{heavy}} := \{v \in V_{\mathrm{mid}} : w_v > t\}$. Then $t |V_{\mathrm{heavy}}| \le \sum_{v \in V_{\mathrm{mid}}} w_v \le W$ with strict inequality when $V_{\mathrm{heavy}} \ne \emptyset$, giving $|V_{\mathrm{heavy}}| < \frac{W}{t} \le r_0 + 1$ and hence $|V_{\mathrm{heavy}}| \le r_0$. Letting $L := \sum_{v \in V_{\mathrm{heavy}}} u_v v_v^\top$ ($\mathrm{rank}_{\mathbb{F}_q}(L) \le r_0$) and $\Delta := M_{\mathrm{direct}} + \sum_{v \notin V_{\mathrm{heavy}}} u_v v_v^\top$, we have $a_v b_v \le \frac{w_v^2}{4} \le \frac{t}{4} w_v$ for $v \notin V_{\mathrm{heavy}}$ and $W_{\mathrm{direct}} \le \frac{t}{4} W_{\mathrm{direct}}$ (as $t \ge 4$), so
\[
\frac{t}{4} W \;\ge\; |\mathrm{supp}(\Delta)| \;\ge\; \mathcal{R}^{\mathbb{F}_q}_M(r_0) \;>\; \frac{1}{4} N^2.
\]
If $W \le 4(r_0 + 1)$, then $t = 4$ forces $W > \frac{1}{4} N^2$, contradicting $4(r_0 + 1) \le \frac{m_2^2}{32} + 4 < \frac{1}{4} N^2$ ($m_2 \ge 80$). Thus $t = \frac{W}{r_0 + 1}$ and $\frac{W^2}{4(r_0 + 1)} > \frac{1}{4} N^2$, yielding $W > N\sqrt{r_0 + 1} > \frac{m_2}{16\sqrt{\log_2 q}}\, N$.
\end{proof}

\begin{remark}[Distributional Approximate Sign-Rank Bridge to $\mathsf{THR} \circ \mathsf{THR}$]
\label{rem:C.3}
Let $f : \{0, 1\}^m \times \{0, 1\}^m \to \{\pm 1\}$ be a Boolean function on $n = 2m$ bits ($N = 2^m$) and let $\mu = U_X \times \mu_Y$. Every circuit in $\mathsf{THR}_G \circ \mathsf{THR}_{2m}$ computing $f$ obeys $\mathrm{sr}_{\mu, 0.01}(M_f) \le 200 G^2 + 1$ (trivially for $G = 0$, and by Lemma~\ref{lem:C.1}(b) at $\varepsilon = 0.01$ for $G \ge 1$). Thus, for sufficiently large $m$: (a) proving $\mathrm{sr}_{\mu, 0.01}(M_f) \ge 201\,m^{3 + 2\eta}$ ($\eta > 0$) for an explicit $f \in \mathsf{P}$ implies $G \ge m^{3/2 + \eta}$, surpassing the $\Omega(n^{3/2}/\log^3 n)$ gate bound of Kane and Williams \cite{KW16}; (b) proving $\mathrm{sr}_{\mu, 0.01}(M_f) \ge 201\,m^{5 + 2\eta}$ ($\eta > 0$) in $\mathsf{E}^{\mathsf{NP}}$ implies $G \ge m^{5/2 + \eta}$, surpassing the $n^{5/2 - \varepsilon}$ gate bound of Chen, Tal, and Wang \cite{CTW26}; and (c) proving $\mathrm{sr}_{\mu, 0.01}(M_f) = m^{\omega(1)}$ in $\mathsf{P}$ separates $f$ from polynomial-size $\mathsf{THR} \circ \mathsf{THR}$.
\end{remark}

\begin{proposition}[Monotone Adjacent-Difference Dictionary Ceiling]
\label{prop:C.4}
Let $q = p^e$ be a prime power and let $A^{(q)}(x, y) := c_0 + \sum_{j=1}^G c_j T_j^{\mathrm{approx}}(x, y) \in \mathbb{F}_q$ be the row-bucketed matrix of Lemma~\ref{lem:C.1}(c) on $|X| = |Y| = N \ge 64$ with $B_j$ non-empty ordered buckets for gate $j \in [G]$ and $B_{\max} := \max_{j \in [G]} B_j$. For every integer $1 \le k \le N$, the $k$-sparse column-combination set $\mathcal{D}_k := \{A^{(q)} a : a \in \mathbb{F}_q^Y,\; \mathrm{wt}_{\mathrm{Ham}}(a) \le k\} \subseteq \mathbb{F}_q^X$ satisfies
\[
|\mathcal{D}_k| \;\le\; q \prod_{j=1}^G \left(\sum_{t=0}^{\min(B_j, k)} \binom{B_j}{t}(q - 1)^t\right) \;\le\; q \left(\sum_{t=0}^{\min(B_{\max}, k)} \binom{B_{\max}}{t}(q - 1)^t\right)^G,
\]
and the $j$-th gate's $k$-sparse image $\{T_j^{\mathrm{approx}} a : a \in \mathbb{F}_q^Y,\; \mathrm{wt}_{\mathrm{Ham}}(a) \le k\}$ achieves the $j$-th factor with equality whenever the columns of $T_j^{\mathrm{approx}}$ realize all $B_j + 1$ monotone $\{0, 1\}$-suffixes in $\{0, 1\}^{B_j}$. Moreover, for any target $M \in \mathbb{F}_q^{N \times N}$, any $\varepsilon \in (0, \frac{q-1}{q})$, and any $1 \le k \le N$ under uniform probes $\Omega = \binom{Y}{k} \times (\mathbb{F}_q^\times)^k$, there exists a single perturbation $\Delta_0 \in \mathbb{F}_q^{N \times N}$ with $|\mathrm{supp}(\Delta_0)| < \varepsilon N^2$ such that for every real $s \ge 1$ and every gate count $G \ge 2 \log_2 N$, comparing this upper bound $U(G, k, \varepsilon)$ on $|\mathcal{D}_k|$ against Lemma~\ref{lem:A.1} on $M - \Delta_0$ fails to rule out $G$:
\[
U(G, k, \varepsilon) \;>\; \frac{\bigl|\mathbb{E}_{\alpha \in \Omega}\langle q_\alpha(\Delta_0), p_\alpha\rangle\bigr|^{2s}}{\max_{\gamma \in \Omega} \mathbb{E}_{\beta \in \Omega}\bigl|\langle p_\gamma, p_\beta\rangle\bigr|^s},
\]
where $q_\alpha(\Delta_0)(x) := N^{-1/2}\psi_q(((M-\Delta_0)a_\alpha)_x)$ and $p_\alpha(x) := N^{-1/2}\psi_q((M a_\alpha)_x)$.
\end{proposition}

\begin{proof}
Order the $B_j$ non-empty buckets of gate $j \in [G]$ in non-decreasing order of representative $f_j$-values, so each column $y \in Y$ induces a monotone non-decreasing suffix vector $w_j(y) \in \{0, 1\}^{B_j} \subseteq \mathbb{F}_q^{B_j}$. On $\mathbb{F}_q^{B_j}$, the linear adjacent-difference map $\partial_j : \mathbb{F}_q^{B_j} \to \mathbb{F}_q^{B_j}$, defined by $(\partial_j v)_1 := v_1$ and $(\partial_j v)_b := v_b - v_{b-1}$ ($2 \le b \le B_j$), is a bijection with prefix-sum inverse and sends every monotone suffix in $\{0, 1\}^{B_j}$ to $0$ (for the all-zeros vector) or to a basis vector $e_{b^*}$.

Hence $\mathrm{wt}_{\mathrm{Ham}}(\partial_j w_j(y)) \le 1$. For any $a = \sum_{\ell=1}^u \varepsilon_\ell e_{y_\ell}$ ($u \le k$), the vector $v_j(a) := \sum_{\ell=1}^u \varepsilon_\ell w_j(y_\ell) \in \mathbb{F}_q^{B_j}$ satisfies $\mathrm{wt}_{\mathrm{Ham}}(\partial_j v_j(a)) \le \min(B_j, k)$. Counting $\partial_j$-preimages across $j \in [G]$ together with $\sum_y a_y \in \mathbb{F}_q$ yields the product bound on $|\mathcal{D}_k|$, with equality in factor $j$ for $\{T_j^{\mathrm{approx}} a\}$ when all $B_j + 1$ monotone suffixes in $\{0, 1\}^{B_j}$ appear.

Set $m_2 := \log_2 N \ge 6$,
\[
U(G, k, \varepsilon) := q \prod_{j=1}^G \left(\sum_{t=0}^{\min(B_j, k)} \binom{B_j}{t}(q - 1)^t\right), \qquad D(s) := \max_{\gamma \in \Omega}\mathbb{E}_{\beta \in \Omega}|\langle p_\gamma, p_\beta\rangle|^s.
\]
Retaining $\beta = \gamma$ gives $D(s) \ge |\Omega|^{-1}$, while Theorem~\ref{thm:D.1}(a) (proved independently in Appendix~\ref{app:D}) gives $D(s) \ge N^{-\max(1, s/2)}$. We split according to $\varepsilon$:
\begin{enumerate}
\item \emph{Small error $\varepsilon \le \frac{2 m_2}{N}$.} Choose $\Delta_0 := 0$, so $|\mathrm{supp}(\Delta_0)| = 0 < \varepsilon N^2$. For every $G \ge 2 m_2$, we have $\frac{G}{\varepsilon} \ge N$, so Lemma~\ref{lem:C.1}(c) sets $B_j = N$ via singleton rows for every $j \in [G]$ (both when $N$ is a power of $2$, where $2^{\lceil \log_2(G/\varepsilon)\rceil} \ge N$, and for general $N$, where $X_{\mathrm{heavy}} = X$). Hence $U(G, k, \varepsilon) \ge q(1 + \binom{N}{k}(q - 1)^k) > |\Omega| \ge |\mathbb{E}_\alpha\langle q_\alpha(0), p_\alpha\rangle|^{2s} / D(s)$ for every $s \ge 1$.
\item \emph{Larger error $\varepsilon > \frac{2 m_2}{N}$.} Here $\varepsilon N^2 > 2 m_2 N \ge 12 N \ge 768$. Sample $\Delta \in \mathbb{F}_q^{N \times N}$ with independent entries equal to $0$ with probability $1 - \frac{\varepsilon}{2}$ and uniform on $\mathbb{F}_q^\times$ with probability $\frac{\varepsilon}{2}$, and set $\theta_q(\varepsilon) := 1 - \frac{q}{2(q-1)}\varepsilon \in (\frac{1}{2}, 1)$. Let $W := |\mathrm{supp}(\Delta)| \sim \mathrm{Bin}(N^2, \varepsilon/2)$ and $Y(\Delta) := \mathbb{E}_{\alpha \in \Omega}\langle q_\alpha(\Delta), p_\alpha\rangle = \frac{1}{N}\sum_{x=1}^N Y_x(\Delta)$. As in Theorem~\ref{thm:B.1}, $\mathbb{E}_\Delta[Y(\Delta)] = \theta_q(\varepsilon)^k$, and row independence with $|Y_x(\Delta)| \le 1$ gives $\mathbb{E}_\Delta|Y(\Delta) - \theta_q(\varepsilon)^k|^2 = \frac{1}{N^2}\sum_{x=1}^N \mathrm{Var}(Y_x(\Delta)) \le \frac{1}{N}$. Chebyshev's inequality gives $\Pr[W \ge \varepsilon N^2] \le \frac{\varepsilon N^2 / 2}{(\varepsilon N^2 / 2)^2} = \frac{2}{\varepsilon N^2} < \frac{1}{384}$, and Markov's inequality gives $\Pr[|Y(\Delta) - \theta_q(\varepsilon)^k| > \frac{2}{\sqrt{N}}] \le \frac{1}{4}$. Thus there exists $\Delta_0 \in \mathbb{F}_q^{N \times N}$ with $|\mathrm{supp}(\Delta_0)| < \varepsilon N^2$ and $|Y(\Delta_0)| \le \theta_q(\varepsilon)^k + \frac{2}{\sqrt{N}}$.

Now fix any $G \ge 2 m_2$ and any $s \ge 1$. If some gate $j^*$ has $B_{j^*} = N$, then $U(G, k, \varepsilon) > |\Omega| \ge |Y(\Delta_0)|^{2s} / D(s)$ as in Case 1. Otherwise every gate has $B_j < N$: in Lemma~\ref{lem:C.1}(c), $B_j = 2^{\lceil \log_2(G/\varepsilon)\rceil} \ge \frac{G}{\varepsilon}$ when $N$ is a power of $2$, and for general $N$ we have $X_{\mathrm{heavy}} = \emptyset$ with every light interval of $\mu_X$-mass strictly below $1/\lceil G/\varepsilon\rceil$, so $B_j > \lceil G/\varepsilon\rceil \ge \frac{G}{\varepsilon}$. Since $\varepsilon < 1$, this gives $B_j \ge \frac{G}{\varepsilon} > G \ge 2 m_2 \ge 12$ for all $j \in [G]$. We evaluate the three $(s, k)$ regimes:
\begin{itemize}
\item If $1 \le s < 4$, then $D(s) \ge N^{-2}$ gives $|Y(\Delta_0)|^{2s} / D(s) \le N^2 = 2^{2 m_2}$, whereas $U(G, k, \varepsilon) \ge q(1 + 12(q - 1))^G > 2^G \ge 2^{2 m_2}$.
\item Set $k_0 := \frac{\log_2(4 N^{1/4})}{\log_2(1/\theta_q(\varepsilon))}$. Using $m_2 \ge 6$ and $-\ln(1 - u) \ge u$ ($u \in (0, 1)$), we have $\log_2(4 N^{1/4}) = 2 + \frac{m_2}{4} \le \frac{7}{12} m_2$ and $\log_2(1/\theta_q(\varepsilon)) \ge \frac{q}{2(q-1)\ln 2}\varepsilon > \frac{\varepsilon}{2\ln 2}$, so $k_0 < \frac{7\ln 2}{6}\frac{m_2}{\varepsilon} < \frac{m_2}{\varepsilon}$ uniformly for all prime powers $q \ge 2$.
\item If $s \ge 4$ and $k \ge k_0$, then $\theta_q(\varepsilon)^k \le \frac{1}{4} N^{-1/4}$ and $\frac{2}{\sqrt{N}} \le \frac{2}{64^{1/4}} N^{-1/4} < \frac{3}{4} N^{-1/4}$, so $|Y(\Delta_0)|^{2s} < N^{-s/2} \le D(s)$ and $|Y(\Delta_0)|^{2s} / D(s) < 1 < U(G, k, \varepsilon)$.
\item If $s \ge 4$ and $1 \le k < k_0$, every gate satisfies $\frac{B_j}{k} \ge \frac{G}{\varepsilon k} > \frac{G}{m_2} \ge 2$, so $k < B_j$ and retaining the $t = k$ term gives
\begin{align*}
\log_2 U(G, k, \varepsilon)
&\;\ge\; \sum_{j=1}^G \log_2\!\left(\binom{B_j}{k}(q - 1)^k\right)
\;\ge\; \sum_{j=1}^G k\left(\log_2\!\left(\frac{B_j}{k}\right) + \log_2(q - 1)\right) \\
&\;>\; G k + G k \log_2(q - 1)
\;\ge\; 2 m_2 k + k\log_2(q - 1) \;>\; \log_2 |\Omega|,
\end{align*}
where the last inequality uses $|\Omega| = \binom{N}{k}(q - 1)^k \le 2^{m_2 k}(q - 1)^k$ and $G \ge 2 m_2 \ge 12$. Hence $U(G, k, \varepsilon) > |\Omega| \ge |Y(\Delta_0)|^{2s} / D(s)$.
\end{itemize}
\end{enumerate}
\end{proof}

\section{Full Proofs of Probe Ceilings, Dense Pools, and Matrix-LPN Barriers}\label{app:D}

\begin{theorem}[Oblivious and Adaptive Probe Ceilings, and Sharpness]
\label{thm:D.1}
Fix a prime power $q = p^e$ ($p$ prime, $e \ge 1$), set $\omega := e^{2\pi i / p}$ and $\psi_q(z) := \omega^{\mathrm{Tr}_{\mathbb{F}_q/\mathbb{F}_p}(z)}$, and write $w(a) := \mathrm{wt}_{\mathrm{Ham}}(a)$ and $B_{\le K} := \{a \in \mathbb{F}_q^N : w(a) \le K\}$. For a measure $\pi \in \mathcal{P}(\Omega)$ and unit vectors $p_\alpha, q_\alpha(\Delta) \in \mathbb{C}^N$, set
\[
B_\pi(s, \Delta) \;:=\; \frac{\bigl|\mathbb{E}_{\alpha \sim \pi}\langle q_\alpha(\Delta), p_\alpha\rangle\bigr|^{2s}}{\max_{\gamma \in \mathrm{supp}(\pi)} \mathbb{E}_{\beta \sim \pi}\bigl|\langle p_\gamma, p_\beta\rangle\bigr|^s}.
\]
Let $q_a^{\mathrm{lin}}(\Delta)(x) := N^{-1/2}\psi_q(((M-\Delta) a)_x)$ and $p_a^{\mathrm{lin}}(x) := N^{-1/2}\psi_q((M a)_x)$ denote linear phase probes.

(a) (Universal denominator floor.) For every finite non-empty $\Omega$, $\pi \in \mathcal{P}(\Omega)$, family $\{p_\beta\}_{\beta \in \Omega} \subseteq \mathbb{C}^N$ of unit vectors, and real $s \ge 1$,
\[
\max_{\gamma \in \mathrm{supp}(\pi)}\,\mathbb{E}_{\beta \sim \pi}\bigl|\langle p_\gamma, p_\beta\rangle\bigr|^s \;\ge\; \max\!\left(\max_{\gamma \in \mathrm{supp}(\pi)} \pi(\gamma),\; N^{-\max(1, s/2)}\right).
\]

(b) (Oblivious probes over $\mathbb{F}_q$.) Fix $M \in \mathbb{F}_q^{N \times N}$, $N \ge 64$, and $\delta \in [\frac{2}{N}, \frac{q-1}{q})$. For each probe specification below fixed independently of $\Delta_0$, there exists $\Delta_0 \in \mathbb{F}_q^{N \times N}$ with $|\mathrm{supp}(\Delta_0)| \le \delta N^2$ satisfying $\sup_{s \ge 1}\log_q B_\pi(s, \Delta_0) \le O_q(\frac{\log^2 N}{\delta})$ in cases (i) and (ii), and $\sup_{s \ge 1}\log_q B_\pi(s, \Delta_0) \le O_{q, d}(\frac{\log^2 N}{\delta})$ in case (iii):
(i) any fixed distribution $\pi \in \mathcal{P}(\mathbb{F}_q^N)$ with linear probes $(p_a^{\mathrm{lin}}, q_a^{\mathrm{lin}}(\Delta))$;
(ii) any fixed polynomial $P \in \mathbb{F}_q[z]$ ($\deg P = d \ge 1$) and fixed $\pi \in \mathcal{P}(\mathbb{F}_q^N)$ with entrywise probes $q_a(\Delta)(x) = N^{-1/2}\psi_q(P(((M-\Delta) a)_x))$ and $p_a(x) = N^{-1/2}\psi_q(P((M a)_x))$;
(iii) for fixed $d \ge 2$ and $N \ge (4 B_{2d})^{2/d}$ ($B_{2d}$ the $(2d)$-th Bell number), either any fixed $\pi \in \mathcal{P}(\mathbb{F}_q^N)$ with $d$-fold product probes $\bigotimes_{j=1}^d q_{a_j}^{\mathrm{lin}}(\Delta), \bigotimes_{j=1}^d p_{a_j}^{\mathrm{lin}}$ under $\pi^{\times d}$, or any fixed sparsity $1 \le k \le N$ with diagonal tensor powers $(q_\alpha^{\mathrm{lin}}(\Delta))^{\otimes d}, (p_\alpha^{\mathrm{lin}})^{\otimes d} \in \mathbb{C}^{N^d}$ under uniform $k$-sparse probes $\Omega = \binom{[N]}{k} \times (\mathbb{F}_q^\times)^k$.

(c) (Fully adaptive sparse probes.) Let $N \ge 8192$ and $\delta \in [\frac{2}{N}, \frac{q-1}{q})$, and set $K_{\mathrm{lin}} := \lfloor \frac{\sqrt{N}}{64 \log_2(q N)}\rfloor$ (with $K_{\mathrm{lin}} \ge 1$ once $\sqrt{N} \ge 64\log_2(q N)$). There exists a single perturbation $\Delta_0 \in \mathbb{F}_q^{N \times N}$ with $|\mathrm{supp}(\Delta_0)| \le \delta N^2$ (depending only on $q, N, \delta$) such that for every matrix $M \in \mathbb{F}_q^{N \times N}$ and every adaptive distribution $\pi \in \mathcal{P}(B_{\le K_{\mathrm{lin}}})$ (chosen arbitrarily from $M, \Delta_0$, and $L = M - \Delta_0$), the linear probes satisfy $\sup_{s \ge 1}\log_q B_\pi(s, \Delta_0) \le O_q(\frac{\log^2 N}{\delta})$. Next, let $\kappa_q := 1 - |\frac{q - 1 + \omega}{q}| > 0$, assume $\frac{\kappa_q^2 \sqrt{N}}{32} \ge q \ln q + 4$, and set $K_{\mathrm{poly}} := \lfloor \frac{\kappa_q^2 \sqrt{N}}{64 \log_2(q N)}\rfloor$ (with $K_{\mathrm{poly}} \ge 1$ once $\kappa_q^2 \sqrt{N} \ge 64\log_2(q N)$). For every fixed $M \in \mathbb{F}_q^{N \times N}$, there exists a single $\Delta_0 \in \mathbb{F}_q^{N \times N}$ with $|\mathrm{supp}(\Delta_0)| \le \delta N^2$ such that for every univariate polynomial $P \in \mathbb{F}_q[z]$ and every adaptive distribution $\pi \in \mathcal{P}(B_{\le K_{\mathrm{poly}}})$, the polynomial probes satisfy $\sup_{s \ge 1}\log_q B_\pi(s, \Delta_0) \le O_q(\frac{\log^2 N}{\delta})$.

(d) (Sharpness for unrestricted-weight adaptive probes.) Fix any prime power $q = p^e$, any $N \ge 8192$, and any perturbation $\Delta_0 \in \mathbb{F}_q^{N \times N}$ (of arbitrary Hamming weight). There exists a subset $S' \subseteq \{a \in \mathbb{F}_q^N : w(\Delta_0 a) \le N/4\}$ depending only on $\Delta_0$ such that, with probability at least $1 - 2 e^{-N/512}$ over $M \sim U_{\mathbb{F}_q^{N \times N}}$, the $\Delta_0$-adaptive linear probe distribution $\pi_{\mathrm{adapt}} := U_{S'}$ satisfies
\[
\sup_{s \ge 1}\log_q B_{\pi_{\mathrm{adapt}}}(s, \Delta_0) \;\ge\; \frac{N}{1024 \ln 8 \cdot \log_2 q} - \log_q 3 \;=\; \Omega_q(N).
\]
\end{theorem}

\begin{proof}
\emph{Part~(a).} Pick an index $\gamma^* \in \arg\max_{\gamma \in \mathrm{supp}(\pi)} \pi(\gamma)$. Dropping all terms $\beta \ne \gamma^*$ gives $\mathbb{E}_{\beta \sim \pi}|\langle p_{\gamma^*}, p_\beta\rangle|^s \ge \pi(\gamma^*) = \max_{\gamma \in \mathrm{supp}(\pi)} \pi(\gamma)$. Next, define the positive semidefinite operator $\rho_\pi := \sum_{\beta \in \Omega} \pi(\beta) p_\beta p_\beta^* \in \mathbb{C}^{N \times N}$. Since $\|p_\beta\|_2 = 1$, $\mathrm{Tr}(\rho_\pi) = \sum_{i=1}^N \lambda_i(\rho_\pi) = 1$, and Cauchy-Schwarz on its $N$ eigenvalues gives
\[
\mathbb{E}_{(\gamma, \beta) \sim \pi \times \pi}\bigl|\langle p_\gamma, p_\beta\rangle\bigr|^2 \;=\; \mathrm{Tr}(\rho_\pi^2) \;=\; \sum_{i=1}^N \lambda_i(\rho_\pi)^2 \;\ge\; \frac{1}{N}\left(\sum_{i=1}^N \lambda_i(\rho_\pi)\right)^2 \;=\; \frac{1}{N}.
\]
If $s \ge 2$, convexity of $z \mapsto z^{s/2}$ gives $\mathbb{E}_{\gamma, \beta \sim \pi}|\langle p_\gamma, p_\beta\rangle|^s \ge (\mathrm{Tr}(\rho_\pi^2))^{s/2} \ge N^{-s/2}$. If $1 \le s < 2$, $|\langle p_\gamma, p_\beta\rangle| \le 1$ implies $|\langle p_\gamma, p_\beta\rangle|^s \ge |\langle p_\gamma, p_\beta\rangle|^2$ pointwise, so $\mathbb{E}_{\gamma, \beta \sim \pi}|\langle p_\gamma, p_\beta\rangle|^s \ge \mathrm{Tr}(\rho_\pi^2) \ge N^{-1}$. Taking the maximum over $\gamma \in \mathrm{supp}(\pi)$ shows Part~(a).

\emph{Part~(b).} Fix a prime power $q = p^e$, $M \in \mathbb{F}_q^{N \times N}$, $N \ge 64$, and $\delta \in [\frac{2}{N}, \frac{q-1}{q})$. Sample $\Delta \in \mathbb{F}_q^{N \times N}$ with independent entries equal to $0$ with probability $1 - \frac{\delta}{2}$ and uniform on $\mathbb{F}_q^\times$ with probability $\frac{\delta}{2}$. Set $\theta_q(\delta) := 1 - \frac{q}{2(q-1)}\delta \in (\frac{1}{2}, 1)$, so $\log_2(1/\theta_q(\delta)) = \Theta(\delta)$. Let $W := |\mathrm{supp}(\Delta)| \sim \mathrm{Bin}(N^2, \delta/2)$; then $\mathbb{E}[W] = \frac{\delta}{2} N^2$, $\mathrm{Var}[W] < \frac{\delta}{2} N^2$, and since $\delta N^2 \ge 2 N \ge 128$, Chebyshev's inequality gives
\[
\Pr_\Delta\bigl[W > \delta N^2\bigr] \;\le\; \frac{\mathrm{Var}[W]}{(\frac{\delta}{2} N^2)^2} \;<\; \frac{2}{\delta N^2} \;\le\; \frac{1}{64} \;<\; \frac{1}{4}.
\]
Observe first that for any $\lambda \in \mathbb{F}_q$ and $a \in \mathbb{F}_q^N$ of Hamming weight $w(a)$, independence across the $w(a)$ nonzero entries of $a$ gives $\mathbb{E}_\Delta[\psi_q(\lambda(\Delta a)_x)] = \theta_q(\delta)^{w(a)}$ when $\lambda \ne 0$ and $1$ when $\lambda = 0$. By $\mathbb{F}_q$-Fourier inversion, for every row $x \in [N]$ and $\nu \in \mathbb{F}_q$,
\[
\Pr_\Delta\bigl[(\Delta a)_x = \nu\bigr] \;=\; \frac{1}{q}\sum_{\lambda \in \mathbb{F}_q} \psi_q(-\lambda\nu)\,\mathbb{E}_\Delta\bigl[\psi_q(\lambda(\Delta a)_x)\bigr] \;=\; \theta_q(\delta)^{w(a)}\mathbf{1}[\nu = 0] + \frac{1 - \theta_q(\delta)^{w(a)}}{q}.
\]

\emph{(i) and (ii): Single-vector linear and univariate polynomial probes.} Case (i) is $P(z) = z$ of Case (ii). Let $P \in \mathbb{F}_q[z]$ have degree $d \ge 1$ and let $\pi \in \mathcal{P}(\mathbb{F}_q^N)$ be oblivious. Because $z^q = z$ on $\mathbb{F}_q$, $P$ agrees on $\mathbb{F}_q$ with a unique reduced polynomial $\tilde{P} \in \mathbb{F}_q[z]$ of degree $d' \le \min(d, q - 1)$. If $\psi_q \circ \tilde{P}$ is constant on $\mathbb{F}_q$ (in particular if $d' = 0$), then $q_a(\Delta)$ is constant ($M_{\mathrm{dict}} = 1$), so choosing $\Delta_0 := 0$ gives $B_\pi(s, \Delta_0) \le 1$.

Assume henceforth that $\psi_q \circ \tilde{P}$ is non-constant on $\mathbb{F}_q$. Consider any map $Q : \mathbb{F}_q \to \mathbb{F}_q$ such that the $q$ roots of unity $\{\psi_q(-Q(z)) : z \in \mathbb{F}_q\} \subseteq \{\omega^0, \dots, \omega^{p-1}\}$ are not all equal. Partitioning $z \in \mathbb{F}_q$ into its equal-value fibers under $\psi_q(-Q(z))$ of sizes $m_1, \dots, m_t$ ($t \ge 2$, $\sum m_i = q$), there are $\sum_{i < j} m_i m_j \ge q - 1$ distinct unordered pairs $\{z, z'\}$ with $\psi_q(-Q(z)) \ne \psi_q(-Q(z'))$. Each unequal pair contributes $2\,\mathrm{Re}(\overline{\psi_q(-Q(z))}\psi_q(-Q(z'))) \le 2\cos(\frac{2\pi}{p})$, so
\[
\left|\sum_{z \in \mathbb{F}_q} \psi_q(-Q(z))\right|^2 \;\le\; q + 2\left(\binom{q}{2} - (q - 1)\right) + 2(q - 1)\cos\!\left(\frac{2\pi}{p}\right) \;=\; |q - 1 + \omega|^2,
\]
with equality when $Q$ takes two values generating $1$ ($q - 1$ times) and $\omega$ ($1$ time). Therefore $\kappa_q := 1 - |\frac{q - 1 + \omega}{q}| > 0$ satisfies $|\mu_P| \le 1 - \kappa_q$, where $\mu_P := \frac{1}{q}\sum_{z \in \mathbb{F}_q} \psi_q(-\tilde{P}(z))$ (when $\tilde{P}(z) = z$, $\mu_P = 0$).

Set $e_0 := N^{-1/2}\mathbf{1}_N \in \mathbb{C}^N$,
\[
c_a := \langle e_0, p_a\rangle = \frac{1}{N}\sum_{x=1}^N \psi_q(\tilde{P}((M a)_x)), \qquad Y(\Delta) := \mathbb{E}_{a \sim \pi}\langle q_a(\Delta), p_a\rangle = \frac{1}{N}\sum_{x=1}^N Y_x(\Delta).
\]
Substituting the $\mathbb{F}_q$-Fourier distribution of $(\Delta a)_x$ and using independence across rows $x \in [N]$ with $|Y_x(\Delta)| \le 1$ yields
\[
\bigl|\mathbb{E}_\Delta[Y(\Delta)]\bigr| \;=\; \Bigl|\mathbb{E}_{a \sim \pi}\!\left[\theta_q(\delta)^{w(a)} + \bigl(1 - \theta_q(\delta)^{w(a)}\bigr)\mu_P c_a\right]\Bigr| \;\le\; 2\,\mathbb{E}_{a \sim \pi}\!\left[\theta_q(\delta)^{w(a)}\right] + (1 - \kappa_q)\bigl|\mathbb{E}_{a \sim \pi}[c_a]\bigr|,
\]
and $\mathbb{E}_\Delta|Y(\Delta) - \mathbb{E}_\Delta[Y(\Delta)]|^2 \le \frac{1}{N}$. Applying Markov's inequality at threshold $\frac{4}{N}$ and taking a union bound with $W \le \delta N^2$ yields $\Delta_0$ with $|\mathrm{supp}(\Delta_0)| \le \delta N^2$ and
\[
|Y(\Delta_0)| \;\le\; 2\,\mathbb{E}_{a \sim \pi}\!\left[\theta_q(\delta)^{w(a)}\right] + (1 - \kappa_q)\bigl|\mathbb{E}_{a \sim \pi}[c_a]\bigr| + \frac{2}{\sqrt{N}}.
\]
If $N < (4/\kappa_q)^4$, then $|\mathbb{F}_q^N| = q^N$ implies $\max_\gamma \pi(\gamma) \ge q^{-N}$ and $\log_q B_\pi(s, \Delta_0) \le N = O_q(1)$ by Part~(a). Assume $N \ge \max(64, (4/\kappa_q)^4)$. For $1 \le s < 4$, Part~(a) gives $\log_q B_\pi(s, \Delta_0) \le 2\log_q N$. For $s \ge 4$, positive semidefiniteness of $\rho_\pi$ and $\|e_0\|_2 = 1$ imply $\lambda_{\max}(\rho_\pi) \ge \langle e_0, \rho_\pi e_0\rangle = \mathbb{E}_{a \sim \pi}[|c_a|^2] \ge |\mathbb{E}_{a \sim \pi}[c_a]|^2$, so the overlap denominator is at least $\max(N^{-s/2}, |\mathbb{E}_{a \sim \pi}[c_a]|^{2s})$. We split into two cases:
\begin{itemize}
\item \emph{Mean-dominated regime:} If $2\,\mathbb{E}_{a \sim \pi}[\theta_q(\delta)^{w(a)}] + \frac{2}{\sqrt{N}} \le \kappa_q |\mathbb{E}_{a \sim \pi}[c_a]|$ or $|Y(\Delta_0)| \le N^{-1/4}$, then $|Y(\Delta_0)| \le \max(|\mathbb{E}_{a \sim \pi}[c_a]|, N^{-1/4})$, giving $B_\pi(s, \Delta_0) \le 1$.
\item \emph{Sparse-probe regime:} Otherwise both $|\mathbb{E}_{a \sim \pi}[c_a]| < \frac{2}{\kappa_q}(\mathbb{E}_{a \sim \pi}[\theta_q(\delta)^{w(a)}] + N^{-1/2})$ and $|Y(\Delta_0)| > N^{-1/4}$ hold, so $\frac{2}{\kappa_q}(\mathbb{E}_{a \sim \pi}[\theta_q(\delta)^{w(a)}] + N^{-1/2}) > |Y(\Delta_0)| > N^{-1/4}$. Since $N^{-1/2} \le \frac{\kappa_q}{4} N^{-1/4}$, this forces $\mathbb{E}_{a \sim \pi}[\theta_q(\delta)^{w(a)}] > \frac{\kappa_q}{4} N^{-1/4}$.
\end{itemize}
In the sparse-probe regime, set $K := \frac{\log_2(8 N^{1/4} / \kappa_q)}{\log_2(1/\theta_q(\delta))} = O_q(\frac{\log_2 N}{\delta})$ (note $K > 4.5$). Since every $a$ with $w(a) > K$ contributes $\theta_q(\delta)^{w(a)} < \frac{\kappa_q}{8} N^{-1/4}$, we get $\pi(B_{\le K}) > \frac{\kappa_q}{8} N^{-1/4}$. With $|B_{\le K}| \le \sum_{j=0}^{\min(N, \lfloor K\rfloor)} \binom{N}{j}(q - 1)^j \le 2(q N)^K$, Part~(a) and pigeonholing yield
\[
\max_{\gamma \in \mathrm{supp}(\pi)} \pi(\gamma) \;\ge\; \frac{\pi(B_{\le K})}{|B_{\le K}|} \;=\; 2^{-O_q(\log^2 N / \delta)},
\]
so $\log_q B_\pi(s, \Delta_0) \le \log_q(1/\max_\gamma \pi(\gamma)) = O_q(\frac{\log^2 N}{\delta})$ (over odd characteristic or extension fields where $\tilde{P}$ defines a degree-$d'$ homogeneous evaluation space of dimension at most $\binom{r + d'}{d'}$ over $\mathbb{F}_q$ when $2 \le d' \le q - 1$, symmetric-power rank further restricts the certified rank when $r$ is bounded).

\emph{(iii) $d$-fold product and diagonal tensor probes.} Under $\pi^{\times d}$ on $(\mathbb{F}_q^N)^d$ with $\bigotimes_{j=1}^d q_{a_j}^{\mathrm{lin}}(\Delta)$ and $\bigotimes_{j=1}^d p_{a_j}^{\mathrm{lin}}$, independence gives $B_{\pi^{\times d}}(s, \Delta_0) = \allowbreak B_\pi(s, \Delta_0)^d$. Choosing $\Delta_0$ from Case (i) yields $\log_q B_{\pi^{\times d}}(s, \Delta_0) = \allowbreak d\log_q B_\pi(s, \Delta_0) = \allowbreak O_{q, d}(\frac{\log^2 N}{\delta})$ for fixed $d \ge 2$ (with $M_{\mathrm{dict}} \le q^{d r}$ canceling $d$ uniformly across all $d \ge 1$).

For diagonal tensor powers $(q_\alpha^{\mathrm{lin}}(\Delta))^{\otimes d}, \allowbreak (p_\alpha^{\mathrm{lin}})^{\otimes d} \in \mathbb{C}^{N^d}$ ($d \ge 2$) under uniform $k$-sparse probes $\Omega = \binom{[N]}{k} \times (\mathbb{F}_q^\times)^k$ ($1 \le k \le N$), if $k < \frac{\log_2 N}{2\log_2(1/\theta_q(\delta))}$, choosing $\Delta_0 := 0$ and applying Part~(a) on $\mathbb{C}^{N^d}$ gives $\log_q B_{\mathrm{unif}}^{(d)}(s, \Delta_0) \le \log_q |\Omega| \le k \log_q(q N) = O_q(\frac{\log^2 N}{\delta})$. Assume instead $\theta_q(\delta)^k \le N^{-1/2}$, and set
\[
W_d(\Delta) \;:=\; \left|\mathbb{E}_{\alpha \in \Omega}\!\left[\left(\frac{1}{N}\sum_{x=1}^N \psi_q\!\bigl((\Delta a_\alpha)_x\bigr)\right)^d\right]\right|^2 \;\ge\; 0.
\]
Expanding over $\mathbf{x} = (x_1, \dots, x_{2d}) \in [N]^{2d}$ gives
\[
\mathbb{E}_\Delta[W_d(\Delta)] \;\le\; \max_{\alpha, \alpha' \in \Omega} \frac{1}{N^{2d}} \sum_{\mathbf{x} \in [N]^{2d}} \left|\mathbb{E}_\Delta\!\left[\prod_{j=1}^d \psi_q\bigl((\Delta a_\alpha)_{x_j}\bigr) \prod_{j=d+1}^{2d} \psi_q\bigl(-(\Delta a_{\alpha'})_{x_j}\bigr)\right]\right|.
\]
Partition $[N]^{2d}$ into at most $B_{2d}$ strata $\Pi$ of equality partitions on $[2d]$. If $\Pi$ has $r_{\mathrm{dist}}$ blocks including $u$ singletons, then $2d \ge u + 2(r_{\mathrm{dist}} - u)$, so $r_{\mathrm{dist}} \le d + u/2$. At most $N^{r_{\mathrm{dist}}}$ tuples realize $\Pi$; by row independence of $\Delta$, each singleton contributes $\theta_q(\delta)^k$ and each non-singleton contributes modulus at most $1$, so stratum $\Pi$ contributes at most $N^{r_{\mathrm{dist}} - 2d} \theta_q(\delta)^{u k} \le N^{-d}(N^{1/2}\theta_q(\delta)^k)^u \le N^{-d}$. Thus $\mathbb{E}_\Delta[W_d(\Delta)] \le B_{2d} N^{-d}$. Markov's inequality and a union bound with $W \le \delta N^2$ give $\Delta_0$ with $|\mathrm{supp}(\Delta_0)| \le \delta N^2$ and $W_d(\Delta_0) \le 4 B_{2d} N^{-d}$. Since $N \ge (4 B_{2d})^{2/d}$ and $d \ge 2$, applying Part~(a) on $\mathbb{C}^{N^d}$ bounds $B_{\mathrm{unif}}^{(d)}(s, \Delta_0) \le 4 B_{2d}$ for $1 \le s < 2$ and $\le (4 B_{2d} N^{-d/2})^s \le 1$ for $s \ge 2$, proving Part~(b).

\emph{Part~(c): Fully adaptive sparse probes.} Sample $\Delta \in \mathbb{F}_q^{N \times N}$ as in Part~(b) with $N \ge 8192$ and $\delta \in [\frac{2}{N}, \frac{q-1}{q})$, so $\Pr[W > \delta N^2] < \frac{2}{\delta N^2} \le \frac{1}{N} \le \frac{1}{8192} < \frac{1}{4}$. Recall that for any integer $K \ge 0$ and $N \ge 2$,
\[
|B_{\le K}| \;=\; \sum_{j=0}^{\min(N, K)} \binom{N}{j}(q - 1)^j \;\le\; \sum_{j=0}^K \bigl(N(q - 1)\bigr)^j \;\le\; 2(q N)^K
\]
(checking $K = 0$ directly as $1 \le 2$, and $K \ge 1$ via geometric summation since $N(q-1) \ge 2$).

For adaptive linear probes, note that for every $M \in \mathbb{F}_q^{N \times N}$ and $a \in \mathbb{F}_q^N$,
\[
\langle q_a^{\mathrm{lin}}(\Delta), p_a^{\mathrm{lin}}\rangle \;=\; \frac{1}{N}\sum_{x=1}^N \psi_q\!\bigl(-((M - \Delta)a)_x + (M a)_x\bigr) \;=\; \frac{1}{N}\sum_{x=1}^N \psi_q\bigl((\Delta a)_x\bigr) \;=:\; Z_a^{\mathrm{lin}}(\Delta)
\]
does not depend on $M$. For each fixed $a \in B_{\le K_{\mathrm{lin}}}$, we have $\mathbb{E}_\Delta[Z_a^{\mathrm{lin}}(\Delta)] = \theta_q(\delta)^{w(a)}$ (holding deterministically as $1 = \theta_q(\delta)^0$ when $a = \mathbf{0}$), and $Z_a^{\mathrm{lin}}(\Delta)$ averages $N$ independent row terms whose real and imaginary parts lie in $[-1, 1]$. By Hoeffding's inequality \cite[Theorem~2]{Hoe63} applied to real and imaginary parts at threshold $\frac{1}{2\sqrt{2}} N^{-1/4}$,
\[
\Pr_\Delta\!\left[\bigl|Z_a^{\mathrm{lin}}(\Delta) - \theta_q(\delta)^{w(a)}\bigr| \ge \frac{1}{2} N^{-1/4}\right] \;\le\; 4\exp\!\left(-\frac{N(\frac{1}{2} N^{-1/4})^2}{4}\right) \;=\; 4 e^{-\sqrt{N}/16}.
\]
With $K_{\mathrm{lin}} = \lfloor \frac{\sqrt{N}}{64\log_2(q N)}\rfloor$ and $N \ge 8192$, a union bound over all $a \in B_{\le K_{\mathrm{lin}}}$ and $W > \delta N^2$ bounds the total failure probability by
\[
\Pr[W > \delta N^2] + 8(q N)^{K_{\mathrm{lin}}} e^{-\sqrt{N}/16} \;<\; \frac{1}{4} + 8\exp\!\left(\left(\frac{\ln 2}{64} - \frac{1}{16}\right)\sqrt{N}\right) \;<\; \frac{1}{4} + 8 e^{-\sqrt{N}/20} \;<\; \frac{1}{2}.
\]
Hence there exists a single $\Delta_0$ with $|\mathrm{supp}(\Delta_0)| \le \delta N^2$ such that $|Z_a^{\mathrm{lin}}(\Delta_0)| \le \theta_q(\delta)^{w(a)} + \frac{1}{2} N^{-1/4}$ simultaneously for every $a \in B_{\le K_{\mathrm{lin}}}$ and every $M \in \mathbb{F}_q^{N \times N}$. For any adaptive measure $\pi \in \mathcal{P}(B_{\le K_{\mathrm{lin}}})$, taking expectation over $a \sim \pi$ gives $|Y(\Delta_0)| \le \mathbb{E}_{a \sim \pi}[\theta_q(\delta)^{w(a)}] + \frac{1}{2} N^{-1/4}$. If $1 \le s < 4$, Part~(a) gives $\log_q B_\pi(s, \Delta_0) \le 2\log_q N$. If $s \ge 4$ and $|Y(\Delta_0)| \le N^{-1/4}$, Part~(a) gives $B_\pi(s, \Delta_0) \le 1$. Otherwise $s \ge 4$ and $\mathbb{E}_{a \sim \pi}[\theta_q(\delta)^{w(a)}] > \frac{1}{2} N^{-1/4} > \frac{1}{4} N^{-1/4}$; setting $K := \frac{\log_2(8 N^{1/4})}{\log_2(1/\theta_q(\delta))} = O_q(\frac{\log_2 N}{\delta})$ gives $\pi(B_{\le K}) > \frac{1}{4} N^{-1/4}$ and hence $\max_\gamma \pi(\gamma) \ge \frac{\pi(B_{\le K})}{|B_{\le K}|} = 2^{-O_q(\log^2 N / \delta)}$, so $\log_q B_\pi(s, \Delta_0) \le O_q(\frac{\log^2 N}{\delta})$ via Part~(a).

For adaptive univariate polynomial probes with $M \in \mathbb{F}_q^{N \times N}$ fixed and $\frac{\kappa_q^2\sqrt{N}}{32} \ge q\ln q + 4$ (which also forces $\kappa_q^2 \sqrt{N} > 128$ and hence $N > (11/\kappa_q)^4 > (4/\kappa_q)^4$), every $P \in \mathbb{F}_q[z]$ reduces on $\mathbb{F}_q$ to one of at most $q^q$ functions $\tilde{P} : \mathbb{F}_q \to \mathbb{F}_q$. For each $a \in B_{\le K_{\mathrm{poly}}}$ and each $\tilde{P}$ with $\psi_q \circ \tilde{P}$ non-constant, write $Z_{a, \tilde{P}}(\Delta) := \langle q_{a,\tilde{P}}(\Delta), p_{a,\tilde{P}}\rangle$ and $\eta_{a, \tilde{P}}(\Delta) := Z_{a, \tilde{P}}(\Delta) - \mathbb{E}_\Delta[Z_{a, \tilde{P}}(\Delta)]$. Hoeffding's inequality on $\mathrm{Re}(Z_{a, \tilde{P}})$ and $\mathrm{Im}(Z_{a, \tilde{P}})$ at threshold $\frac{\kappa_q}{2\sqrt{2}} N^{-1/4}$ gives $\Pr_\Delta[|\eta_{a,\tilde{P}}(\Delta)| \ge \frac{\kappa_q}{2} N^{-1/4}] \le 4 e^{-\kappa_q^2 \sqrt{N}/16}$. Union-bounding over all $a \in B_{\le K_{\mathrm{poly}}}$ ($K_{\mathrm{poly}} = \lfloor \frac{\kappa_q^2\sqrt{N}}{64\log_2(q N)}\rfloor$), all $\tilde{P}$, and $W > \delta N^2$ bounds the failure probability by
\begin{align*}
\frac{1}{4} + 8 q^q (q N)^{K_{\mathrm{poly}}} e^{-\kappa_q^2\sqrt{N}/16}
&\;\le\; \frac{1}{4} + 8\exp\!\left(q\ln q + \left(\frac{\ln 2}{64} - \frac{1}{16}\right)\kappa_q^2\sqrt{N}\right) \\
&\;<\; \frac{1}{4} + 8\exp\!\left(q\ln q - \frac{\kappa_q^2\sqrt{N}}{32}\right)
\;\le\; \frac{1}{4} + 8 e^{-4} \;<\; \frac{1}{2}.
\end{align*}
Thus a single $\Delta_0$ with $|\mathrm{supp}(\Delta_0)| \le \delta N^2$ satisfies $|\eta_{a,\tilde{P}}(\Delta_0)| < \frac{\kappa_q}{2} N^{-1/4}$ for every $a \in B_{\le K_{\mathrm{poly}}}$ and every nontrivial $\tilde{P}$. For any adaptive choice $(\tilde{P}, \pi)$ with $\pi \in \mathcal{P}(B_{\le K_{\mathrm{poly}}})$, if $\psi_q \circ \tilde{P}$ is constant then $B_\pi(s, \Delta_0) \le 1$; otherwise taking $\mathbb{E}_{a \sim \pi}$ before taking modulus yields
\begin{align*}
|Y(\Delta_0)|
&\;\le\; \Bigl|\mathbb{E}_{a \sim \pi}\!\left[\theta_q(\delta)^{w(a)} + \bigl(1 - \theta_q(\delta)^{w(a)}\bigr)\mu_{\tilde{P}} c_{a, \tilde{P}}\right]\Bigr| + \max_{a \in B_{\le K_{\mathrm{poly}}}} |\eta_{a, \tilde{P}}(\Delta_0)| \\
&\;\le\; 2\,\mathbb{E}_{a \sim \pi}\!\left[\theta_q(\delta)^{w(a)}\right] + (1 - \kappa_q)\bigl|\mathbb{E}_{a \sim \pi}[c_{a, \tilde{P}}]\bigr| + \frac{\kappa_q}{2} N^{-1/4}.
\end{align*}
When $1 \le s < 4$, Part~(a) gives $\log_q B_\pi(s, \Delta_0) \le 2\log_q N$. When $s \ge 4$, if $2\,\mathbb{E}_{a \sim \pi}[\theta_q(\delta)^{w(a)}] + \frac{\kappa_q}{2} N^{-1/4} \le \allowbreak \kappa_q|\mathbb{E}_{a \sim \pi}[c_{a, \tilde{P}}]|$ or $|Y(\Delta_0)| \le N^{-1/4}$, Part~(a) gives $B_\pi(s, \Delta_0) \le 1$; otherwise $\frac{2}{\kappa_q}\mathbb{E}_{a \sim \pi}[\theta_q(\delta)^{w(a)}] + \frac{1}{2} N^{-1/4} > |Y(\Delta_0)| > N^{-1/4}$, forcing $\mathbb{E}_{a \sim \pi}[\theta_q(\delta)^{w(a)}] > \frac{\kappa_q}{4} N^{-1/4}$, which reproduces the sparse-probe bound $\log_q B_\pi(s, \Delta_0) = O_q(\frac{\log^2 N}{\delta})$.

\emph{Part~(d): Sharpness for unrestricted-weight adaptive probes.} Fix $q = p^e$, $N \ge 8192$, and any $\Delta_0 \in \mathbb{F}_q^{N \times N}$. For every $x \in \mathbb{F}_q^N$, there are exactly $|B_{\lfloor N/8\rfloor}|$ vectors $y_0 \in \mathbb{F}_q^N$ satisfying $w(\Delta_0 x - y_0) \le \lfloor N/8\rfloor$. By averaging over $y_0 \sim U_{\mathbb{F}_q^N}$, there exists $y_0 \in \mathbb{F}_q^N$ such that $T := \{x \in \mathbb{F}_q^N : w(\Delta_0 x - y_0) \le \lfloor N/8\rfloor\}$ satisfies $|T| \ge |B_{\lfloor N/8\rfloor}| \ge \binom{N}{\lfloor N/8\rfloor} \ge 8^{\lfloor N/8\rfloor} > e^{N/1024}$. Pick any $x_0 \in T$ and define $S := \{x - x_0 : x \in T\}$. Then $|S| = |T| > e^{N/1024}$, and by $\mathbb{F}_q$-linearity of $\Delta_0$ and triangle inequality for Hamming weight, every $a = x - x_0 \in S$ satisfies $w(\Delta_0 a) \le w(\Delta_0 x - y_0) + w(\Delta_0 x_0 - y_0) \le 2\lfloor N/8\rfloor \le N/4$.

Choose an arbitrary subset $S' \subseteq S$ of size $M_S := \lfloor e^{N/1024}\rfloor$ (depending only on $\Delta_0$, with $\pi_{\mathrm{adapt}} := U_{S'}$). For every $a \in S'$, because at least $\frac{3}{4} N$ rows have $(\Delta_0 a)_x = 0$ (contributing $1$) and at most $\frac{1}{4} N$ rows have $\mathrm{Re}(\psi_q((\Delta_0 a)_x)) \ge -1$, we have $\mathrm{Re}\langle q_a^{\mathrm{lin}}(\Delta_0), p_a^{\mathrm{lin}}\rangle \ge \frac{3}{4} - \frac{1}{4} = \frac{1}{2}$ for \emph{every} $M \in \mathbb{F}_q^{N \times N}$, so $|\mathbb{E}_{a \sim \pi_{\mathrm{adapt}}}\langle q_a^{\mathrm{lin}}(\Delta_0), p_a^{\mathrm{lin}}\rangle| \ge \frac{1}{2}$.

Now sample $M \sim U_{\mathbb{F}_q^{N \times N}}$. For any two distinct vectors $a \ne b$ in $S'$, $a - b \ne \mathbf{0}$, so $M(a - b) \sim U_{\mathbb{F}_q^N}$ has i.i.d.\ uniform entries in $\mathbb{F}_q$. Because $\mathbb{E}_M[\psi_q((M(a - b))_x)] = 0$, Hoeffding's inequality on real and imaginary parts of $\langle p_a^{\mathrm{lin}}, p_b^{\mathrm{lin}}\rangle = \frac{1}{N}\sum_{x=1}^N \psi_q((M(b - a))_x)$ gives $\Pr_M[|\langle p_a^{\mathrm{lin}}, p_b^{\mathrm{lin}}\rangle| \ge \frac{1}{8}] \le 4 e^{-N / 256}$. Taking a union bound over all $\binom{M_S}{2} < \frac{1}{2} e^{N/512}$ unordered distinct pairs in $S'$ shows that with probability at least $1 - 2 e^{-N/512}$, every distinct pair $(a, b)$ in $S'$ has $|\langle p_a^{\mathrm{lin}}, p_b^{\mathrm{lin}}\rangle| < \frac{1}{8}$. On this event, setting $s := \frac{N}{1024\ln 8} > 3.8 > 1$ (so $8^{-s} = e^{-N/1024}$ and $M_S > \frac{1}{2} e^{N/1024}$ gives $\frac{1}{M_S} < 2 \cdot 8^{-s}$), we obtain for every $a \in S'$
\[
\mathbb{E}_{b \sim \pi_{\mathrm{adapt}}}\bigl|\langle p_a^{\mathrm{lin}}, p_b^{\mathrm{lin}}\rangle\bigr|^s \;\le\; \frac{1}{M_S} + 8^{-s} \;<\; 3 \cdot 8^{-s},
\]
and therefore $B_{\pi_{\mathrm{adapt}}}(s, \Delta_0) > \frac{4^{-s}}{3\cdot 8^{-s}} = \frac{2^s}{3}$, giving $\log_q B_{\pi_{\mathrm{adapt}}}(s, \Delta_0) \ge \frac{N}{1024\ln 8\cdot \log_2 q} - \log_q 3$.
\end{proof}

\begin{proposition}[MRRW2-Sanov Ceiling for Pre-Fixed Pairwise-Incoherent Pools over $\mathbb{F}_2$]
\label{prop:D.2}
Define $H_2(x) := -x\log_2 x - (1 - x)\log_2(1 - x)$, $E_{\mathrm{Sanov}}(\tau) := 1 - H_2(\frac{1 - \tau}{2})$, $g(v) := H_2(\frac{1 - \sqrt{1 - v}}{2})$, and the second McEliece-Rodemich-Rumsey-Welch bound \cite{MRRW77}
\[
R_{\mathrm{MRRW2}}(\delta_{\mathrm{code}}) \;:=\; \min_{0 \le u \le 1 - 2\delta_{\mathrm{code}}}\Bigl[1 + g(u^2) - g\bigl(u^2 + 2\delta_{\mathrm{code}}\,u + 2\delta_{\mathrm{code}}\bigr)\Bigr].
\]
Fix any $\varepsilon \in (0, 1)$. Then:
(i) $\gamma(\varepsilon) := E_{\mathrm{Sanov}}(\sqrt{\varepsilon}) - R_{\mathrm{MRRW2}}(\frac{1 - \varepsilon}{2}) > 0$ strictly (with equality to the Elias-Bassalygo bound \cite{Bas65} at $u = 0$).
(ii) There exist $N_0(\varepsilon) \ge 64$ and $\eta_0(\varepsilon) \in (0, \frac{\sqrt{\varepsilon}}{2}]$ depending only on $\varepsilon$ such that for every $N \ge N_0(\varepsilon)$, every $M \in \mathbb{F}_2^{N \times N}$, every $\delta \in [\frac{2}{N}, \frac{1}{2})$, and every pre-fixed pool $V \subseteq \mathbb{F}_2^N$ whose linear probes $\{p_a^{\mathrm{lin}} : a \in V\}$ are pairwise $\varepsilon$-incoherent ($|\langle p_a^{\mathrm{lin}}, p_b^{\mathrm{lin}}\rangle| \le \varepsilon$ for all $a \ne b$ in $V$), there exists $\Delta_0 \in \mathbb{F}_2^{N \times N}$ with $|\mathrm{supp}(\Delta_0)| \le \delta N^2$ satisfying
\[
\max_{a \in V_{\mathrm{dense}}}\,\bigl|Z_a^{\mathrm{lin}}(\Delta_0)\bigr| \;<\; \sqrt{\varepsilon} - \eta_0(\varepsilon), \qquad V_{\mathrm{dense}} := \bigl\{a \in V : w(a) \ge w_0\bigr\},\quad w_0 := \left\lceil \frac{\ln(2 N)}{\delta}\right\rceil.
\]
(iii) Bounding the denominator of Lemma~\ref{lem:A.1} by the pairwise-incoherence envelope $D_{\mathrm{pw}}(\pi, s) := \max_{\gamma \in \mathrm{supp}(\pi)} \pi(\gamma) + \varepsilon^s \ge \max_{\gamma \in \mathrm{supp}(\pi)} \mathbb{E}_{\beta \sim \pi}|\langle p_\gamma^{\mathrm{lin}}, p_\beta^{\mathrm{lin}}\rangle|^s$, every adaptive measure $\pi \in \mathcal{P}(V_{\mathrm{dense}})$ satisfies $|\mathbb{E}_{a \sim \pi} Z_a^{\mathrm{lin}}(\Delta_0)|^{2s} / D_{\mathrm{pw}}(\pi, s) < 1$ for all $s \ge 1$, and every mixed adaptive measure $\pi \in \mathcal{P}(V)$ satisfies
\[
\sup_{s \ge 1}\,\log_2\!\left(\frac{\bigl|\mathbb{E}_{a \sim \pi} Z_a^{\mathrm{lin}}(\Delta_0)\bigr|^{2s}}{D_{\mathrm{pw}}(\pi, s)}\right) \;\le\; \log_2\!\left(\frac{4}{\eta_0(\varepsilon)}\right) + \min\!\bigl(N,\; (w_0 - 1)\log_2(2 N)\bigr) \;=\; O_\varepsilon\!\left(\frac{\log^2 N}{\delta}\right).
\]
\end{proposition}

\begin{proof}
Set $\delta_{\mathrm{code}} := \frac{1 - \varepsilon}{2} \in (0, \frac{1}{2})$, so $1 - 2\delta_{\mathrm{code}} = \varepsilon$. For \emph{(i)}, at $u = 0$, $1 + g(0) - g(1 - \varepsilon) = 1 - H_2(\frac{1 - \sqrt{\varepsilon}}{2}) = E_{\mathrm{Sanov}}(\sqrt{\varepsilon})$ identically (matching \cite{Bas65}). For $v \in (0, 1)$, set $p(v) := \frac{1 - \sqrt{1 - v}}{2} \in (0, \frac{1}{2})$, so $g'(v) = \frac{1}{4\sqrt{1 - v}}\log_2(\frac{1 - p(v)}{p(v)}) > 0$. Setting $\phi(u) := 1 + g(u^2) - g(u^2 + (1 - \varepsilon)u + 1 - \varepsilon)$ on $[0, \varepsilon]$, we have $\lim_{u \to 0^+} 2 u\,g'(u^2) = 0$ (since $2 u \log_2(4/u^2) / 4 \to 0$), so $\phi'(0^+) = -(1 - \varepsilon)g'(1 - \varepsilon) < 0$. Hence $\phi$ takes values strictly below $\phi(0) = E_{\mathrm{Sanov}}(\sqrt{\varepsilon})$ for small $u > 0$, giving $\gamma(\varepsilon) > 0$.

For \emph{(ii)}, whenever $a \ne b \in V$, $|\langle p_a^{\mathrm{lin}}, p_b^{\mathrm{lin}}\rangle| \le \varepsilon < 1$ implies $M a \ne M b$ and Hamming distance $\mathrm{wt}_{\mathrm{Ham}}(M a - M b) = \frac{1 - \langle p_a^{\mathrm{lin}}, p_b^{\mathrm{lin}}\rangle}{2} N \ge \delta_{\mathrm{code}} N$. Thus $M(V) \subseteq \mathbb{F}_2^N$ is a binary code of size $|V|$ and minimum relative distance at least $\delta_{\mathrm{code}}$. By \cite[Theorem~3]{MRRW77} and continuity of $E_{\mathrm{Sanov}}$ on $(0, 1)$, pick $\eta_0(\varepsilon) \in (0, \frac{\sqrt{\varepsilon}}{2}]$ with $E_{\mathrm{Sanov}}(\sqrt{\varepsilon} - \eta_0) \ge R_{\mathrm{MRRW2}}(\delta_{\mathrm{code}}) + \frac{\gamma(\varepsilon)}{2}$, and pick $N_0(\varepsilon) \ge 64$ large enough that for all $N \ge N_0(\varepsilon)$, $\frac{1}{N}\log_2 |V| \le R_{\mathrm{MRRW2}}(\delta_{\mathrm{code}}) + \frac{\gamma(\varepsilon)}{4}$ and $2 e^{1/2} 2^{-\gamma(\varepsilon) N / 4} < \frac{1}{4}$.

Sample $\Delta \sim \mathrm{Bernoulli}(\delta/2)^{N \times N}$ as in Theorem~\ref{thm:D.1}(b) and~(c). Then $\Pr[|\mathrm{supp}(\Delta)| > \delta N^2] < \frac{2}{\delta N^2} \le \frac{1}{N} < \frac{1}{4}$, and for every $a \in V_{\mathrm{dense}}$ we have $w(a) \ge \frac{\ln(2 N)}{\delta}$ and $1 - \delta \in (0, 1)$, so $|\mathbb{E}_\Delta[(-1)^{(\Delta a)_x}]| = |1 - \delta|^{w(a)} \le e^{-\delta w(a)} \le \frac{1}{2 N}$. Row independence of $\Delta$ implies that for every $v \in \mathbb{F}_2^N$,
\[
\Pr_\Delta\bigl[\Delta a = v\bigr] \;=\; \prod_{x=1}^N \frac{1 + (-1)^{v_x}(1 - \delta)^{w(a)}}{2} \;\le\; \left(\frac{1 + \frac{1}{2 N}}{2}\right)^N \;<\; e^{1/2}\, 2^{-N}.
\]
Counting strings $v \in \mathbb{F}_2^N$ with $|\frac{1}{N}\sum_{x=1}^N (-1)^{v_x}| \ge \tau$ (each half has Hamming weight at most $\lfloor \frac{1 - \tau}{2} N\rfloor$, whose binomial sum is bounded by $2^{H_2(\frac{1-\tau}{2}) N}$) gives $\Pr_\Delta[|Z_a^{\mathrm{lin}}(\Delta)| \ge \tau] \le 2 e^{1/2} 2^{-E_{\mathrm{Sanov}}(\tau) N}$ for all $\tau \in (0, 1)$. Setting $\tau := \sqrt{\varepsilon} - \eta_0$ and union-bounding over $|\mathrm{supp}(\Delta)| > \delta N^2$ and all $a \in V_{\mathrm{dense}}$ ($|V_{\mathrm{dense}}| \le |V|$) yields failure probability strictly below $\frac{1}{4} + 2 e^{1/2} 2^{-\gamma(\varepsilon) N / 4} < \frac{1}{2}$, proving \emph{(ii)}.

For \emph{(iii)}, decompose any $\pi \in \mathcal{P}(V)$ as $\pi = (1 - \alpha)\pi_{\mathrm{sparse}} + \alpha \pi_{\mathrm{dense}}$ with $\alpha := \pi(V_{\mathrm{dense}})$. If $1 - \alpha \le \frac{\eta_0}{2}$, then $|\mathbb{E}_{a \sim \pi} Z_a^{\mathrm{lin}}(\Delta_0)| \le (1 - \alpha) + \alpha(\sqrt{\varepsilon} - \eta_0) \le \frac{\eta_0}{2} + \sqrt{\varepsilon} - \eta_0 < \sqrt{\varepsilon}$, while $D_{\mathrm{pw}}(\pi, s) > \varepsilon^s$ strictly, so the ratio is strictly below $1$ for all $s \ge 1$ (which always holds when $\pi \in \mathcal{P}(V_{\mathrm{dense}})$, as $\alpha = 1$). Otherwise $1 - \alpha > \frac{\eta_0}{2}$, so $\pi(V \cap B_{\le w_0 - 1}) > \frac{\eta_0}{2}$; since $|V \cap B_{\le w_0 - 1}| \le \min(2^N, 2(2N)^{w_0 - 1})$ (by the ball-size bound in the proof of Theorem~\ref{thm:D.1}(c) at $q = 2$, $K = w_0 - 1 \ge 0$), pigeonholing yields $\max_{\gamma \in \mathrm{supp}(\pi)} \pi(\gamma) \ge \frac{\eta_0 / 2}{\min(2^N, 2(2N)^{w_0 - 1})}$, and bounding the numerator by $1$ gives the stated logarithmic ceiling.
\end{proof}

\emph{Remark on non-binary fields.} Over odd prime fields $\mathbb{F}_q$, converting pairwise $\varepsilon$-incoherence $|\langle p_a^{\mathrm{lin}}, p_b^{\mathrm{lin}}\rangle| \le \varepsilon$ into relative minimum distance $\delta_{\mathrm{code}} \ge \frac{q-1}{q}(1 - \varepsilon)$ requires $\mathbb{F}_q^\times$-scale-invariance of $V$ (such as $V$ being a linear subspace, so character averaging over $\lambda(a - b)$ for $\lambda \in \mathbb{F}_q^\times$ applies; without scale-invariance, pairwise phase cancellation only guarantees $\delta_{\mathrm{code}} = \Omega(1 - \varepsilon)$). For linear pools $V$, the $q$-ary Aaltonen MRRW first bound \cite{Aal90} similarly underperforms the $q$-ary Sanov exponent at $\sqrt{\varepsilon}$ for small-to-moderate $\varepsilon$ (e.g., all $\varepsilon \in (0, 0.5]$ at $q = 3$ and $\varepsilon \in (0, 0.2]$ at $q = 5$), though unlike $q = 2$ the $q$-ary MRRW1 rate eventually overtakes the $q$-ary Sanov exponent at larger $\varepsilon$ (e.g., for $\varepsilon \ge 0.28$ at $q = 5$).

\begin{proposition}[Pure Kernel Deadlock and Exact Fourier Duality for Dense Adaptive Probes]
\label{prop:D.3}
(a) (Kernel deadlock over every $\mathbb{F}_q$.) Fix any finite field $\mathbb{F}_q$, any $M, L \in \mathbb{F}_q^{N \times N}$, and $\Delta := M - L$. For every distribution $\pi \in \mathcal{P}(\ker(L))$ supported inside $\ker(L)$, every vector $a \in \mathrm{supp}(\pi)$ satisfies $q_a^{\mathrm{lin}}(\Delta) = \allowbreak e_0 := N^{-1/2}\mathbf{1}_N$, so $M_{\mathrm{dict}} = 1$ and Lemma~\ref{lem:A.1} yields $B_\pi(s, \Delta) \le 1$ for every $s \ge 1$.

(b) (Exact Fourier-dual collision identity over $\mathbb{F}_2$.) Fix any $M, \Delta \in \mathbb{F}_2^{N \times N}$ and any non-negative weight $f : \mathbb{F}_2^N \to \mathbb{R}_{\ge 0}$ with $Z_f(\Delta) := \mathbb{E}_{a \sim U_{\mathbb{F}_2^N}}[f(\Delta a)] > 0$, and define the $\Delta$-adaptive distribution $\pi_f(a) := \frac{f(\Delta a)}{2^N Z_f(\Delta)}$ on $\mathbb{F}_2^N$. Writing $\widehat{f}(u) := 2^{-N}\sum_{v \in \mathbb{F}_2^N} f(v)(-1)^{\langle u, v\rangle}$ and $w(\mathbf{x}) := \sum_{j=1}^m e_{x_j} \in \mathbb{F}_2^N$ for $\mathbf{x} = (x_1, \dots, x_m) \in [N]^m$, we have $Z_f(\Delta) = \sum_{u \in \ker(\Delta^\top)} \widehat{f}(u)$ and, for every integer $m \ge 1$,
\[
\mathbb{E}_{a, b \sim \pi_f}\!\left[\langle p_a^{\mathrm{lin}}, p_b^{\mathrm{lin}}\rangle^m\right] \;=\; \frac{1}{N^m}\sum_{\mathbf{x} \in [N]^m} \left(\frac{1}{Z_f(\Delta)} \sum_{\substack{u \in \mathbb{F}_2^N \\ \Delta^\top u = M^\top w(\mathbf{x})}} \widehat{f}(u)\right)^2.
\]
In particular, for the exponential product tilt $f_\tau(v) := \prod_{x=1}^N (1 + \tau(-1)^{v_x})$ ($\tau \in (0, 1)$, so $\widehat{f_\tau}(u) = \tau^{w(u)}$) and any invertible $\Delta \in \mathbb{F}_2^{N \times N}$, we have $Z_{f_\tau}(\Delta) = 1$, $\mathbb{E}_{a \sim \pi_{f_\tau}}[Z_a^{\mathrm{lin}}(\Delta)] = \tau$, and for every even $s = 2t \ge 2$,
\[
B_{\pi_{f_\tau}}(2t, \Delta) \;\le\; \frac{\tau^{4t}}{\mathbb{E}_{a, b \sim \pi_{f_\tau}}\bigl[\langle p_a^{\mathrm{lin}}, p_b^{\mathrm{lin}}\rangle^{2t}\bigr]} \;=\; \left(\mathbb{E}_{\mathbf{x} \sim U_{[N]^{2t}}}\!\left[\tau^{2\,w\bigl((\Delta^\top)^{-1} M^\top w(\mathbf{x})\bigr) - 4t}\right]\right)^{-1}.
\]
\end{proposition}

\begin{proof}
Part~(a) is immediate because $L a = 0$ fixes $q_a^{\mathrm{lin}}(\Delta) = N^{-1/2}\mathbf{1}_N$. For Part~(b), expanding $f(\Delta a) = \sum_{u \in \mathbb{F}_2^N} \widehat{f}(u)(-1)^{\langle u, \Delta a\rangle} = \sum_{u \in \mathbb{F}_2^N} \widehat{f}(u)(-1)^{\langle \Delta^\top u, a\rangle}$ and averaging over $a \sim U_{\mathbb{F}_2^N}$ gives $Z_f(\Delta) = \sum_{u \in \ker(\Delta^\top)} \widehat{f}(u)$ by character orthogonality. Similarly, $\langle p_a^{\mathrm{lin}}, p_b^{\mathrm{lin}}\rangle = \frac{1}{N}\sum_{x=1}^N (-1)^{(M(a+b))_x}$, so expanding the $m$-th power over $\mathbf{x} \in [N]^m$ gives $(-1)^{\langle M^\top w(\mathbf{x}), a + b\rangle}$ inside the expectation. Summing over $a, b \sim U_{\mathbb{F}_2^N}$ separates into a square:
\[
\mathbb{E}_{a, b \sim \pi_f}\!\left[\langle p_a^{\mathrm{lin}}, p_b^{\mathrm{lin}}\rangle^m\right] \;=\; \frac{1}{N^m}\sum_{\mathbf{x} \in [N]^m} \left(\mathbb{E}_{a \sim U_{\mathbb{F}_2^N}}\!\left[\frac{f(\Delta a)}{Z_f(\Delta)}(-1)^{\langle M^\top w(\mathbf{x}), a\rangle}\right]\right)^2,
\]
and inserting the Fourier expansion of $f(\Delta a)$ filters onto $\Delta^\top u = M^\top w(\mathbf{x})$. When $f = f_\tau$, expanding the product gives $\widehat{f_\tau}(u) = \tau^{w(u)}$; when $\Delta$ is invertible, $\ker(\Delta^\top) = \{0\}$ forces $Z_{f_\tau}(\Delta) = \widehat{f_\tau}(0) = 1$, $\Delta a$ is uniformly distributed on $\mathbb{F}_2^N$ under $a \sim U_{\mathbb{F}_2^N}$ so $\mathbb{E}_{a \sim \pi_{f_\tau}}[Z_a^{\mathrm{lin}}(\Delta)] = \mathbb{E}_{v \sim U_{\mathbb{F}_2^N}}[f_\tau(v)\cdot \frac{1}{N}\sum_{x=1}^N (-1)^{v_x}] = \tau$, and taking the unique solution $u = (\Delta^\top)^{-1} M^\top w(\mathbf{x})$ at $m = 2t$ yields the last identity (since $\max_\gamma \mathbb{E}_\beta |\langle p_\gamma^{\mathrm{lin}}, p_\beta^{\mathrm{lin}}\rangle|^{2t} \ge \mathbb{E}_{a, b \sim \pi_{f_\tau}}[\langle p_a^{\mathrm{lin}}, p_b^{\mathrm{lin}}\rangle^{2t}]$). Note that once $2t > \frac{\ln N}{\delta}$, $\Delta^\top u$ loses Hamming bias ($|1 - \delta|^{2t} < 1/N$), whereas any $w(\mathbf{x}) \in \ker(L^\top)$ satisfies $\Delta^\top w(\mathbf{x}) = (M^\top - L^\top) w(\mathbf{x}) = M^\top w(\mathbf{x})$ with weight at most $2t$.
\end{proof}

\begin{theorem}[Exact Fourier Spectrum of Matrix-LPN and Unconditional Low-Degree Barrier]
\label{thm:D.4}
Let $N \ge 16$ be an integer, let $r \in [N]$, and let $\delta \in [0, \frac{1}{2})$. Define the distribution $\mu_{\mathrm{LPN}}(r, \delta)$ on $\mathbb{F}_2^{N \times N}$ by $M := U V^\top + E$, where $U, V \sim U_{\mathbb{F}_2^{N \times r}}$ and $E \sim \mathrm{Bernoulli}(\delta)^{N \times N}$ are mutually independent.

(a) (Exact Fourier spectrum.) For every mask matrix $S \in \mathbb{F}_2^{N \times N}$ with Hamming weight $|S| := |\mathrm{supp}(S)|$ and $\mathrm{rk}(S) := \mathrm{rank}_{\mathbb{F}_2}(S)$,
\[
\widehat{\mu_{\mathrm{LPN}}}(S) \;:=\; \mathbb{E}_{M \sim \mu_{\mathrm{LPN}}(r, \delta)}\!\left[(-1)^{\langle M, S\rangle}\right] \;=\; (1 - 2\delta)^{|S|} \cdot 2^{-r \cdot \mathrm{rk}(S)}.
\]
(More generally, over any finite field $\mathbb{F}_q$ with canonical additive character $\psi_q$, independent $U, V \sim U_{\mathbb{F}_q^{N \times r}}$, and i.i.d.\ symmetric noise $E_{x,y}$ equal to $0$ with probability $1 - \delta$ and uniform on $\mathbb{F}_q^\times$ with probability $\delta$, the same independence gives $\mathbb{E}_M[\psi_q(\langle M, S\rangle)] = (1 - \frac{q}{q - 1}\delta)^{|S|} q^{-r \cdot \mathrm{rk}(S)}$.)

(b) (Support-rank graph inequality.) For every $S \in \mathbb{F}_2^{N \times N}$ with $a(S)$ nonzero rows and $b(S)$ nonzero columns,
\[
a(S) + b(S) \;\le\; |S| + \mathrm{rk}(S).
\]

(c) (Unconditional low-degree chi-squared barrier.) For every integer $D \ge 1$, the maximum squared distinguishing advantage of any centered, unit-variance polynomial $f : \mathbb{F}_2^{N \times N} \to \mathbb{R}$ of Fourier degree at most $D$ ($\mathbb{E}_{M \sim U}[f(M)] = 0$, $\mathbb{E}_{M \sim U}[f(M)^2] = 1$) satisfies
\[
\mathrm{ADV}_{\le D}^2\!\left(\mu_{\mathrm{LPN}}(r, \delta) \,\|\, U_{\mathbb{F}_2^{N \times N}}\right) \;=\; \sum_{1 \le |S| \le D} \widehat{\mu_{\mathrm{LPN}}}(S)^2 \;\le\; \sum_{d=1}^D d^2\bigl(e d\,(1 - 2\delta)^2 N\bigr)^d \sum_{t=1}^d \left(\frac{N}{4^r}\right)^t.
\]
Consequently:
(i) For arbitrary $\delta \in [0, \frac{1}{2})$, whenever $4\log_2 N \le r \le N$ and $1 \le D \le \frac{r}{4\log_2 N}$, we have $\mathrm{ADV}_{\le D}^2(\mu_{\mathrm{LPN}}(r, \delta) \,\|\, U_{\mathbb{F}_2^{N \times N}}) \le 2^{-r/2}$.
(ii) In the high-error regime $\delta = \frac{1}{2}(1 - \eta)$ with $4^r \ge 2 N$ and $0 \le \eta \le \frac{1}{2\sqrt{e D N}}$, we have $\mathrm{ADV}_{\le D}^2(\mu_{\mathrm{LPN}}(r, \delta) \,\|\, U_{\mathbb{F}_2^{N \times N}}) \le \frac{40 N}{27 \cdot 4^r} < \frac{2 N}{4^r}$.
\end{theorem}

\begin{proof}
For \emph{(a)}, write $U = [u_1, \dots, u_r]$ and $V = [v_1, \dots, v_r]$ by columns. Then $U V^\top = \sum_{\ell=1}^r u_\ell v_\ell^\top$, so independence across $E$ and $(\ell, u_\ell, v_\ell)$ gives $\widehat{\mu_{\mathrm{LPN}}}(S) = \mathbb{E}_E[(-1)^{\langle E, S\rangle}] \cdot (\mathbb{E}_{u, v}[(-1)^{u^\top S v}])^r$. Each $(x, y) \in \mathrm{supp}(S)$ contributes $\mathbb{E}[(-1)^{E_{x,y}}] = 1 - 2\delta$, yielding $(1 - 2\delta)^{|S|}$, while for fixed $v \in \mathbb{F}_2^N$, $\mathbb{E}_u[(-1)^{u^\top (S v)}] = \mathbf{1}[S v = 0]$ holds with probability $\Pr_v[S v = 0] = 2^{-\mathrm{rk}(S)}$.

For \emph{(b)}, the inequality is trivial when $S = 0$. For $S \ne 0$, view $S$ as the biadjacency matrix of a bipartite graph $G_S$ whose vertices are the $a(S)$ nonzero rows and $b(S)$ nonzero columns and whose edges are $\mathrm{supp}(S)$. Since $G_S$ has no isolated vertices, every connected component $C_i$ ($1 \le i \le c(G_S)$) contains at least $|V(C_i)| - 1$ edges, so $a(S) + b(S) - c(G_S) \le |S|$. Permuting rows and columns puts $S$ in block-diagonal form with $c(G_S)$ nonzero submatrices, each of rank at least $1$, so $c(G_S) \le \mathrm{rk}(S)$ and hence $a(S) + b(S) \le |S| + \mathrm{rk}(S)$.

For \emph{(c)}, for any degree-$D$ function $f = \sum_{1 \le |S| \le D} \widehat{f}(S) (-1)^{\langle \cdot, S\rangle}$ with $\sum_{1 \le |S| \le D} \widehat{f}(S)^2 = 1$, Cauchy-Schwarz yields $(\mathbb{E}_{\mu_{\mathrm{LPN}}}[f])^2 \le \sum_{1 \le |S| \le D} \widehat{\mu_{\mathrm{LPN}}}(S)^2$ with equality when $\widehat{f}(S) \propto \widehat{\mu_{\mathrm{LPN}}}(S)$. For each fixed $d = |S| \in [1, D]$ and $t = \mathrm{rk}(S) \in [1, d]$, any mask $S$ satisfies $1 \le a(S) \le d$, $1 \le b(S) \le d$, and $a(S) + b(S) \le d + t$ by Part~(b). There are at most $d^2$ pairs $(a, b) \in [d]^2$ satisfying $a + b \le d + t$, at most $\binom{N}{a}\binom{N}{b} \le N^{d + t}$ row- and column-support choices, and at most $\binom{a b}{d} \le \binom{d^2}{d} \le (e d)^d$ subsets of $d$ entries inside an $a \times b$ submatrix. Multiplying by $\widehat{\mu_{\mathrm{LPN}}}(S)^2 = (1 - 2\delta)^{2d} 4^{-r t}$ yields the stated sum. In regime \emph{(i)}, $D \le \frac{r}{4\log_2 N} \le \frac{N}{4\log_2 N} \le \frac{N}{16}$ implies $e d(1 - 2\delta)^2 N \le e D N < N^2$ for all $d \in [D]$, while $r \ge 4\log_2 N \ge 16$ implies $\frac{N}{4^r} \le 2^{-7r/4} \le \frac{1}{2}$, so $\sum_{t=1}^d (N/4^r)^t \le 2 \cdot 2^{-7r/4}$ and $N^{2D} \le 2^{r/2}$; thus $\mathrm{ADV}_{\le D}^2 \le 2 D^3 2^{r/2 - 7r/4} = 2 D^3 2^{-5r/4} \le 2^{-r/2}$ because $2(r/16)^3 \le 2^{3r/4}$ for all $r \ge 16$. In regime \emph{(ii)}, $(1 - 2\delta)^2 = \eta^2$ gives $e d \eta^2 N \le e D \eta^2 N \le \frac{1}{4}$ for every $d \le D$ and $\sum_{t=1}^d (N/4^r)^t \le \frac{2 N}{4^r}$, so $\mathrm{ADV}_{\le D}^2 \le \frac{2 N}{4^r}\sum_{d=1}^\infty d^2 4^{-d} = \frac{40 N}{27 \cdot 4^r}$.
\end{proof}

\begin{theorem}[Hybrid Reduction from Natural Rigidity Proofs to Single-Secret $\mathrm{LPN}$; cf.~{\cite[Example~1.5]{LRZ26}}]
\label{thm:D.5}
Let $\delta \in (0, \frac{1}{2})$, $r \ge 1$, and let $\mathcal{P} : \mathbb{F}_2^{N \times N} \to \{0, 1\}$ be computable in time $T(N)$ satisfying:
(i) (Usefulness.) $\mathcal{P}(M) = 0$ whenever $\mathcal{R}_M^{\mathbb{F}_2}(r) \le \delta N^2$; and
(ii) (Largeness.) $\Pr_{M \sim U_{\mathbb{F}_2^{N \times N}}}[\mathcal{P}(M) = 1] \ge \lambda$.
Then there is an explicit randomized algorithm running in time $T(N) + O(N^2 r)$ that, given a sample $(A, y) \in \mathbb{F}_2^{N \times r} \times \mathbb{F}_2^N$ with $A \sim U_{\mathbb{F}_2^{N \times r}}$, distinguishes the planted $\mathrm{LPN}(r, N, \delta/2)$ distribution $y = A s + e$ ($s \sim U_{\mathbb{F}_2^r}$, $e \sim \mathrm{Bernoulli}(\delta/2)^N$) from $y \sim U_{\mathbb{F}_2^N}$ with advantage at least $\frac{\lambda - e^{-\delta N^2 / 6}}{N}$.
\end{theorem}

\begin{proof}
Given $(A, y)$, sample $j \sim U_{[N]}$, sample columns $1, \dots, j - 1$ independently from $U_{\mathbb{F}_2^N}$, place $y$ in column $j$, sample $s_t \sim U_{\mathbb{F}_2^r}$ and $e_t \sim \mathrm{Bernoulli}(\delta/2)^N$ independently for $t = j + 1, \dots, N$ to place $A s_t + e_t$ in column $t$, and output $\mathcal{P}(H_j)$ for the resulting matrix $H_j \in \mathbb{F}_2^{N \times N}$. Writing $H^{(m)}$ ($0 \le m \le N$) for the hybrid matrix with $m$ leading uniform columns and $N - m$ trailing $A s_t + e_t$ columns, conditioning on $j = m$ yields $H^{(m - 1)}$ in the planted case and $H^{(m)}$ in the uniform case. Averaging over $j$ telescopes to
\[
\Pr_{\mathrm{unif}}\bigl[\mathcal{P}(H_j) = 1\bigr] - \Pr_{\mathrm{planted}}\bigl[\mathcal{P}(H_j) = 1\bigr] \;=\; \frac{\Pr[\mathcal{P}(H^{(N)}) = 1] - \Pr[\mathcal{P}(H^{(0)}) = 1]}{N}.
\]
Since $H^{(N)} \sim U_{\mathbb{F}_2^{N \times N}}$, largeness gives $\Pr[\mathcal{P}(H^{(N)}) = 1] \ge \lambda$. Since $H^{(0)} = A S + E$ with $\mathrm{rank}_{\mathbb{F}_2}(A S) \le r$ and $E \sim \mathrm{Bernoulli}(\delta/2)^{N \times N}$, usefulness forces $\mathcal{P}(H^{(0)}) = 0$ whenever $|\mathrm{supp}(E)| \le \delta N^2$. By the multiplicative Chernoff bound on $N^2$ independent $\mathrm{Bernoulli}(\delta/2)$ entries ($\Pr[\mathrm{Bin}(n, p) > 2np] \le (e/4)^{np} < e^{-np/3}$), $\Pr[|\mathrm{supp}(E)| > \delta N^2] \le e^{-\delta N^2 / 6}$, proving the advantage bound. Forming $H_j$ uses $O(N^2 r)$ bit operations. Note that in the low-noise polynomial-rank regime $r = N^\alpha$ with $\delta r = \Theta(\log^2 N)$, Brakerski, Lyubashevsky, Vaikuntanathan, and Wichs \cite{BLVW19} place $\mathrm{LPN}(r, N, \delta/2)$ in $\mathsf{BPP}^{\mathsf{SZK}} \subseteq \mathsf{AM} \cap \mathsf{coAM}$ (cf.~\cite[Remark~6.9]{LRZ26}), so there Theorem~\ref{thm:D.5} rules out $\mathsf{P}$/$\mathsf{BPP}$-natural proofs \cite{RR97} rather than $\mathsf{NP}$-natural proofs, whereas at constant $\delta = \Theta(1)$ and $r = \Omega(\log^2 N)$ standard $\mathrm{LPN}$ resists all known $\mathrm{poly}(N)$-time algorithms \cite{BKW03,Lyu05,RWZ26}.
\end{proof}

\begin{remark}[Complexity Barriers to Compressing Rectangular-PCP Rigid Matrices into $\mathsf{P}$ or $\mathsf{NC}$]
\label{rem:D.6}
Alman and Chen \cite{AC19} and Bhangale, Harsha, Paradise, and Tal \cite{BHPT20} construct Valiant-rigid matrices in $\mathsf{FNP} / \mathsf{P}^{\mathsf{NP}}$ infinitely often by instantiating $2^{\Theta(n)} \times 2^{\Theta(n)}$ rectangular-PCP proof tables $\Pi_z$ on hard languages $L$ (such as unary languages in $\mathsf{NTIME}[2^n] \allowbreak\setminus\allowbreak \mathsf{NTIME}[2^n / n]$ via \v{Z}\'ak's hierarchy \cite{Zak83}, or binary languages in $\mathsf{NEXP}$): if $\Pi_z$ failed to be rigid, low-rank witnesses would yield a faster nondeterministic verifier refuting hardness of $L$. Compressing $\Pi_z$ itself into strongly explicit classes entails standard complexity collapses. For an $\mathsf{NEXP}$-complete binary language $L$, if a single uniform $\mathsf{FP}$ (or $\mathsf{NC}$) procedure computed $(z, x, y) \allowbreak\mapsto\allowbreak \Pi_z(x, y)$ for all $z \in L$, simulating the $O(1)$-query PCP verifier directly would collapse $\mathsf{NEXP} = \mathsf{BPP}$; if for each $z \in L$ the map $(x, y) \mapsto \Pi_z(x, y)$ admitted a $\mathrm{poly}(|z|)$-size circuit, Merlin could send that circuit to Arthur, collapsing $\mathsf{NEXP} = \mathsf{MA}$ (equivalently $\mathsf{NEXP} \subseteq \mathsf{P/poly}$ \cite{IKW02}). Under standard derandomization ($\mathsf{PromiseBPP} = \mathsf{PromiseP}$, so $\mathsf{MA} = \mathsf{NP}$), the same argument on a unary language $L \in \mathsf{NTIME}[2^n] \allowbreak\setminus\allowbreak \mathsf{NTIME}[2^n / n]$ places $L \in \mathsf{NP}$, directly contradicting \v{Z}\'ak's nondeterministic time hierarchy \cite{Zak83}.
\end{remark}

\section{Full Proofs of Real Sign-Rank Phase Cancellation and Dictionary Growth}\label{app:E}

\begin{proposition}[Exponential Phase Cancellation Across All Real Frequencies]
\label{prop:E.1}
Let $R \ge 2$ be an even integer, let $N \ge 2R$ be divisible by $R$, and let $4 \le k \le N$. There exists an explicit real matrix $\tilde{A} \in \mathbb{R}^{N \times N}$ with $\mathrm{rank}_{\mathbb{R}}(\tilde{A}) = R$, no zero entries, and $\|\tilde{A}_{x, \cdot}\|_2 = \|\tilde{A}_{\cdot, y}\|_2 = \sqrt{N}$ for all $x, y \in [N]$, such that for $S := \mathrm{sign}(\tilde{A})$, $\omega = e^{2\pi i / 3}$, $q_\alpha(x) := N^{-1/2} e^{i t (\tilde{A} a_\alpha)_x}$, and $p_\alpha(x) := N^{-1/2}\omega^{(S a_\alpha)_x}$, under both with-replacement probes $\alpha = (Y, \varepsilon) \sim \mathrm{Unif}([N]^k \times \{\pm 1\}^k)$ (where $a_{(Y, \varepsilon)} := \sum_{\ell=1}^k \varepsilon_\ell e_{y_\ell} \in \mathbb{Z}^N$) and without-replacement probes $\alpha = (A, \varepsilon) \sim \mathrm{Unif}(\binom{[N]}{k} \times \{\pm 1\}^k)$ (where $a_{(A, \varepsilon)} := \sum_{y \in A} \varepsilon_y e_y \in \mathbb{Z}^N$, indexing $\varepsilon$ along the natural order of $[N]$),
\[
\sup_{t \in \mathbb{R}}\,\bigl|\mathbb{E}_\alpha \langle q_\alpha, p_\alpha\rangle\bigr| \;\le\; \left(\cos\frac{\pi}{12}\right)^{\lceil k / 4\rceil} + 2 e^{-k / 8}.
\]
\end{proposition}

\begin{proof}
Set $b := N / R \ge 2$, $\rho_{\mathrm{hi}} := \sqrt{9/5}$, and $\rho_{\mathrm{lo}} := \sqrt{1/5} = \frac{1}{3}\rho_{\mathrm{hi}}$. Define the $R \times R$ circulant $C \in \mathbb{R}^{R \times R}$ by $C_{u, v} := c_{(u - v) \bmod R}$ for $u, v \in \{0, \dots, R - 1\}$, where $c_0 := -\sqrt{9/5}$, $c_j := +\sqrt{9/5}$ for $1 \le j \le \frac{R}{2} - 1$, and $c_j := +\sqrt{1/5}$ for $\frac{R}{2} \le j \le R - 1$. Set $\tilde{A} := C \otimes J_b \in \mathbb{R}^{N \times N}$. Each row and column of $\tilde{A}$ has $N/2$ entries of modulus $\sqrt{9/5}$ and $N/2$ entries of modulus $\sqrt{1/5}$, so $\|\tilde{A}_{x, \cdot}\|_2^2 = \|\tilde{A}_{\cdot, y}\|_2^2 = \frac{N}{2}(\frac{9}{5} + \frac{1}{5}) = N$.

To verify $\mathrm{rank}_{\mathbb{R}}(\tilde{A}) = \mathrm{rank}_{\mathbb{C}}(C) = R$, evaluate the circulant eigenvalues $\lambda_\zeta := \sum_{j=0}^{R - 1} c_j \zeta^j$ at all $R$-th roots of unity $\zeta$. For $\zeta = 1$, $\sqrt{5}\,\lambda_1 = -3 + 3(\frac{R}{2} - 1) + \frac{R}{2} = 2 R - 6 \ne 0$ since $R$ is even. For $\zeta \ne 1$ ($\zeta^R = 1$), multiplying by $1 - \zeta \ne 0$ gives
\[
\sqrt{5}\,(1 - \zeta)\lambda_\zeta \;=\; -3(1 - \zeta) + 3(\zeta - \zeta^{R/2}) + (\zeta^{R/2} - 1) \;=\; 6\zeta - 4 - 2\zeta^{R/2}.
\]
If $\lambda_\zeta = 0$, then $6 = |6\zeta| = |4 + 2\zeta^{R/2}| \le 4 + 2|\zeta^{R/2}| = 6$; equality in the triangle inequality forces $\zeta^{R/2} = 1$, which implies $6\zeta = 6$ and $\zeta = 1$, a contradiction. Thus $\det(C) \ne 0$.

Fix $t \in \mathbb{R}$, $x \in [N]$, and $Y = (y_1, \dots, y_k) \in [N]^k$, and write $\tilde{A}_{x, y_\ell} = \sigma_\ell \rho_\ell$ ($\sigma_\ell \in \{\pm 1\}$, $\rho_\ell \in \{\rho_{\mathrm{lo}}, \rho_{\mathrm{hi}}\}$). Averaging over independent Rademacher signs $\varepsilon \in \{\pm 1\}^k$ gives
\[
\mathbb{E}_{\varepsilon \in \{\pm 1\}^k}\!\left[\overline{q_{(Y, \varepsilon)}(x)}\,p_{(Y, \varepsilon)}(x)\right] \;=\; \frac{1}{N}\prod_{\ell=1}^k \cos\!\left(\frac{2\pi}{3} - t \rho_\ell\right).
\]
Write $\theta := t \rho_{\mathrm{lo}}$, so $t \rho_{\mathrm{hi}} = 3\theta$. If $|\cos(\frac{2\pi}{3} - \theta)| > \cos(\frac{\pi}{12})$, then $\frac{2\pi}{3} - \theta = m\pi + \eta$ for some $m \in \mathbb{Z}$ and $|\eta| < \frac{\pi}{12}$, so $\frac{2\pi}{3} - 3\theta = (3m - 2)\pi + (\frac{2\pi}{3} + 3\eta)$ with $\frac{2\pi}{3} + 3\eta \in (\frac{5\pi}{12}, \frac{11\pi}{12})$ at distance greater than $\frac{\pi}{12}$ from $\pi\mathbb{Z}$. Hence $|\cos(\frac{2\pi}{3} - \theta)\cos(\frac{2\pi}{3} - 3\theta)| \le \cos(\frac{\pi}{12})$ for all $\theta \in \mathbb{R}$.

In each row $x$, the $\rho_{\mathrm{lo}}$-columns and $\rho_{\mathrm{hi}}$-columns each have size $N/2$. Under $Y \sim \mathrm{Unif}([N]^k)$, the hit count $N_{\mathrm{lo}}$ follows $\mathrm{Bin}(k, 1/2)$, so $\Pr[\min(N_{\mathrm{lo}}, k - N_{\mathrm{lo}}) < k/4] \le 2 e^{-k/8}$ by Hoeffding's inequality; under without-replacement sampling $A \sim \mathrm{Unif}(\binom{[N]}{k})$, Hoeffding's moment domination theorem \cite[Theorem~4]{Hoe63} yields the exact same bound $2 e^{-k/8}$. Pairing $\lceil k/4\rceil$ low- and high-magnitude indices when $\min(N_{\mathrm{lo}}, k - N_{\mathrm{lo}}) \ge \lceil k/4\rceil$ completes the proof. (Note that Forster's radial isotropic normalization \cite{For02,FKL+01} lies outside entrywise-squared Sinkhorn balancing because positive row/column rescalings preserve signs while allowing wide magnitude ratios.)
\end{proof}

\begin{proposition}[Post-Sign Dictionary Blowup at Sign-Block-Rank Two]
\label{prop:E.2}
For $N \ge 6$ and any multiple of three $k \in [3, N/2]$, the matrix $S := \mathrm{sign}(2 I_N - J_N) \in \{\pm 1\}^{N \times N}$ satisfies $\mathsf{br}_\pm(S) \le 2$, yet $\{q_\alpha : \alpha \in \binom{[N]}{k} \times \{\pm 1\}^k\}$ with $q_\alpha(x) := N^{-1/2}\omega^{\sum_{y \in A} \varepsilon_y S[x, y]}$ ($\omega = e^{2\pi i / 3}$) has size at least $\binom{N}{k}$.
\end{proposition}

\begin{proof}
Since $I_N$ and $J_N$ are single block matrices, $\mathsf{br}_\pm(S) \le 2$. Taking $\varepsilon = +\mathbf{1}_k$ and $A \in \binom{[N]}{k}$ with $3 \mid k$ gives $\sum_{y \in A} S[x, y] = 2 - k \equiv 2 \pmod 3$ for $x \in A$ and $-k \equiv 0 \pmod 3$ for $x \notin A$. Thus $q_{(A, +\mathbf{1})}$ uniquely determines $A$.
\end{proof}

\begin{remark}[Multi-Scale Probabilistic Polynomials vs.\ Sign-Rank Methods]
\label{rem:E.3}
Bindua, Hatami, Karimi, and Robere \cite[Theorem~1.6]{BHKR26} showed via Alman-Williams probabilistic polynomials \cite{AW17} that $\mathrm{sr}_{U, \varepsilon}(H_m) \le \mathrm{signrk}_\varepsilon(H_m) \le m^{O(\sqrt{m}\log(1/\varepsilon))}$. By contrast, VC-dimension bounds \cite{AMY16} give $\Omega_\varepsilon(m)$, and the monochromatic rectangle theorem \cite[Theorem~1.3]{BHKR26} cannot exceed $O(m)$ on $2^m \times 2^m$ matrices, matching the classical sign-rank limitations studied in \cite{Lok09,CM22,CMW25,HHPTZ22}. Propositions~\ref{prop:E.1} and~\ref{prop:E.2} show how polynomial threshold representations of rank $m^{O(\sqrt{m})}$, whose unnormalized evaluations span many scales, evade direct application of Lemma~\ref{lem:A.1}.
\end{remark}

\end{document}